\documentclass[11pt,a4paper]{article}
\usepackage[T1]{fontenc}
\usepackage{lmodern,microtype}
\usepackage{amsmath,amssymb,amsthm,mathtools}
\usepackage{tikz,booktabs,enumitem,needspace,placeins}
\usetikzlibrary{arrows.meta}
\usepackage[a4paper,left=21mm,right=21mm,top=19mm,bottom=19mm,headheight=14pt]{geometry}
\usepackage[numbers,square,sort&compress]{natbib}
\usepackage{fancyhdr}
\usepackage[bottom]{footmisc}
\usepackage[colorlinks,linkcolor=blue!58!black,citecolor=blue!58!black,urlcolor=blue!58!black]{hyperref}
\usepackage{bookmark}
\newcommand{\bibdoi}[1]{\href{https://doi.org/#1}{doi:\,#1}}
\numberwithin{equation}{section}
\numberwithin{figure}{section}
\newtheorem{theorem}{Theorem}[section]
\newtheorem{lemma}[theorem]{Lemma}
\newtheorem{proposition}[theorem]{Proposition}
\newtheorem{corollary}[theorem]{Corollary}
\newcommand{\ii}{\mathrm i}
\newcommand{\dd}{\,\mathrm d}

\let\standardtheorem\theorem
\renewcommand{\theorem}{\Needspace{5\baselineskip}\standardtheorem}
\hypersetup{pdfauthor={Huichao Wang and Quan Wang},pdftitle={Acoustic binding and modulational instability in two-layer compressible Stokes waves},pdfsubject={Two-scale Bloch spectrum of a free-surface Euler flow}}
\title{\bfseries Acoustic Binding and Modulational Instability\\ in Two-Layer Compressible Stokes Waves}
\author{Huichao Wang\textsuperscript{1} and Quan Wang\textsuperscript{2,*}\\[4pt]
\small\textsuperscript{1}School of Science, Xuchang University, Xuchang, Henan 461000, China\\
\small\textsuperscript{2}College of Mathematics, Sichuan University, Chengdu 610065, China}
\date{}
\begin{document}
\maketitle
\begingroup
\renewcommand{\thefootnote}{}
\setlength{\footnotemargin}{0pt}
\footnotetext[0]{%
 \textsuperscript{1}\,\href{mailto:huichao87@qq.com}{\nolinkurl{huichao87@qq.com}}\\
 *Corresponding author: \href{mailto:xihujunzi@scu.edu.cn}{\nolinkurl{xihujunzi@scu.edu.cn}}%
}
\endgroup
\vspace{-1.4em}
\begin{quotation}
\small
We determine the low-frequency Bloch spectrum of periodic gravity
waves in two compressible layers with a free surface and infinite
lower depth. On a fixed small amplitude interval, the point spectrum
in a fixed low-frequency disk consists of four eigenvalues on the
carrier scale and up to two acoustic bound states. Conservation
of mass and vertical momentum gives acoustic cutoff separation
of order $k^{5/2}$ for fixed nonzero velocity jump, where $k$
is the Floquet exponent. An analytic coincidence surface gives
the closure of the interval with one bound state. We derive
the reflection law and the localized time response.
Benjamin--Feir growth can coexist with acoustic binding and a band
of exact high-frequency instabilities. On the continued critical
depth the carrier has an instability band of width $\asymp s^2$
and growth of order $s^4$, where $s$ is the wave amplitude. We
resolve the transverse intersections of this critical carrier
threshold with the two acoustic cutoffs. For fixed positive
compressibilities and separated unstable rays, a complex tangential
deformation exhausts the large unstable point spectrum in a right
sector by two reflected simple sequences. Their leading phase speed
is the harmonic mean of the local interfacial phase speed in the
horizontal coordinate. These sequences coexist with the quartic
carrier instability on fixed waves at the positive-compressibility
critical depth.
\end{quotation}
\noindent\textbf{Keywords.} Stokes waves, Benjamin--Feir instability, compressible Euler equations, density jump, Bloch spectrum, acoustic threshold.

\smallskip
\noindent\textbf{MSC 2020.} 35Q31, 35P20, 76B15.

\begingroup
\small
\setcounter{tocdepth}{1}
\hypersetup{linkcolor=black}
\makeatletter
\@starttoc{toc}
\makeatother
\endgroup
\medskip

\section{Introduction}\label{sec:introduction}

\subsection{The spectral problem}

Long sidebands can destabilize small periodic gravity waves. For the deep-water waves constructed by Stokes \cite{Stokes}, Benjamin and Feir \cite{BenjaminFeir} identified this instability. Modulation theory explains the mechanism \cite{Lighthill,Benjamin,Whitham,Zakharov,ZakharovOstrovsky}. Bridges and Mielke \cite{BridgesMielke} and Nguyen and Strauss \cite{NguyenStrauss} proved the instability directly for the Euler equations. Berti, Maspero, and Ventura \cite{BMV} determined the four eigenvalues near zero in deep water. Two trace a closed figure eight, and the other two are imaginary with size $\sqrt{|k|}$. Their finite-depth and critical-depth analyses describe the transition at the Whitham--Benjamin depth \cite{BMVfinite,BMVcritical}. See \cite{DeconinckOliveras,CreedonDeconinck,huryang,firstisola,ChenSu,HurJohnson,ThomasKharifManna} for related spectral and dynamical results.

The fluid has a free surface and a material interface above an infinitely deep lower layer. The density and tangential velocity can jump at the interface. The four eigenvalues in the carrier cone have frequencies of order $k$, the Bloch exponent. When the lower inverse sound speed squared is of order $k$, the acoustic edges have frequencies of order $\sqrt{k}$. An acoustic bound state can meet an edge and leave the finite-energy spectrum while the carrier remains isolated. At short wavelengths the interface also supports Kelvin--Helmholtz instability.

In two-layer free-surface models, the surface and internal waves are coupled \cite{parau,ball,joyce,cgk,duchene,ci,cim,cgs,cgsthree,taklo}. The effects of shear and interface conditions are treated in \cite{gpmod,pullin,lxcs,bv,lannes,MilesVortex,CoulombelSecchi}. For compressible stratified waves see \cite{Lamb,Hines,ogilvie,LeBlondMysak}. We retain the two one-sided pressure variations and the lower acoustic tail. Its vertical decay exponent specifies the continuation at an acoustic edge, as in weighted resolvent methods \cite{JensenKato,JensenNenciuUnified,JensenNenciu,SandstedeScheel}. For variational and boundary-potential formulations see \cite{luke,CraigSulem,Lannes}.

\subsection{Main results}\label{sec:mainresults}

Let $D$ be the flat upper depth, $r=R_i/R_b\in(0,1)$ the
interface density ratio and $d=U_b-U_+$ the flat tangential velocity
jump. The upper and lower inverse sound speeds squared are $\alpha$
and $\varepsilon$, respectively. We write $M_\alpha=\int_0^D
e^{-\alpha z}\dd z$ and use the first surface cosine coefficient
$s$ as physical amplitude. The analytic branch and its nonresonance
conditions are specified in Section~\ref{sec:branch}.

For $k>0$, write $\Lambda=-\ii\omega$, $\Omega=\omega-kU_b$ and
\begin{equation}\label{eq:parameters}
 \varepsilon=k\beta,\quad E_{\rm e}=k(1/\beta+\beta/4),\quad
 \Omega=\sigma\sqrt{E_{\rm e}-k\ell^2/\beta},\quad
 t=k(\beta/2+\ell),\qquad \sigma\in\{+1,-1\}.
\end{equation}
The last two expressions are used near the acoustic edges.
For $\varepsilon=0$ we set $E_{\rm e}=+\infty$. The
conjugated lower mean decays at rate $k\ell$ when $\Re\ell>0$.
At $\ell=0$ a nonzero constant tail is a threshold resonance.
We also use $q=\sqrt k$ and, for the signed cutoff expansion,
$\tau=s/\sqrt k$. Negative Bloch exponents follow by conjugation.
Write $c_g$ and $p_0$ for the first derivative and half the second
derivative of the signed flat carrier frequency at wave number one
and $\varepsilon=0$. Define the limiting long-wave speeds by
\[
 v_\pm=U_+\pm\sqrt{\frac{M_+}{Q+\alpha M_+}},\qquad
 M_+=R_iM_\alpha,\qquad Q=R_i e^{-\alpha D}+\frac{R_i^2}{R_b-R_i},
\]
with coefficients at $\varepsilon=0$. The carrier discriminant
coefficient $A_*$ is defined in \eqref{eq:carrier}.
Algebraic multiplicity is measured by the exact analytic spectral
reduction \cite{GohbergSigal}.

\begin{theorem}\label{thm:fullplane}
Assume a strictly subsonic analytic Stokes branch with a simple
in-phase carrier, no other steady integer resonance, exponentially
localized lower coefficients and $c_g\ne v_\pm$. There exist
$\omega_0,k_0,\varepsilon_0,s_0,C>0$ such that for
$0<k<k_0$, $0\le\varepsilon<\varepsilon_0$ and $|s|\le s_0$ the
finite-energy spectrum in $|\Omega|<\omega_0$ has the following form.
\begin{enumerate}[label=\textup{(\roman*)},leftmargin=*]
\item The cone $|\Lambda|<Ck$ contains four eigenvalues with
algebraic multiplicity. Two are simple and imaginary. The remaining
pair has the form $\Lambda=-\ii k(m\pm\sqrt{\mathcal D_{\rm c}})$,
with $m$ and $\mathcal D_{\rm c}$ real and
\[
 \mathcal D_{\rm c}=-A_*s^2+p_0^2k^2+
 O\bigl(s^4+(\varepsilon+k)(s^2+k^2)\bigr).
\]
\item At each sign $\sigma$, there is exactly one additional simple
eigenvalue with real intrinsic frequency of sign $\sigma$ if and
only if $\varepsilon<\varepsilon_\sigma(s,k)$. It satisfies
$\Omega_\sigma^2=k[1+O(k+s^2)]$. The two cutoffs have the form
$\varepsilon_\sigma=k\mathcal B(\sigma\sqrt{k},s^2)$ with real
analytic $\mathcal B$ and $\mathcal B(0,0)=2$. Near the cutoff
on its bound side,
\[
 E_{\rm e}-\Omega_\sigma^2
 =\frac{(\varepsilon_\sigma-\varepsilon)^2}{8k}
    \bigl[1+O(k+s^2+|\varepsilon-\varepsilon_\sigma|/k)\bigr].
\]
\item For $\varepsilon>0$, the Fredholm essential spectrum in the
disk consists of the real acoustic rays $|\Omega|\ge\sqrt{E_{\rm e}}$.
There are no embedded finite-energy eigenvalues. The endpoint of sign
$\sigma$ is resonant precisely at $\varepsilon=\varepsilon_\sigma$,
where the localized solution operator has a simple rank-one pole in
the signed vertical exponent.
\end{enumerate}
The point-spectrum count is
$4+\sum_{\sigma=\pm1}\mathbf 1_{\{\varepsilon<\varepsilon_\sigma(s,k)\}}$,
uniformly down to $\varepsilon=0$ and without restricting $\varepsilon/k$.
\end{theorem}

\begin{theorem}\label{thm:figure-eight}
On an open subfamily with $r,\alpha>0$, one has $A_*>0$ and $p_0c_g\ne0$.
Fix $0<|s|\le s_0$ and $0\le\varepsilon<\varepsilon_0$.
For positive $k$, the carrier pair has nonzero real parts precisely on
$0<k<b_{\rm c}$ within the range of Theorem~\ref{thm:fullplane}.
At $k=b_{\rm c}$ it collides on the imaginary axis at a nonzero
eigenvalue of algebraic multiplicity two and geometric multiplicity one.
Its conjugate for negative $k$ forms the other loop. The two loops
meet transversely at the origin. Let $k_{\rm peak}$ be the unique
positive maximizer of the growing branch. Then
\[
 b_{\rm c}=\frac{\sqrt{A_*}}{|p_0|}|s|[1+O(\varepsilon+|s|)],\qquad
 k_{\rm peak}=\frac{b_{\rm c}}{\sqrt2}[1+O(\varepsilon+|s|)],\qquad
 \Re\Lambda(k_{\rm peak})=\frac{|p_0|b_{\rm c}^2}{2}
 [1+O(\varepsilon+|s|)] .
\]
For $u=k/b_{\rm c}\in[-1,1]$ use the coordinates
$X=\Re\Lambda/(|p_0|b_{\rm c}^2)$ and
$Y=\Im\Lambda/(-c_g b_{\rm c})$. The two branches satisfy
\[
 X_\pm(u)=\pm |u|\sqrt{1-u^2}\,[1+O(\varepsilon+|s|)],
 \qquad Y_\pm(u)=u+O(\varepsilon+|s|),
\]
uniformly on the closed band. The limiting curve is
$X^2=Y^2(1-Y^2)$, $|Y|\le1$.
\end{theorem}

The leading normalized carrier curve agrees with the deep-water
incompressible curve in \cite[Theorem~1.1]{BMV}. The position of a
loop before normalization depends on $c_g,p_0,A_*$. The difference in
the rest of the low-frequency spectrum is that our two long-wave
eigenvalues are $O(k)$, and the two additional $\sqrt{k}$ modes are
acoustic bound states. Their number changes at the acoustic edges.
For fixed positive $\varepsilon$ they are absent for sufficiently
small $k$, since $\varepsilon_\sigma(s,k)=O(k)$.

\begin{theorem}\label{cor:uniform-high-low}
Work on the focusing subfamily $A_*>0$, $p_0c_g\ne0$ with
$d\ne0$, positive upper compressibility and nonzero flat
velocities. Assume the flat unstable positive-harmonic ray at
$\varepsilon=0$ is separated from its reflection. Set
$\varepsilon=2h$, $a=|s|$ and $\gamma_{\rm c}=|p_0|/\sqrt{A_*}$.
Let $a_*(h)$ be the carrier-neutral amplitude at $k=h$.
Then $a_*(h)=\gamma_{\rm c}h+O(h^2)$. In the coordinates
\[
 x=(k-h)/h^{5/2},\qquad y=(a-a_*(h))/h^{5/2},
\]
the neutral carrier curve $x=x_{\rm c}(y,h)$ and the two acoustic
cutoffs $x=x_\sigma(y,h)$ satisfy
\[
 x_{\rm c}=\gamma_{\rm c}^{-1}y+O(h),\qquad
 x_\sigma=-4\sigma rM_\alpha d+O(h^{1/2}).
\]
The carrier curve crosses each acoustic cutoff transversely.
At either intersection the transitions occur at distinct frequencies.
The gap count is $4+\sum_{\sigma=\pm1}\mathbf 1_{\{x>x_\sigma\}}$.
The carrier grows for $x<x_{\rm c}$ and is imaginary for
$x\ge x_{\rm c}$. On their respective sides of the curves,
\[
 \Re\Lambda_{\rm grow}
 =\sqrt{2}|p_0| h^{11/4}\sqrt{x_{\rm c}-x}\,[1+O(h)],
 \qquad
 \sqrt{E_{\rm e}}-|\Omega_\sigma|
 =\tfrac14 h^{7/2}(x-x_\sigma)^2[1+O(h)].
\]
On any fixed bounded set of $(x,y)$ there exist $c,h_0>0$
such that for $0<h<h_0$ the same Bloch fiber also contains at least
$c/h$ distinct simple eigenvalues with $\Re\Lambda\ge c/h$.
\end{theorem}

On the same subfamily, a second coexistence regime is
$\varepsilon=\beta k$, $s=ak$ with $a>|p_0|/\sqrt{A_*}$ and
$\beta\in[2-2d_0,2-d_0]$ for a fixed sufficiently small $d_0>0$.
For small $k$ this fiber has a growing carrier, two simple acoustic
bound states and at least $c/k$ simple eigenvalues with
$\Re\Lambda\ge c/k$. See Sections~\ref{sec:coexistence}
and \ref{sec:uniform-high-band}.

\begin{theorem}
\label{thm:fixed-wave-exact}
Fix positive compressibilities and a sufficiently small analytic
Stokes branch with nonzero flat velocity jump in the setting
with strictly subsonic background, nonzero flat velocities and
a simple unstable flat ray separated from its reflection. Fix sufficiently small $\varepsilon>0$ independently
of $s,k$. Let $\Lambda^0_{n,k}$ be the simple positive-harmonic
flat eigenvalue on the unstable ray at these compressibilities.
At the interface $z=I(x)$ let $u_j^\tau$ be the steady tangential
velocity, $R_j^I$ the one-sided density and $\gamma_j$ the inverse
sound speed squared. Let $c_s(x)$ continue the simple unstable
flat root of
\[
 \sum_{j=+,-}\frac{R_j^I(c-u_j^\tau)^2}
                       {\sqrt{1-\gamma_j(c-u_j^\tau)^2}}=0 ,
\]
with each square root of positive real part at the flat root.
Set $g_s(x)=\sqrt{1+I_x(x)^2}$ and define
\[
 a_s(x)=c_s(x)/g_s(x),\qquad
 a_{\rm eff}(s)=
 \left(\frac{1}{2\pi}\int_0^{2\pi}\frac{\dd x}{a_s(x)}\right)^{-1},
 \qquad a_0=c_s|_{s=0}.
\]
For every fixed sufficiently small real $s$, every
$|k|\le1/2$, and every sufficiently large positive integer $n$,
there is a simple finite-energy eigenvalue
\begin{equation}\label{eq:fixed-wave-location}
 \Lambda_{n,k}(s)=
   \frac{a_{\rm eff}(s)}{a_0}\Lambda^0_{n,k}+O(|s|)
 =-\ii(n+k)a_{\rm eff}(s)+O(1).
\end{equation}
The error bounds are uniform in $n$ and $k$. Half-period translation gives $a_{\rm eff}(s)=a_0+O(s^2)$, and
$\Im a_{\rm eff}(s)>0$. In particular the point-spectral
growth is unbounded on each fixed nonflat wave of this
family, on every Bloch fiber. The linearized evolution cannot
be a strongly continuous semigroup in a Sobolev phase space
that contains these smooth modes with their modal evolution.
\end{theorem}

Theorem~\ref{thm:critical-continuation} determines the sign
of the quartic carrier coefficient on the continued critical
depth. At $A_*=0$ the unstable band has width $\asymp s^2$
and maximal growth $\asymp s^4$ for $\varepsilon=O(s^2)$.
Proposition~\ref{prop:positive-eps-critical} gives the critical
curve at fixed positive lower compressibility. Its small
nonflat waves carry both the quartic-scale carrier instability
and the unbounded unstable sequence on every growing carrier
fiber, as in Corollary~\ref{cor:critical-and-exact}.
Theorem~\ref{thm:tail-sign} proves that the nonanalytic lower
tail correction is strictly positive on a small-density family.
Theorem~\ref{thm:uniform-neutral} gives its exact neutral depth
and the band opening uniformly across the lower incompressible
limit. The unique band starts at the origin. Theorem~\ref{thm:sector-exhaustion} exhausts the large
unstable point spectrum in a right sector by two reflected
simple sequences and identifies their limiting directions.

Theorem~\ref{thm:quartic-joint} resolves the interaction at
$|s|\asymp\sqrt{\varepsilon}$. The depth, rather than a
quadratic-scale amplitude correction, unfolds the carrier
crossing. Two distinct acoustic thresholds cross the
quartic-scale carrier edge. Theorem~\ref{thm:signedsplit} uses the
mass and vertical momentum balances to show that their order
persists on a fixed amplitude interval and that their
separation is of order $k^{5/2}$. Proposition~\ref{prop:acoustic-coincidence}
gives the velocity-jump surface on which the five-eigenvalue
interval closes. Corollary~\ref{cor:critical-and-exact} gives a uniform band
of exact fast unstable modes on these same waves.

\subsection{Proof strategy and organization}

The proof uses Bloch decomposition and analytic spectral reduction \cite{Kuchment,Kato}. At low frequency we retain the acoustic tail in the boundary system. Translation and reflection justify the odd-carrier normalization. A second mean normalization excludes roots between the carrier cone and the edges on a fixed amplitude interval. At high frequency we control the Dirichlet trace pencil down to the lower incompressible limit. With both compressibilities positive, a complex tangential deformation makes the leading interfacial phase speed constant. Tangential analyticity then transfers the eigenvalues to the real wave.

Section~\ref{sec:model} formulates the Euler problem, constructs the Stokes branch, and derives the flat acoustic dispersion. Section~\ref{sec:low-spectrum} counts the low-frequency eigenvalues and treats scattering. Section~\ref{sec:joint-response} gives the joint thresholds and the localized time response. Section~\ref{sec:high-mechanisms} derives the short-wave instability and confines its spectral directions. Section~\ref{sec:exact-spectrum} proves quantitative coexistence and constructs the unbounded sequence of exact unstable eigenvalues.

\section{Euler model, Stokes waves and the flat spectrum}\label{sec:model}

\subsection{Governing equations and parameters}
Normalize gravity and carrier wave number to one. In the moving coordinate $x\in\mathbb R/(2\pi\mathbb Z)$, the boundaries are $z=S(x)$ and $z=I(x)$. The upper flat depth is $D>0$ and the lower layer extends to $z=-\infty$. Set $\gamma_+=\alpha\ge0$, $\gamma_-=\varepsilon\ge0$. The laws $\dd\log\rho_j/\dd H_j=\gamma_j$ and $\dd P_j=\rho_j\dd H_j$ give constant density when $\gamma_j=0$. In each open layer,
\[
 \partial_t\rho_j+\nabla\cdot(\rho_j\mathbf U_j)=0,\qquad
 \partial_t\mathbf U_j+(\mathbf U_j\cdot\nabla)\mathbf U_j
      =-\nabla(H_j+z),\qquad \operatorname{curl}\mathbf U_j=0.
\]
With $\mathbf U_j=(u_j,w_j)$ and superscript denoting trace, the kinematic row is $Z_t+u_j^Z Z_x=w_j^Z$ on each adjacent side. With zero atmospheric pressure and no tension, $P_+=0$ at $S$ and $P_+=P_-$ at $I$.

The flat velocities are $U_+$ and $U_b$, with $d=U_b-U_+$. The interface densities are $R_i,R_b$ with $r=R_i/R_b\in(0,1)$. Hydrostatics gives $R_+(z)=R_i e^{-\alpha z}$, $R_s=R_i e^{-\alpha D}$ and $R_-(z)=R_b e^{-\varepsilon z}$. Use the lower far-field weight for acoustic energy and fixed positive density bounds in the upper strip.
\begin{figure}[htbp]
\centering
\begin{tikzpicture}[x=1cm,y=.8cm,>=Stealth,font=\small]
 \fill[teal!9] (0,0) rectangle (9,1.55);
 \fill[blue!11] (0,-1.35) rectangle (9,0);
 \draw[thick,teal!65!black] (0,1.55)--(9,1.55) node[right] {$z=D$};
 \draw[thick,blue!65!black] (0,0)--(9,0) node[right] {$z=0$};
 \node at (3,.8) {Upper layer, $R_i e^{-\alpha z}$};
 \node at (3,-.62) {Lower half-plane, $R_b e^{-\varepsilon z}$};
 \node at (7.1,.8) {$U_+$};
 \node at (7.1,-.62) {$U_b$};
 \draw[->] (7.1,-.85)--(7.1,-1.7) node[below] {$z\to-\infty$};
 \draw[<->] (-.35,0)--(-.35,1.55) node[midway,left] {$D$};
\end{tikzpicture}
\caption{The flat reference configuration. Pressure is continuous across the interface, and the densities and tangential velocities can jump.}
\label{fig:geometry}
\end{figure}
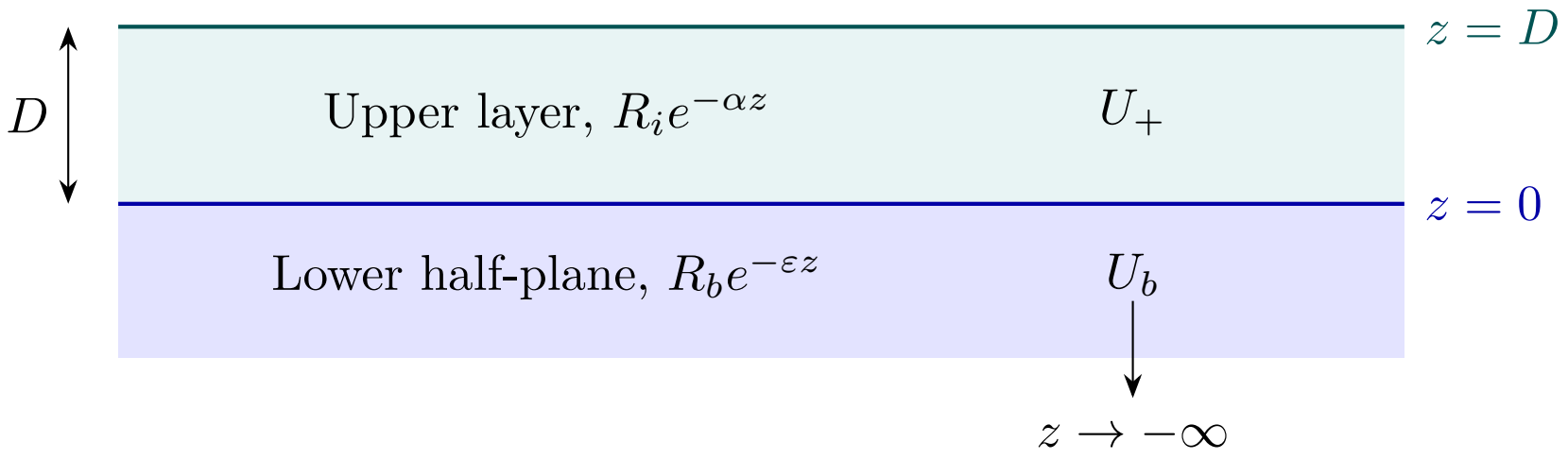
Figure~\ref{fig:geometry} shows the flat geometry and the one-sided density profiles.

\subsection{The linearized Bloch problem}\label{sec:bloch}
In either layer let $R,\mathbf U,P$ denote the steady density, velocity and pressure. For perturbations with factor $e^{\Lambda T+\ii kx}$ and periodic amplitudes, set $\Lambda=-\ii\omega$, $D_k=\partial_x+\ii k$ and $\nabla_k=(D_k,\partial_z)$. The velocity amplitude is $\nabla_k\phi$. Linearized Bernoulli and mass conservation give the enthalpy $h$ and flux $J$:
\begin{equation}\label{eq:bulk}
 h=-(\Lambda+\mathbf U\cdot\nabla_k)\phi,\qquad
 J=R(\nabla_k\phi+\gamma h\mathbf U),\qquad
 \nabla_k\cdot J+\Lambda R\gamma h=0.
\end{equation}
For a steady graph $z=Z(x)$ displaced by the amplitude $\zeta$, the linearized kinematic condition in upward flux form is $J_z^Z-Z_x J_x^Z=G$, where
\begin{equation}\label{eq:kin}
 G=\Lambda(R\zeta)^Z+D_k((Ru\zeta)^Z),
\end{equation}
Here $u$ is the steady horizontal velocity and superscripts denote graph traces. Steady mass conservation gives $\partial_z(Rw-Z_xRu)|_Z=-\partial_x[(Ru)^Z]$, yielding the derivative term in $G$. The Lagrangian pressure $(Rh+P_z\zeta)^Z$ vanishes at the surface and is continuous at the interface. Tangency makes the enthalpy trace in \eqref{eq:bulk} tangential.

A finite-energy mode solves these homogeneous equations with nonzero amplitudes and finite bulk integrals of $R(|\nabla_k\phi|^2+\gamma|h|^2)$ and finite graph $L^2$ norms. In flattened coordinates we use the Piola mass flux, which preserves divergence and normal flux. Write $\Pi$ for horizontal mean and $e_S,e_I$ for the means of the two graph displacements.

In the flat lower layer the harmonic with horizontal wave number $k$ has vertical exponents $\varepsilon/2\pm\sqrt{k^2+\varepsilon^2/4-\varepsilon\Omega^2}$, where $\Omega=\omega-kU_b$. The physical exponent $t$ is the one with the plus sign and positive real part of the square root. For $k>0$, put $q=\sqrt{k}$ and, when $\varepsilon>0$, set
\[
 \beta=\varepsilon/k,\qquad E_{\rm e}=k(1/\beta+\beta/4),
 \qquad \ell=t/k-\beta/2 .
\]
Near the edge of sign $\sigma\in\{+1,-1\}$,
$\Omega=\sigma\sqrt{E_{\rm e}-k\ell^2/\beta}$.
Conjugation by $e^{-\varepsilon z/2}$ makes the tail $e^{k\ell z}$.
A nonzero constant tail in the conjugated variable at $\ell=0$ is a threshold resonance.
For $\varepsilon=0$ set $t=k$ and $E_{\rm e}=+\infty$. Negative Bloch exponents follow by conjugation.

\subsection{An analytic family with positive density ratio}\label{sec:branch}

The analysis applies to even analytic Stokes branches with an isolated simple in-phase carrier, no other steady integer resonance, and exponential convergence of the lower coefficients to their far field in a fixed weight. We construct such a family by simple-eigenvalue bifurcation
\cite{CrandallRabinowitz,CraigNicholls,bmvDN}. See
\cite{HaziotEtAl,ConstantinStrauss,ConstantinVarvaruca} for broader
existence and continuation results.

Fix $D>0$ and $U_b\ne0$ with $nU_b^2\ne1$ for all integers $n\ge1$. Set $R_b=1$ and vary $r$. After choosing the enthalpy origin, $\dd(P_+/r)/\dd H=e^{\alpha H}$. Match the lower reference pressure to the flat upper pressure at $z=0$. Use the normalized surface pressure and the physical interface pressure jump. These rows are analytic at $r=0$ and preserve independent Bernoulli offsets and the prescribed lower far field.

For fixed graphs and upper speed, solve for odd correction potentials $\Phi_j$. Bernoulli gives the density as an analytic exponential of $-z-U_j\partial_x\Phi_j-|\nabla\Phi_j|^2/2$ plus a constant. Flattening gives an elliptic Neumann problem. Oddness excludes the constant mode in both layers. For a small fixed exponential weight the lower nonzero-mode inverses are uniform as $\varepsilon\to0$. At $\varepsilon=0$ the $n$th Green kernel is bounded by $|n|^{-1}e^{-|n||y-z|}$ and its reflected term. Weighted derivative and trace estimates give the Sobolev inverse. After division by the flat density, the graph terms and localized potential derivatives enter analytically at high Sobolev order. The implicit function theorem gives analytic potential solutions.

At $r=\alpha=\varepsilon=0$ the pressure derivative is triangular. The lower symbol is $|n|U_b^2-1$ for $n\ne0$ and $-1$ for $n=0$, with an inverse gaining one derivative. At $I=0$ the upper dispersion is $\omega_{\rm int}^2=k\tanh(kD)$. The first harmonic is simple and transverse in the upper speed. The decrease of $\tanh(kD)/k$ excludes the other steady resonances. Fix the surface mean with the upper Bernoulli constant. The zero-mean even upper derivative has a one-dimensional kernel and a complement inverse gaining one derivative. Both positive principal symbols persist, so the complementary inverse remains analytic. Lyapunov--Schmidt reduction gives the analytic branch with first surface cosine coefficient $s$, on a positive open range of $r,\alpha$ for small $\varepsilon\ge0$. Half-period translation sends $s$ to $-s$, and the weighted lower inverse gives uniform localization.

Write $M_\alpha=\int_0^D e^{-\alpha z}\dd z$. In expansions about the incompressible endpoint, coefficients are evaluated at $\varepsilon=0$ unless otherwise indicated.
Let $c_g$ and $p_0$ be the first and half the second wave-number derivative of the signed flat carrier frequency at wave number one and $\varepsilon=0$. Define the limiting long-wave speeds by
\[
 M_+=\int_0^D R_+(z)\dd z,\qquad Q=R_s+\frac{R_i^2}{R_b-R_i},\qquad
 v_\pm=U_+\pm\sqrt{M_+/(Q+\alpha M_+)} ,
\]
using endpoint values.

\subsection{A positive-density family outside the smallness restriction}
\label{sec:finitealpha}
\begin{proposition}\label{prop:finitealpha}
There are strictly subsonic analytic Stokes branches with positive
density ratio, large finite upper depth, and $\alpha$ near $1/4$
in the normalization above, satisfying strict steady subsonicity,
carrier nonresonance and the separation of the carrier and long-wave speeds. On these branches every centered
speed disk containing the three limiting speeds also contains the
upper acoustic value $U_+-\alpha^{-1/2}$.
\end{proposition}

For an independent construction, fix $\alpha=1/4$ and set $r=0$
at the starting point. Fix $U_b^2=2$ and take $\varepsilon=0$
at the endpoint. Use the normalized upper pressure row
of Section~\ref{sec:branch}. The lower interface can be
eliminated since its steady operator has symbol $|n|U_b^2-1$
for $n\ne0$, and symbol $-1$ on constants. The upper problem
has a rigid bed. For a flat wave number $n>0$ let $B$ denote
the square of the intrinsic phase speed. Define
\[
 L_{n,D}(B)=\frac{1}{R_s}
   \min_{f\in H^1(0,D),\, f(D)=1}
       \int_0^D R_+(z)
           \bigl(n^{-2}|f'|^2+(1-\alpha B)|f|^2\bigr)\,\dd z
 \qquad (0\le B\le\alpha^{-1}),
\]
where $R_+$ and $R_s$ in this normalized rigid-bed problem
are divided by $r$ before taking $r=0$. The minimizer
has $f'(0)=0$ and solves the upper enthalpy equation.
Integration by parts gives $L_{n,D}(B)=f'(D)/n^2$.
The free-surface condition is $L_{n,D}(B)=B$.
The minimum is positive at $B=0$, zero at $B=\alpha^{-1}$,
and analytic in $B$ near any strictly subsonic value.
Differentiation at the minimizer gives
\[
 L_{n,D}'(B)=-\alpha R_s^{-1}\int_0^D R_+|f|^2\,\dd z.
\]
Thus $n=1$ selects a unique $B_D$ in $(0,\alpha^{-1})$,
and the speed derivative is nonzero because $U_+=\sqrt{B_D}>0$.
For $n>1$ the functional evaluated at the $n=1$ minimizer is
strictly smaller, since its derivative is not identically zero.
Hence $L_{n,D}(B_D)<B_D$, excluding every other steady upper
harmonic.

For the group speed and the separation, consider real wave
number $\xi$ near one and put $b=\omega_{\rm int}^2$. The two
vertical exponents are
\[
 \lambda_\pm=(\alpha\pm\sqrt{\alpha^2+4(\xi^2-\alpha b)})/2 .
\]
Near $(\xi,b)=(1,1)$ they are distinct with
$\lambda_-<0<\lambda_+$. The bottom condition fixes the
solution proportional to
$e^{\lambda_+ z}-(\lambda_+/\lambda_-)e^{\lambda_-z}$.
Thus its upper logarithmic derivative tends to $\lambda_+$
as $D\to\infty$, with two derivatives in $(\xi,b)$, by
the exponential factor $e^{-(\lambda_+-\lambda_-)D}$.
The limiting surface equation $\lambda_+=b$ is equivalent
there to $b=\xi$, and its derivative with respect to $b$
in the form $\lambda_+-b$ is
$-1-\alpha/(\lambda_+-\lambda_-)\ne0$.
The finite-depth branch therefore tends to $b(\xi)=\xi$
with two derivatives. This gives $U_+\to1$, $c_g\to1/2$
and $p_0\to1/8$ for the signed frequency $U_+\xi-\sqrt{b(\xi)}$.
Also $M_+/(Q+\alpha M_+)$ tends to $\alpha^{-1}$ at $r=0$
since $Q=R_s$ and $R_s+\alpha M_+=R_i$ in normalized
variables. Therefore $v_+\to3$ and $v_-\to-1$.
These distinct limits yield $c_g\ne v_\pm$ at large fixed
$D$. Moreover $U_+-\alpha^{-1/2}\to-1$, so its modulus
is strictly less than $v_+$ for all sufficiently large $D$.
Every centered speed disk containing $v_+$ then contains
this upper acoustic value.

Fix such a finite $D$. The projected steady elliptic inverses
are bounded by strict subsonicity and the nonresonance just
proved. The large harmonic gain follows from the upper
elliptic principal symbol and the lower symbol
$|n|U_b^2-1$. In the even class, with the free-surface mean
fixed by the Bernoulli constant, the wave-number-one kernel is
one-dimensional and the derivative with respect to $U_+$
is transverse by $L_{1,D}'(B_D)-1<0$. The same analytic
Lyapunov--Schmidt construction as in Section~\ref{sec:branch}
therefore gives the Stokes branch for small positive $r$,
for $\alpha$ near $1/4$, and for small $\varepsilon\ge0$.
The strict inequalities above persist. This proves
Proposition~\ref{prop:finitealpha}. It supplies a family for
the exact eigenvalue count, without requiring a sign of
the nonlinear carrier coefficient on this family.

\subsection{Flat dispersion and acoustic cutoffs}\label{sec:flat}

\begin{lemma}\label{thm:flat}
For all sufficiently small $k>0$, the flat $k$-harmonic has precisely one cutoff near each of the two acoustic edges. The cutoff values of the lower inverse sound speed squared are
\begin{equation}\label{eq:flatcutoff}
 \varepsilon_\sigma^0(k)
 =2k+8\sigma rM_\alpha d\,k^{5/2}
       -4rM_\alpha d^2 k^3+O(k^{7/2}).
\end{equation}
In a fixed local $(\beta,\ell)$ neighborhood of each cutoff, there is a unique simple bound state for $\varepsilon<\varepsilon_\sigma^0(k)$, a threshold resonance at equality, and no finite-energy state on the other side. On the bound side,
\begin{equation}\label{eq:flatgap}
 E_{\rm e}-\Omega_\sigma^2
 =\frac{(\varepsilon_\sigma^0(k)-\varepsilon)^2}{8k}
   \left[1+O\left(k+\left|\beta-\varepsilon_\sigma^0(k)/k\right|\right)\right].
\end{equation}
If $d\ne0$, the interval between the cutoffs has width
$16rM_\alpha |d|k^{5/2}+O(k^{7/2})$. The only bound state there has intrinsic frequency of sign $\operatorname{sgn}d$. For an identically vanishing jump the cutoffs coincide at $2k$, and the gap branch has $\Omega^2=k$ exactly.
\end{lemma}

\begin{proof}
Put $b=(\omega-kU_+)^2=(\Omega+kd)^2$. If $h$ is the upper Eulerian enthalpy perturbation and $e_I$ the interface displacement, the upper equation and boundary conditions give
\[
 h''-\alpha h'-(k^2-\alpha b)h=0,\qquad
 h'(D)=b h(D),\qquad h'(0)=b e_I .
\]
Let $f$ solve the same differential equation with $f(D)=1$ and $f'(D)=b$. Set
\[
 \mathcal J(b,k^2)=
 \frac{\int_0^D e^{-(\alpha-b)y}f(y)\,\dd y}{f(0)}.
\]
For $b=O(k)$, this is analytic and equals $M_\alpha+O(k)$. The identity
\[
 (f'-bf)'-(\alpha-b)(f'-bf)=(k^2-b^2)f
\]
and the free-surface condition give the exact response
\begin{equation}\label{eq:upper}
 \mathcal H:=\frac{h(0)}{e_I}
       =\frac{1}{1+(b-k^2/b)\mathcal J}.
\end{equation}
In particular $\mathcal H=1$ at $b=k$, for every $D,\alpha$.

The lower solution on the physical sheet is proportional to $e^{tz}$, and the interface condition gives $h_-'(0)=\Omega^2e_I$. Continuity of Lagrangian pressure therefore yields the dispersion residual
\begin{equation}\label{eq:flatres}
 F_\sigma^0(k,\beta,\ell)=
 \frac{1-T^2}{\beta T}-r(\mathcal H-1),\qquad T=\beta/2+\ell .
\end{equation}
Since $\Omega^2/t-1=(1-T^2)/(\beta T)$ and $b/k$ stays away from zero, the residual is analytic in $(\sqrt{k},\beta,\ell)$. At $(0,2,0)$ its $(\beta,\ell)$ derivatives are $(-1/2,-1)$. The implicit function theorem gives the cutoff and unique local real root. Integration in $\beta$ gives
\[
 \ell=\tfrac12(\varepsilon_\sigma^0/k-\beta)
              [1+O(k+|\beta-\varepsilon_\sigma^0/k|)].
\]
Finite energy requires $\ell>0$. At $\ell=0$ the lower amplitude for $e_I=1$ is nonzero, giving a threshold resonance. In the adjacent propagation interval neither lower oscillation has finite energy. With both amplitudes zero the interface condition gives $e_I=0$ and the upper solution is trivial. For $\ell>0$, $\partial_\ell F_\sigma^0\ne0$ and $\partial_\ell\Omega\ne0$ give temporal simplicity and the root expansion gives \eqref{eq:flatgap}.

At $\beta=2,\ell=0$ one has
\[
 b=k(1+2\sigma d\sqrt k+d^2k),\qquad
 b-k^2/b=4\sigma d\,k^{3/2}-2d^2k^2+O(k^{5/2}).
\]
Insert this in \eqref{eq:upper}--\eqref{eq:flatres} and use
$\partial_\beta F_\sigma^0=-1/2+O(k+|\beta-2|)$. This gives \eqref{eq:flatcutoff}. If $d=0$, then $\ell=1-\beta/2$ gives $t=k$ and $b=\Omega^2=k$, which solves the residual exactly.
\end{proof}

\begin{figure}[htbp]
\centering
\begin{tikzpicture}[x=1.03cm,y=.92cm,>=Stealth,font=\small]
 \draw[->] (-.2,0)--(10.2,0) node[right] {$\varepsilon$};
 \draw[thick,blue!60!black] (3.15,-.15)--(3.15,.2);
 \draw[thick,blue!60!black] (6.8,-.15)--(6.8,.2);
 \node[below] at (3.15,-.17) {$\varepsilon_-^0(k)$};
 \node[below] at (6.8,-.17) {$\varepsilon_+^0(k)$};
 \node at (1.6,.57) {Two bound states};
 \node at (4.98,.57) {One bound state};
 \node at (8.48,.57) {No bound state};
 \node[blue!60!black] at (4.97,1.19) {$\varepsilon_+^0-\varepsilon_-^0\sim 16 r M_\alpha d\,k^{5/2}$};
\end{tikzpicture}
\caption{The two flat acoustic cutoffs for a positive velocity jump $d$. The isolated state in the middle interval has positive intrinsic frequency. Each marked endpoint is a resonance in its own acoustic channel.}
\label{fig:cutoffs}
\end{figure}
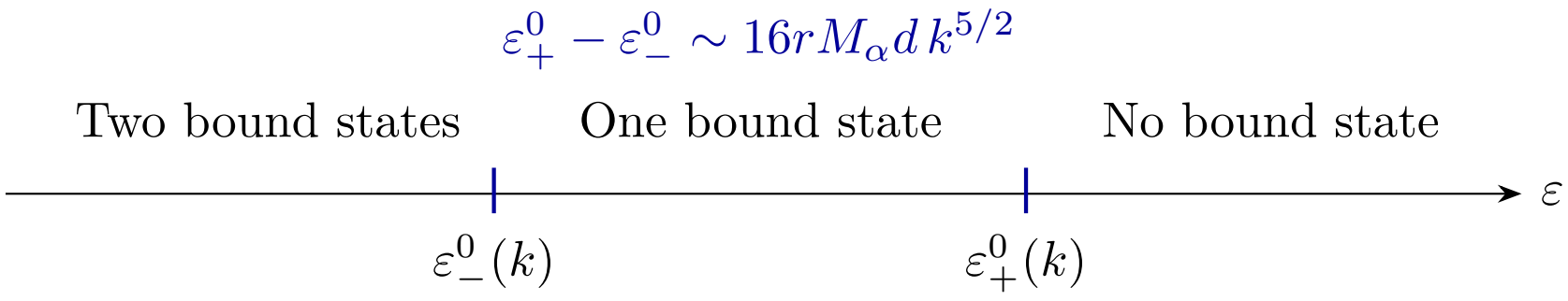
Figure~\ref{fig:cutoffs} shows the two flat cutoff values for $d>0$.

\section{The low-frequency spectrum}\label{sec:low-spectrum}

\subsection{Reduction at the acoustic edges}\label{sec:uniform}

\begin{lemma}\label{thm:uniform}
There exist $s_0,k_0>0$ such that for $0<k<k_0$ and $|s|\le s_0$, each edge has a unique exact cutoff $\beta_\sigma(s,k)$ near $2$. The two cutoffs are restrictions of a single analytic function of signed $q$ and $s^2$. With $\beta_\sigma^0=\varepsilon_\sigma^0/k$,
\begin{equation}\label{eq:shift}
 |\beta_\sigma(s,k)-\beta_\sigma^0(k)|\le C\,s^2 .
\end{equation}
There is one simple bound state when $\beta<\beta_\sigma(s,k)$, a one-dimensional threshold resonance at equality, and no bound state when $\beta>\beta_\sigma(s,k)$. There is no embedded finite-energy eigenvalue in the adjacent real propagation window. Writing $\varepsilon_\sigma=k\beta_\sigma(s,k)$, on the bound side
\begin{equation}\label{eq:uniformgap}
 E_{\rm e}-\Omega_\sigma^2
 =\frac{(\varepsilon_\sigma-\varepsilon)^2}{8k}
 \big[1+O(k+s^2+|\beta-\beta_\sigma(s,k)|)\big].
\end{equation}
The two cutoffs have a common limit $2+O(s^2)$. The amplitude radius and the neighborhoods in $(\beta,\ell)$ are independent of $k$.
\end{lemma}

Keep $s$ independent of $k$ and use
\begin{equation}\label{eq:scales}
 W=\Omega/q=\sigma\sqrt{1/\beta+\beta/4-\ell^2/\beta}.
\end{equation}
Choose the analytic branch of $W$ near $(\beta,\ell)=(2,0)$ for each $\sigma$. Then $W$ is bounded away from zero.

\subsubsection{The upper mean constraint}

Set $\phi_+=m_+/q+\psi_+$ with zero-mean $\psi_+$. Solve the bulk and Neumann rows with a scalar bulk residual against a fixed smooth profile of integral one. At $q=s=0$, subsonicity and Poincar\'e's inequality give coercivity on the complement of constants. Flattening and analytic perturbation give the inverse for small $q,s$.

For $m_+/q$ the Bloch gradient is $(\ii q m_+,0)$ and the enthalpy is
\[
 h(m_+/q)=\ii(W+q(U_b-u))m_+.
\]
Steady mass conservation cancels the divergence of the constant convective input at zero Bloch exponent. The projected data are analytic at $q=0$. The integrated bulk row, divided by $q$, sets the scalar residual to zero:
\begin{equation}\label{eq:meanupper}
 q^{-1}\left[
  \Pi G_S-\Pi G_I+
  \ii k\int\Pi Q_x\,\dd y+
  \Lambda\int\Pi(Z_yR\gamma h)\,\dd y
 \right]=0,
\end{equation}
where $Q_x$ is the horizontal Piola mass flux and $Z_y$ is the flattening Jacobian. Each term is divisible by $q$ since $\Pi D_k=\ii k\Pi$ and $\Lambda=O(q)$. At the flat limit, $h_0=\ii W m_+$ and \eqref{eq:meanupper} becomes
\begin{equation}\label{eq:meanlimit}
 R_i e_I-R_s e_S=\alpha h_0\int_0^D R_+(z)\,\dd z .
\end{equation}
The free-surface row is $e_S=h_0$. Hydrostatics gives $R_s+\alpha\int_0^D R_+(z)\dd z=R_i$, so \eqref{eq:meanlimit} gives $h_0=e_I$.

\subsubsection{The lower acoustic tail}

In the lower half-plane use
\begin{equation}\label{eq:lowerdec}
 \phi_-=\phi_0(\zeta_I)+(m_-/q)\,[e^{tz}+\phi_{\rm loc}] .
\end{equation}
In a fixed exponentially decaying space, $\phi_0$ solves the bulk equation with prescribed nonmean flux. For $\phi_{\rm loc}$ the data are the operator difference applied to $e^{tz}$ and the negative of its nonmean flux. Thus the bracket solves the bulk equation with zero nonmean flux. The far-field residual vanishes on \eqref{eq:parameters}.

At $q=s=0$ the zero-mode inverse integrates twice from $-\infty$, leaving the upper mean flux free. Use a positive weight rate below both the first nonzero horizontal wave number and the coefficient decay rate. The zero-mode kernels are polynomial times exponential, and the nonzero Neumann kernels give uniform derivative gains. A Neumann series gives joint analyticity near $t=k=\Lambda=s=0$.

The bare-tail gradient has factors $t,k=O(q^2)$ and its enthalpy divided by $q$ is analytic. The localized data vanish at $s=0$ and are divisible by $q^2$ after \eqref{eq:scales}: at $t=k=0$ the constant-potential bulk term is proportional to $\varepsilon\Lambda^2$, since mass conservation cancels the term linear in $\Lambda$ and tangency cancels its conormal trace. Thus the data are $O(sq^2)$. The mean upward flux $E$ of the unit bracket in \eqref{eq:lowerdec} satisfies
\[
 E=q^2\,[R_b T+O(s)],\qquad T=\beta/2+\ell ,
\]
where the bracket is analytic. The mean flux of $\phi_0$, integrated from depth, is
$-\ii k\int\Pi Q_x\dd y-\Lambda\int\Pi(Z_yR\gamma h)\dd y$.
Consequently the remaining mean boundary row, divided by $q$, is analytic. At the flat limit it reads
\[
 R_b T m_-=-\ii W R_b e_I .
\]
The lower enthalpy trace is $\ii W m_-=(W^2/T)e_I$.

\subsubsection{Boundary complement and the limiting mean block}

Retain $(e_S,e_I,m_+,m_-)$ and the two folded carriers. The subsonic bulk forms control $\int(|f'|^2+n^2|f|^2)$ and give order-$|n|$ boundary forms, whereas gravity has order zero. This gives a one-derivative gain at high harmonics. Integer nonresonance gives invertibility on the remaining complementary modes. The inverse persists under small analytic perturbations and commutes with reflection at $k=\omega=0$.

At $q=s=0$ the mean block is explicit. The upper mean compatibility and free-surface equations give $h_0=e_I$ by \eqref{eq:meanlimit}; the lower mean-tail relation gives interface enthalpy $(W^2/T)e_I$. The remaining pressure residual with interface mean one is
\begin{equation}\label{eq:leading}
 \frac{W^2}{T}-1=\frac{1-T^2}{\beta T}.
\end{equation}
The three eliminated mean pivots are nonzero near $(\beta,\ell)=(2,0)$.

\subsubsection{Translation, parity, and normalization of the odd carrier}

Use the signed acoustic chart
\[
 k=q^2,\quad \varepsilon=\beta q^2,\quad \Omega=qW,\qquad
 W=\sqrt{1/\beta+\beta/4-\ell^2/\beta},
\]
with the positive real determination of $W$ near $(2,0)$. Keep $s$ independent of $q$. After the interior solves and the noncarrier elimination in Section~\ref{sec:uniform}, denote the four-mean and two-carrier blocks by
\[
 \mathbb M=\begin{pmatrix} U&L\\ N&D_{\rm c}\end{pmatrix}.
\]
Use the even and odd carrier directions in that order. The mean rows use the normalized compatibility conditions already described. The carrier rows are not yet scaled. All entries are analytic in $q,s,\beta,\ell$. Half-period translation makes the diagonal blocks even and the mixed blocks odd in $s$.

\begin{lemma}\label{lem:fixed-amplitude-normalization}
The matrix obtained by dividing the odd carrier row and odd carrier column by $q$ extends analytically to $q=0$, with $s$ an independent variable. Its carrier block at $q=s=0$ is invertible. After this normalization, both mean--carrier blocks are $O(s)$.
\end{lemma}

\begin{proof}
At $q=0$ mass conservation and tangency cancel the stationary forcing from a constant upper mean enthalpy. The forcing $\partial_x((Ru\zeta)^Z)$ reverses displacement parity in the potential, and $-\mathbf U\cdot\nabla$ reverses it back in the pressure trace. The lower localized field has the same parity rule, with constant mean-tail pressure. On odd displacement the averaged kinematic and enthalpy terms vanish. The averaged upper flux coefficient is $k/q=q$ and the lower localized coefficients are $k/q$ and $\Lambda\varepsilon/q$, all zero at the endpoint. Thus the odd column of $L$ and odd row of $N$ vanish at $q=0$, also after the reflection-preserving complement elimination.

With mean inputs zero, the nonmean pressure equations and complement inverse are analytic in independent $(k,\omega,\varepsilon,s)$ and use only the localized lower inverse. At $k=\omega=0$ the translation derivative is an odd null vector. For $s\ne0$ its first harmonic is of size $s$ in the odd carrier direction. Its graph means vanish and its lower potential is localized. Adjust the upper potential by a constant to meet the projected normalization, leaving enthalpy unchanged. Complement elimination gives
\[
 (D_{\rm c})_{\rm oo}(0,0,\varepsilon,s)=0
\]
also at $s=0$ by analyticity.

Reflection maps $(k,\omega)$ to $(-k,-\omega)$ at fixed $\varepsilon,s$, with $\phi\mapsto-\phi(-x,y)$ and $\zeta\mapsto\zeta(-x)$. Both first derivatives of the odd--odd entry vanish at zero. Substituting $k=q^2$, $\omega=qW+q^2U_b$ gives divisibility by $q^2$. Mixed-parity carrier entries vanish at $q=0$ and have a factor $q$. The normalized mean--carrier blocks vanish at $s=0$ by Fourier decoupling, hence are $O(s)$.

At $q=s=0$ the even--even entry vanishes by the carrier condition. The opposite nonzero temporal derivatives of the signed harmonics and $W\ne0$ give nonzero normalized off-diagonals in the cosine--sine basis. Their negative product is the determinant, independently of the odd--odd entry. Analytic invertibility is uniform on a smaller edge neighborhood.
\end{proof}

\subsubsection{The mean residual and its roots}\label{sec:edge-residual}

Let hats denote the normalized carrier row and column blocks. The exact mean Schur complement is
\[
 U-\widehat L\,\widehat D_{\rm c}^{-1}\widehat N .
\]
Each normalized mixed block is $O(s)$, and $U(q,s)-U(q,0)=O(s^2)$ by half-period translation. At $q=s=0$ the mean pivots give \eqref{eq:leading}; they remain invertible for small independent $(q,s)$. Fixing the interface mean to one, the scalar interface pressure residual, normalized by $R_b$, therefore satisfies
\begin{equation}\label{eq:uniformresid}
 \mathcal F(q,s,\beta,\ell)-\mathcal F(q,0,\beta,\ell)
       =s^2\mathcal E(q,s^2,\beta,\ell)
\end{equation}
Here $\mathcal E$ and its $\beta,\ell$ derivatives are bounded on a fixed product neighborhood. For $q>0$ write $\mathcal F_\sigma(\ell)=\mathcal F(\sigma q,s,\beta,\ell)$. The divisions are invertible for $q\ne0$, so this is the exact residual.

Let $\mathcal B(q,s^2)$ be its unique real cutoff at $\ell=0$. Reflection and conjugation give reality in real parameters; half-period translation gives the even dependence on $s$. The limiting derivative in $\beta$ is $-1/2$ at $(q,s,\beta,\ell)=(0,0,2,0)$. The analytic implicit function theorem and \eqref{eq:uniformresid} give
\[
 \mathcal B(q,s^2)=\mathcal B(q,0)+s^2 H(q,s^2)
\]
with analytic $H$. The physical cutoffs for $q=\sqrt{k}>0$ are $\mathcal B(q,s^2)$ and $\mathcal B(-q,s^2)$, because the sign of $q$ reverses $\Omega$ while $k,\varepsilon,s$ are unchanged. It follows that both normalized cutoffs converge to the same function $\mathcal B(0,s^2)=2+O(s^2)$.
Reflection and conjugation give a real residual on the real variables. Its limiting $(\beta,\ell)$ derivatives are $(-1/2,-1)$, so the implicit function theorem gives the cutoff and a unique real root $\ell$. Equation \eqref{eq:uniformresid} gives \eqref{eq:shift}. Integrate the root derivative from the cutoff and use $E_{\rm e}-\Omega^2=k\ell^2/\beta$ to obtain \eqref{eq:uniformgap}. The normalized tail is $-\ii W/T$ at $s=q=0$ and stays nonzero. Thus the threshold resonance is one-dimensional.

Density conjugation and interior elliptic estimates reduce the far field to a constant-coefficient equation with exponentially decaying forcing. Its zero channel is a decaying particular solution plus the two homogeneous exponentials, or a constant and a linear function at threshold. The other channels lie in the localized complement. For $\Re\ell>0$ only the decaying exponential is admissible. For $\Re\ell=0$ finite energy requires $m_-=0$, while any reduced kernel has nonzero tail. This excludes embedded eigenvalues. On the gap side, $\partial_\ell\mathcal F_\sigma\ne0$ and $\partial_\ell\Omega\ne0$ make the eigenvalue simple.

\subsubsection{Conservation and the splitting of the cutoffs}\label{sec:signedcutoffs}

\begin{theorem}\label{thm:signedsplit}
The acoustic cutoff satisfies
\[
 \mathcal B(q,a)=2+q^2 C(q,a),\qquad a=s^2,
\]
with analytic $C$. Thus the coefficient $S_0$ of $k^{3/2}s^2$
in the signed separation is zero, and
\begin{equation}\label{eq:signedsplit}
 \varepsilon_+(s,k)-\varepsilon_-(s,k)
   =k^{5/2}\bigl(16rM_\alpha d+O(s^2+k)\bigr).
\end{equation}
For each fixed $d\ne0$ the sign is that of $d$ on a sufficiently
small fixed amplitude interval, uniformly as $k\to0^+$.
\end{theorem}

\begin{proof}
Set $\beta=2$, $\ell=0$, so that $k=t=q^2$, $\varepsilon=2q^2$
and $\omega=q+q^2U_b$. The mean interface displacement is fixed
to one. Write $(u_j,w_j)=\mathbf U_j$ and let $Z$ be either
steady graph. Use the comparison field
\[
 \zeta^0_Z=1-\ii Z_x,\qquad
 \phi^0_+=-\ii/q+\ii U_b-w_+-\ii u_+-\ii qz,\qquad
 \phi^0_-=-\ii e^{q^2z}/q-w_--\ii(u_--U_b).
\]
The lower exponential is the exact far-field mode. Locally, with
$A=\partial_z+\ii\partial_x$, the velocity and enthalpy variations
are
\[
 \nabla_k\phi_j^0=-A\mathbf U_j+(q,-\ii q)+O(q^2),\qquad
 h_j^0=-A H_j+O(q^2),
\]
where $H_j$ is the steady enthalpy, $\nabla H_j=-\nabla(z+|\mathbf U_j|^2/2)$.
The expansion follows from the Bloch derivative of the gauge
and $\ii\omega\phi_j^0$ in \eqref{eq:bulk}.
Thus $\delta R^0=-A R_j+O(q^2)$. Translating the steady mass
and kinematic equations gives the order-zero cancellation.
The order-$q$ mass terms are
$(q,-\ii q)\cdot\nabla R_j+\ii q A R_j=0$; the order-$q$
kinematic terms cancel since $(q,-\ii q)\cdot(-Z_x,1)
=-\ii q(1-\ii Z_x)$. The pressure variation is
$-A P_j+O(q^2)$, so the Lagrangian pressure rows satisfy
their stationary translation identities up to $O(q^2)$.

In the lower layer the residual after subtraction of the flat
tail is $O(q^2)$ in a fixed localized norm. Indeed the remaining
terms are localized steady derivatives or coefficient differences
times the Taylor remainders of $e^{q^2z}$, which are bounded in a
smaller exponential weight. After the projected solves and
complementary elimination, the comparison field has residual
$O(q)$ in the normalized system: the integrated mean rows
and the odd row divide the raw $O(q^2)$ residuals by $q$.
The bordered inverse in Section~\ref{sec:edge-residual} therefore
gives an $O(q)$ difference in the normalized unknowns.
In physical variables the difference has a possible order-one
odd carrier displacement, since its coordinate was multiplied
by $q$. Its lift at $q=0$ is a horizontal translation: it has
zero means and belongs to the one-dimensional odd kernel from
Lemma~\ref{lem:fixed-amplitude-normalization}. For $s\ne0$
this kernel is generated by the steady translation derivative.
The constant potential corrections carry no order-one velocity
or enthalpy. Consequently the leading physical perturbation is
a common vertical translation and a horizontal translation
of the two layers. We use this for $s\ne0$; analyticity gives
the endpoint $s=0$.

For each layer write $M,F,W,J$ for the horizontal mean of the
vertical integrals of $R,Ru,Rw,Ruw$, respectively. Write
$\delta$ for their Bloch variations, including the variations
of the integration limits. The integrated mass and vertical
momentum identities on a layer are
\begin{equation}\label{eq:acoustic-balance}
 -\ii\omega\delta M+\ii k\delta F=0,\qquad
 -\ii\omega\delta W+\ii k\delta J
   +\langle p^L_{\rm top}-p^L_{\rm bottom}\rangle=-\delta M ,
\end{equation}
where $p^L=Rh+P_z\zeta$ on a graph. These follow by
integrating the two conservation laws in conservative form:
the material boundary condition cancels the advective normal
flux. The upper free-surface pressure variation is zero.

In the lower equations use excess integrals. Subtract the
flat lower tail $C_-e^{q^2z}$ of the exact bordered solution
and integrate the difference down to infinity. Its reference
interface displacement is $e_{\rm ref}=\ii q C_-$, so the
reference Lagrangian pressure at $z=0$ is zero. One may first
subtract the two balances on layers truncated at a common
depth. The differences of their lower boundary fluxes tend to
zero by exponential localization. This gives
\eqref{eq:acoustic-balance} for the excess quantities with
lower interface pressure $\langle p^L_-\rangle$.
The reconstruction above bounds all excess integrands in a
fixed localized norm. At $q=0$, both
$\delta F$ and $\delta W$ vanish in the upper and excess
lower integrals. Horizontal translations give averages of
total $x$ derivatives. Vertical translation leaves the upper
integrals unchanged; in the lower half-plane its contribution
equals the far-field integrand, which is removed by the reference
displacement $e_{\rm ref}\to1$.
Hence $\delta F,\delta W=o(1)$, and $\delta J$ stays bounded.
Equation~\eqref{eq:acoustic-balance}, with $k/\omega=O(q)$,
gives $\delta M=o(q)$ and $\langle p^L_\pm\rangle=o(q)$.

The scalar bordered residual is the difference of these mean
pressures divided by $R_b$. Its analyticity gives
$\mathcal F(q,s,2,0)=O(q^2)$, including $s=0$. The nonzero
$\beta$ derivative from Section~\ref{sec:edge-residual}
gives the asserted analytic factor $q^2$ in $\mathcal B-2$.
Taking its odd part and using the flat coefficient in
\eqref{eq:flatcutoff} gives \eqref{eq:signedsplit}.
\end{proof}

\subsection{The carrier and long-wave cluster}\label{sec:cone}

Write $\Lambda=-\ii kV$.

\begin{lemma}\label{thm:cone}
Assume strict steady subsonicity, $c_g\ne v_\pm$ and the branch hypotheses of Section~\ref{sec:branch}. Fix $C>\max\{|c_g|,|v_+|,|v_-|\}$. For sufficiently small $k>0$, $|s|$, and $\varepsilon\ge0$, the cone $|\Lambda|<Ck$ contains exactly four eigenvalues with algebraic multiplicity. Two are simple and imaginary. Write $m$ for the mean carrier speed and $\mathcal D_{\rm c}$ for the square of the half-difference of the two carrier speeds. For a real coefficient $A_*$, this pair is $\Lambda_\pm=-\ii k(m\pm\sqrt{\mathcal D_{\rm c}})$, with
\begin{equation}\label{eq:carrier}
 \mathcal D_{\rm c}=-A_*s^2+p_0^2k^2+
        O\big(s^4+(\varepsilon+k)(s^2+k^2)\big).
\end{equation}
The bounds are independent of $\varepsilon/k$ and also hold after up to two applications of $k\partial_k$ at fixed $\varepsilon$. On a positive-density-ratio open subfamily, $A_*>0$ and $p_0c_g\ne0$. On this subfamily the unique positive band edge and growth maximum satisfy
\[
 b_{\rm c}=\frac{\sqrt{A_*}}{|p_0|}|s|\,[1+O(\varepsilon+|s|)],\quad
 k_{\rm peak}=\frac{b_{\rm c}}{\sqrt2}[1+O(\varepsilon+|s|)],\quad
 \max\Re\Lambda=\frac{|p_0|b_{\rm c}^2}{2}[1+O(\varepsilon+|s|)].
\]
The carrier pair traces a closed figure eight. The nonzero band-edge collisions have algebraic multiplicity two and geometric multiplicity one.
\end{lemma}

\subsubsection{The two mean potentials}

For the lower solve put $\kappa=\varepsilon+k$, $\theta=\varepsilon/\kappa$, and $x_0=k/\kappa$. Use $\theta,x_0$ as independent analytic variables near $\theta+x_0=1$, $\theta,x_0\ge0$. The physical slow exponent is $t=\kappa T$, with
\[
 T=\frac{\theta+\sqrt{\theta^2+4x_0^2(1-\varepsilon(V-U_b)^2)}}2 .
\]
Its real part is bounded below near the physical segment. Use the local solution $\phi_0$ plus a scalar multiple of $\phi_1=e^{ty}+\phi_{\rm loc}$. The localized inverse is analytic in independent $t$ by subtracting the far-field residual. Let $L=\Pi(Q_y(\phi_0)-G)$ be the mean-flux defect, $E=\Pi Q_y(\phi_1)$ the unit-tail mean flux, and $P=(Rh(\phi_1))^I$ its pressure trace. The lower pressure is the localized pressure row minus $P E^{-1}L$. The solve accounts for all energy modes in the cone. For zero flux the lower form is coercive there, since $|\Lambda|\|\phi\|\le C\|D_k\phi\|$ and compressible terms have relative bound $O(\varepsilon)$.

Subscripts $\mathrm{e},\mathrm{o}$ denote the reflection-even and reflection-odd sectors. Integrating the localized mass equation gives a factor $k$ in $L$, and reflection gives a second factor on odd input. Thus $L_{\rm e}=kL_1$ and $L_{\rm o}=k^2L_2$. The unit-tail output vanishes at $t=k=0$ for all small $\varepsilon$. Reflection makes $E,P_{\rm o}$ even in $k$ and $P_{\rm e}$ odd. The $t$ derivative of $E$ at the joint endpoint is $R_b$. The differentiated tail is $y$ plus a localized correction, and the incompressible mean flux is constant up to the interface. Consequently
\[
 E=R_bt+O(\kappa^2),\qquad P_{\rm e}=O(k),\qquad
 P_{\rm o}=tP_{\rm o}^{(1)}+O(\kappa^2).
\]
The variation of $R_b$ from its endpoint value is included in the remainder.

Use $m_+/k+\psi_+$ for the upper potential, with $\psi_+$ of zero
spatial mean. The projected Neumann inverse from
Section~\ref{sec:uniform} is uniform on any fixed bounded complex
speed disk. Indeed the bulk operator on the projected space tends
to the steady operator at $(k,s,\varepsilon)=(0,0,0)$, uniformly
in $V$ there, because $\omega=kV$. Its steady horizontal principal
coefficient is $1-\alpha U_+^2>0$. The Bloch gradient and enthalpy
of the constant input $m_+/k$ have respective factors
$\ii m_+$ and $\ii(V-U^x_+)m_+$, where $U^x_+$ is the local
horizontal velocity. As in \eqref{eq:meanupper}, the integrated
mass residual is divisible by $k$. Retain this residual divided
by $k$ as an equation and retain $m_+$ as an unknown.

In the flat limit write $a_V=V-U_+$, so $h_0=\ii a_V m_+$.
The mean compatibility, free-surface pressure and interface
pressure rows have the limiting form
\begin{equation}\label{eq:subsonicmean}
 \begin{aligned}
 0&=-\ii a_V(R_s e_S-R_i e_I)-M_+(1-\alpha a_V^2)m_+,\\
 e_S&=\ii a_V m_+,\qquad
 (R_b-R_i)e_I=-R_i\ii a_Vm_+ .
 \end{aligned}
\end{equation}
At $s=0$ the tail contribution to the mean enthalpy is
$O(k^2/(\varepsilon+k))$ by the flux and pressure bounds above. Eliminating the two elevations in
\eqref{eq:subsonicmean} uses the free-surface and interface gravity
coefficients, which are separated from zero. The resulting
coefficient of $m_+$ is exactly
\begin{equation}\label{eq:subsonicpoly}
 (Q+\alpha M_+)a_V^2-M_+.
\end{equation}
In particular the apparent upper acoustic singularities
$a_V=\pm\alpha^{-1/2}$, for $\alpha>0$, are ordinary points
of the limiting determinant, with value $Q/\alpha>0$ in
\eqref{eq:subsonicpoly}. The calculation also includes $a_V=0$,
since it never divides by $a_V$.

\subsubsection{Cancellation in the normalized characteristic matrix}

Retain the two boundary means, the upper mean potential and its compatibility equation, and the even and odd carrier directions. Eliminate the noncarrier pressure complement in the regular operator, which uses the upper pressure plus the localized lower pressure. This inverse follows from flat nonresonance and the positive high-frequency pressure symbols. Eliminating the lower scalar tail next gives $K=K_0-g\widetilde E^{-1}l$. If $Q_0$ denotes the complement projection and $B_Q$ its regular block, then $\widetilde E=E-LQ_0B_Q^{-1}Q_0P$. The same elimination gives
\[
 \widetilde E=R_bt+O(\kappa^2),\quad
 g_{\rm e}=O(k),\quad g_{\rm o}=tg_*+O(\kappa^2),\quad
 l_{\rm e}=k l_1,\quad l_{\rm o}=k^2 l_2 .
\]
The row $l$ is independent of the tail exponent. For the odd output, reflection removes a first-order $k$ term, and the constant-potential identity removes a first-order $\varepsilon$ term at $k=t=0$.

At fixed $V$, simultaneous reflection and $k\mapsto-k$ leave $m_+$ even because the signs of the potential and $k$ cancel in $m_+/k$. The integrated flux and time terms reverse before division by $k$, making the divided row even. The other mean rows and elevations are even, so their odd-carrier couplings have factor $k$. At $k=0$ the translation mode is odd, with zero upper mean compatibility, localized lower potential and nonzero retained odd coordinate for $s\ne0$. Thus $(K_0)_{\rm oo}$ vanishes there, including at $s=0$ by analyticity. Reflection gives divisibility by $k^2$ for this entry and $k$ for mixed entries. Dividing the odd row and column by $k$ transforms the rank-one term into
\[
 \begin{pmatrix}kg_{\rm e}/\widetilde E\\g_{\rm o}/\widetilde E\end{pmatrix}
      \begin{pmatrix}l_1&l_2\end{pmatrix}.
\]
Since $\widetilde E/\kappa=R_bT+O(\kappa)$, this is analytic in the scaled variables. The two components in the column tend to $0$ and $g_*/R_b$ at $\kappa=0$. Thus the entire normalized matrix at $\kappa=0$ is independent of $\theta,x_0$.

\subsubsection{Counting and following the roots}

Let $p(\varepsilon)$ be half the second wave-number derivative of the signed flat carrier at wave number one, with $p(0)=p_0$. At $s=\kappa=0$ the mean and carrier blocks decouple even after normalization. By \eqref{eq:subsonicmean}--\eqref{eq:subsonicpoly} and differentiation of the signed folded carriers, the determinant is a zero-free analytic factor times $(V-c_g)^2(V-v_+)(V-v_-)$. Fixed contours count $2+1+1$ roots uniformly on the angular segment. Reflection and conjugation keep the isolated long-wave speeds real. The first two carrier contour moments give the center and squared half-difference, analytic in the scaled variables and even in $s$. Independence of the angles at $\kappa=0$ and $\mathcal D_{\rm c}(0,\varepsilon,k)=p(\varepsilon)^2k^2+O(k^4)$ give \eqref{eq:carrier}. The derivative bounds follow from $k\partial_k\kappa=k$, $k\partial_k\theta=-\theta x_0$ and $k\partial_kx_0=\theta x_0$.

At $r=\alpha=0$ the normalized problem is triangular. The lower pressure row has no root in the cone and the upper carrier is the one-layer finite-depth carrier. For fixed sufficiently large $D$, \cite[Theorem~2.5]{BMVfinite} gives $A_*>0$, and the gravity dispersion formula gives $p_0c_g\ne0$. The analytic branch and matrix extend these conditions to positive $r,\alpha$.

With these signs, \eqref{eq:carrier} confines all small positive band edges to $k\asymp |s|$. There $\partial_k\mathcal D_{\rm c}>0$, giving one cutoff. At the collision the determinant is a nonvanishing analytic factor times $(V-m)^2-\mathcal D_{\rm c}$. Its $k$-derivative at fixed $V=m$ is nonzero. A two-dimensional kernel would make every first derivative of the determinant vanish, by the cofactor formula. For squared growth $G=-k^2\mathcal D_{\rm c}$,
\[
 G'/(2k)= A_*s^2-2p_0^2k^2+O((\varepsilon+|s|)s^2).
\]
It has opposite signs on the two sides of a small interval about $b_{\rm c}/\sqrt2$, and the derivative bounds imply strict decrease inside that interval. This gives the unique peak. The contour moments give $m=c_g+O(s^2+\kappa)$ and
$\partial_k(-km)=-c_g+O(s^2+\kappa)$. For fixed $s,\varepsilon$,
the scaled variables have limits at $k=0^+$, so $m$ and
$\mathcal D_{\rm c}$ do too. At that limit $m\ne0$ and
$\mathcal D_{\rm c}<0$ on the focusing subfamily. The two outgoing
slopes at the origin are therefore distinct, with real parts
$\pm\sqrt{-\mathcal D_{\rm c}|_{k=0^+}}$ and common nonzero
imaginary part $-m|_{k=0^+}$. Conjugation supplies the other
loop. The monotonicity of $-km$ excludes further crossings.
This proves Lemma~\ref{thm:cone}.

To obtain the uniform shape of Theorem~\ref{thm:figure-eight},
write $b=b_{\rm c}$ and $\eta=\varepsilon+|s|$. For $0\le k\le b/2$,
\eqref{eq:carrier} and the expansion of $b$ give
$-\mathcal D_{\rm c}=p_0^2(b^2-k^2)+O(\eta b^2)$, with
$b^2-k^2\ge3b^2/4$. For $b/2\le k\le b$, the
$k\partial_k$ bound gives
$\partial_k\mathcal D_{\rm c}=2p_0^2 k+O(\eta b)$.
Integrate from the exact zero at $b$ and use
$b^2-k^2\ge b(b-k)$ to obtain
\[
 -\mathcal D_{\rm c}=p_0^2(b^2-k^2)[1+O(\eta)]
 \quad(0\le k\le b).
\]
Taking the square root and using $m=c_g+O(\eta)$ gives the
claimed scaled coordinates for positive $k$. Conjugation gives
the formulas for negative $k$.

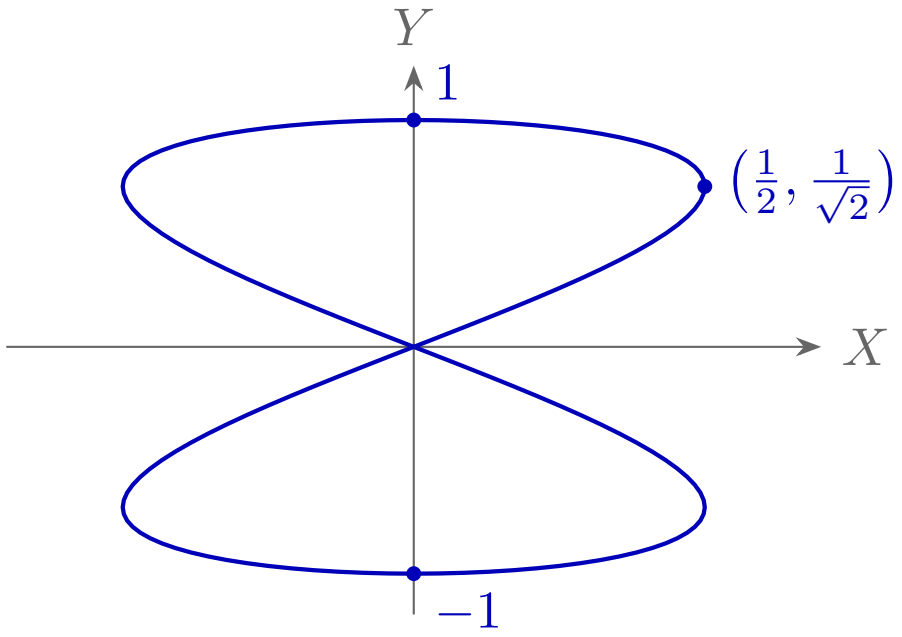
\begin{figure}[htbp]
\centering
\begin{tikzpicture}[x=3.85cm,y=1.5cm,>=Stealth,font=\small]
 \draw[->,gray!80!black] (-.70,0)--(.70,0) node[right] {$X$};
 \draw[->,gray!80!black] (0,-1.18)--(0,1.24) node[above] {$Y$};
 \draw[blue!72!black,thick] plot[domain=0:360,samples=145,variable=\ang]
   ({sin(\ang)*cos(\ang)},{cos(\ang)});
 \fill[blue!72!black] (0,1) circle (1.4pt) node[above right] {$1$};
 \fill[blue!72!black] (0,-1) circle (1.4pt) node[below right] {$-1$};
 \fill[blue!72!black] (.5,{1/sqrt(2)}) circle (1.4pt)
   node[right] {$\bigl(\tfrac12,\tfrac1{\sqrt2}\bigr)$};
\end{tikzpicture}
\caption{The limiting carrier curve $X^2=Y^2(1-Y^2)$ in the coordinates
of Theorem~\ref{thm:figure-eight}. The ends of the band are at $Y=\pm1$.}
\label{fig:carrier-limit}
\end{figure}
The scaled maximum is $X=1/2$ on each loop of Figure~\ref{fig:carrier-limit}.

\subsection{The carrier transition near the one-layer critical depth}

Let $D_{\rm WB}$ be the one-layer critical depth of
\cite{BMVfinite,BMVcritical}. Fix $U_b\ne0$ with
$nU_b^2\ne1$ for every positive integer $n$. Use the local
branch of Section~\ref{sec:branch} at depths near $D_{\rm WB}$
with fixed mean surface elevation, and write $a=s^2$.

\subsubsection{An analytic lower bound for the quartic coefficient}

\begin{lemma}\label{lem:quartic-sign}
The coefficient $\eta_{\rm WB}(D_{\rm WB})$ in
\cite[Eq.~(1.20)]{BMVcritical} is strictly positive.
\end{lemma}

\begin{proof}
Put $t=\tanh D$, $P=(9t^4-10t^2+9)/(8t^3)$,
$H=D-(t+D(1-t^2))^2/(4t)$ and
$N=(3-t^2)/2+3D(1-t^2)^2/(4t)$. By
\cite[Eq.~(1.1)]{BMVfinite} the root equation is $PH=N$. A rational bracket for the root is
\[
 \frac{34}{25}<D_{\rm WB}<\frac{137}{100},
 \qquad \frac{876}{1000}<t<\frac{879}{1000}.
\]
Indeed the degree-twelve exponential sum at $2D$, with tail bounded by $(2D)^{13}/(13!(1-2D/14))$, gives
$87639/10^5<t(34/25)<87640/10^5$ and
$87869/10^5<t(137/100)<87870/10^5$. Substitution in $P,H,N$
gives the following one-sided bounds:
\[
\begin{array}{c|ccc}
 D & P & H & N\\ \hline
 34/25 & <12311/10^4 & <9549/10^4 & >11785/10^4\\
 137/100 & >1224/10^3 & >9664/10^4 & <11748/10^4
\end{array}
\]
The products give opposite signs of $PH-N$ at the endpoints.

Write the numerator in \cite[Eq.~(1.20)]{BMVcritical} as
$\sum_{j=0}^8 w_j(D,t)P_j(t)$. Here $P_j$ is the polynomial
in $t=c_D^2$ in the $D^j$ term after removing the factor $w_j$:
\[
\begin{split}
 (w_0,\ldots,w_4)
 &= (t^8,-8Dt^7,4D^2t^6,-8D^3t^5,2D^4t^4),\\
 (w_5,\ldots,w_8)
 &=(-8 D^5(1-t^2)^2t^3,\ 4D^6(1-t^2)^4t^2,\
    -8D^7(1-t^2)^6t,\ -D^8(1-t^2)^8).
\end{split}
\]
The prefactor of this numerator is positive. In fact the
factor raised to the power $-4$ in the prefactor is $-4tH(D)$.

For clarity, the rational inequalities used on the polynomials
are given below. The middle columns bound $P_j(877/1000)$ and
the last column bounds $\sup_{7/8\le t\le1}|P'_j(t)|$.
\[
\begin{array}{c|rr|r}
 j & \text{lower} & \text{upper} & \text{derivative bound}\\ \hline
 0 & -30894 & -30893 & 570000\\
 1 & -8311  & -8310  & 480000\\
 2 & 12249  & 12250  & 1920000\\
 3 & 25546  & 25547  & 610000\\
 4 & 79549  & 79550  & 790000\\
 5 & 17868  & 17869  & 260000\\
 6 & 14705  & 14706  & 170000\\
 7 & 1472   & 1473   & 20000\\
 8 & -824   & -823   & 10000
\end{array}
\]
These are integer comparisons. For $P_j(t)=\sum_{\ell=0}^m
p_\ell t^\ell$, the first two compare
$\sum_\ell p_\ell877^\ell1000^{m-\ell}$ with the indicated
multiples of $1000^m$. For the derivative column use
\[
 |P'_j(1-u)|\le
 \sum_{k=1}^m \frac{k}{8^{k-1}}
       \left|\sum_{\ell=k}^m\binom{\ell}{k}p_\ell\right|,
 \qquad 0\le u\le\tfrac18,
\]
by the binomial identity. Thus the estimates are exact rational
inequalities on the interval.

Since $|t-877/1000|<1/500$, the table gives
$P_0>-32100$, $P_1<-7300$, $P_2>8400$, $P_3<26800$,
$P_4>77900$, $P_5<18400$, $P_6>0$, $P_7<1600$ and $P_8<0$.
The root bracket gives
\[
 \begin{gathered}
 w_0<9/25,\quad -w_1>21/5,\quad w_2>13/4,\quad
 -w_3<11,\quad w_4>4,\\
 -w_5<3/2,\qquad -w_7<1/50 .
 \end{gathered}
\]
For instance these bounds follow by replacing $t$ by $7/8$ or
$22/25$ and $D$ by $34/25$ or $137/100$ in each nonnegative factor.
The $j=6,8$ terms are nonnegative. The other terms yield
\[
 \sum_{j=0}^8 w_jP_j>
 -\tfrac9{25}32100+\tfrac{21}5 7300+\tfrac{13}4 8400
 -11\cdot26800+4\cdot77900-\tfrac32 18400-\tfrac1{50}1600
 =35572>0.
\]
This proves the asserted sign from the explicit coefficient formula.
\end{proof}

\subsubsection{The continued critical depth}

\begin{theorem}\label{thm:critical-continuation}
For small $r,\alpha\ge0$ there is a unique analytic depth
$D_*(r,\alpha)$ near $D_{\rm WB}$ at which $A_*=0$.
There $v:=\partial_D A_*>0$. Define $B_*,L_0$ at this depth by
\[
 \mathcal D_{\rm c}=-B_* a^2+L_0 ak+p^2 k^2+O((a+k)^3),
 \qquad \varepsilon=0,\qquad p=p_0|_{D_*}.
\]
Then $B_*>0$ for all sufficiently small $r,\alpha\ge0$ and
$L_0=O(r+\alpha)$. In particular, at $D=D_*$ and
$0\le\varepsilon\le Ms^2$ for fixed $M$, the small-amplitude
carrier exhibits a figure eight with band and growth scales
$s^2$ and $s^4$ as specified below.

Fix $M,Y<\infty$ and $\delta>0$. For $r,\alpha$ sufficiently
small and $0<a\ll1$, set $D=D_*+ay$, $|y|\le Y$ and
$0\le\varepsilon\le Ma$. If $B_*+vy\ge\delta$,
there is exactly one positive unstable carrier interval adjoining
$k=0$. With its reflection it gives one figure eight, with
$b_{\rm c}\asymp s^2$ and $\max\Re\Lambda\asymp s^4$.
If $B_*+vy\le-\delta$, all eigenvalues in the carrier cluster
are imaginary.

For $\varepsilon=0$, let $D_{\rm band}(a)$ and $D_{\rm org}(a)$
denote the zero of the minimum of $\mathcal D_{\rm c}$ in the local
positive carrier window including $k=0^+$, and the zero of
$\mathcal D_{\rm c}|_{k=0^+}$, respectively. With $L_-=\max\{-L_0,0\}$,
\[
 \begin{split}
 D_{\rm org}(a)&=D_*-\frac{B_*}{v}a+O(a^2),\\
 D_{\rm band}(a)&=D_*-\frac{B_*+L_-^2/(4p^2)}{v}a+O(a^2).
 \end{split}
\]
There is no positive unstable interval below $D_{\rm band}(a)$
and exactly one above it. If $L_0<0$, the interval is detached
from the origin at depths strictly between the two thresholds.
It produces two disjoint loops after reflection. If $L_0>0$,
the depth thresholds coincide for small $a$, and the interval
adjoins the origin above the threshold.
\end{theorem}

\begin{proof}
The steady inverses in Section~\ref{sec:branch} persist locally in
$D$ by flattening the strip to fixed depth. At $r=\alpha=\varepsilon=0$
write $f(\xi)=\sqrt{\xi T(\xi)}$, $T(\xi)=\tanh(D\xi)$.
Concavity of $T$ gives $0<f'(1)<\sqrt{\tanh D}<\sqrt D$, and
$4f^3 f''=-(T-\xi T')^2+2\xi^2T T''<0$. Thus $p_0\ne0$ and
$c_g=\sqrt{\tanh D}-f'(1)$ is nonzero and separated from
$v_\pm=\sqrt{\tanh D}\pm\sqrt D$. These properties persist.

At $r=\alpha=0$ the carrier block is the one-layer block.
Its $A_*$ is a smooth positive factor times the
Whitham--Benjamin function \cite[Eq.~(1.1)]{BMVfinite}.
For transversality, put $t=\tanh D$ and define
\[
 \begin{split}
 P(t)&=(9t^4-10t^2+9)/(8t^3),\\
 H(D)&=D-\tfrac14\bigl(\sqrt t+D(1-t^2)/\sqrt t\bigr)^2,\\
 N(D)&=(3-t^2)/2+3D(1-t^2)^2/(4t).
 \end{split}
\]
The function has the sign of $P-N/H$. At $D=4/3$ one has
$870/1000<t<871/1000$, and at $D=7/5$ one has
$885/1000<t<886/1000$. These bounds follow by inserting
$z=8/3,14/5$ in the exponential Taylor sum through degree
twelve, whose positive tail is at most
$z^{13}/(13!(1-z/14))$. The first interval gives
$H<93/100$, $N>118/100$, $P<126/100$. The second gives
$H>99/100$, $N<117/100$, $P>119/100$. Thus the sign changes.
On $[4/3,7/5]$, use $87/100<t<89/100$.
The parenthesis in $H$ has derivative
\[
 \frac{1-t^2}{\sqrt t}
 \left[\frac32-D\left(2t+\frac{1-t^2}{2t}\right)\right]<0 ,
\]
so $H'>1$ and $0<H<103/100$. Also $N'<0$ since
$\frac{\dd}{\dd D}((1-t^2)^2/t)
 =-4(1-t^2)^2-(1-t^2)^3/t^2$.
Finally $P_D=(1-t^2)(9+10/t^2-27/t^4)/8>-1$ and
$N>110/100$. Consequently $(P-N/H)'>-1+N/H^2>0$.
This proves $\partial_D A_*>0$ at $D_{\rm WB}$.
Analyticity of the contour moments in $D,r,\alpha$ and the
implicit function theorem give the critical depth $D_*$.

The mixed-order structure of the one-layer critical
discriminant \cite[Eq.~(1.2)]{BMVcritical} gives
$L_0|_{r=\alpha=0}=0$. Thus $L_0=O(r+\alpha)$.
In the fixed-mean convention the quartic coefficient at
the one-layer endpoint satisfies
\[
 B_*|_{r=\alpha=0}=B_{\rm BMV}-m_2\partial_D A_*|_{D_{\rm WB}},
 \qquad
 m_2=\frac{\tanh^2 D_{\rm WB}-1}{4\tanh D_{\rm WB}} .
\]
Here $B_{\rm BMV}$ is the coefficient with the depth convention
of \cite{BMVcritical}. In fact the physical mean depth is
$D=D_{\rm BMV}+\langle\eta\rangle$ and
$\langle\eta\rangle=m_2s^2+O(s^4)$ by
\cite[Eq.~(A.2a)]{BMVcritical}. Replacing the amplitude by
its first cosine coefficient has no effect on this quartic
term at $A_*=0$. The critical eigenvalue formula in
\cite[Theorem~1.3]{BMVcritical} gives
$B_{\rm BMV}=e_{22}(D_{\rm WB})\eta_{\rm WB}(D_{\rm WB})/8$
with $e_{22}>0$. Lemma~\ref{lem:quartic-sign} therefore gives
$B_{\rm BMV}>0$. Since $m_2<0$ and $\partial_D A_*>0$,
the fixed-mean coefficient is positive at the one-layer
endpoint and stays positive along $D_*(r,\alpha)$ by analyticity.

Use the coordinates $\kappa=\varepsilon+k$ and
$\theta=\varepsilon/\kappa$ of Section~\ref{sec:cone}.
The common limit at $\kappa=0$ and the flat dispersion expansion give
\[
 \mathcal D_{\rm c}=p_0^2 k^2-a A_*-a^2 B+a\kappa L(\theta)
       +O\bigl(a(a+\kappa)^2+k^2(\varepsilon+k^2)\bigr).
\]
Here $B,L$ depend on $D,r,\alpha$, with $B=B_*$ and $L(0)=L_0$
at $D=D_*$. The remainder has the same bound after up to two
$k\partial_k$ derivatives. At the one-layer critical point
$L$ vanishes for all angles: the upper block is independent of
$\varepsilon$ and its $ak$ coefficient vanishes. Hence the
$C^2$ norm of $L$ on $[0,1]$ tends to zero at that point.

For $k=at$, $\varepsilon=a\lambda$ and $D=D_*+ay$, division
by $a^2$ gives, with coefficients at $D_*$,
\[
 p^2t^2-B_*-vy+(t+\lambda)L\bigl(\lambda/(t+\lambda)\bigr)+O(a).
\]
Set the mixed term to zero at $t=\lambda=0$. If
$B_*+vy\ge\delta$, small $r,\alpha,a$ give a negative
sign on a fixed interval $[0,t_1]$, a positive sign at
$t_2>t_1$, and a positive $t$ derivative on $[t_1,t_2]$.
If $B_*+vy\le-\delta$, the same bounds give positivity
on $[0,t_2]$. The derivative estimate is uniform
for $0\le\lambda\le M$ there. For $k\ge at_2$ the $k^2$ term
dominates $Ca^2+Cak$ by increasing $t_2$ and restricting
the local window. This proves the sign classification
and uniqueness of the band edge when it exists. The growth
$k\sqrt{-\mathcal D_{\rm c}}$ has size at least $ca^2$ at
a fixed $t\in(0,t_1)$ and at most $Ca^2$ throughout the band.

At $\varepsilon=0$ the analytic continuation from $k>0$
has $\partial_k^2\mathcal D_{\rm c}$ bounded below by a
positive constant. The constrained minimizer is either
$0$ or the unique positive stationary point, at $k=O(a)$.
On that range $\partial_D(\mathcal D_{\rm c}/a)=-v+o(1)$
near $D_*$. Both depth thresholds are therefore unique.
For $k=at$, $D=D_*+ay$, the constrained minimum divided
by $a^2$ is $-B_*-vy-L_-^2/(4p^2)+O(a)$, while the value
at $t=0$ is $-B_*-vy+O(a)$. This proves the expansions.
Strict convexity gives the interval classification, and
if $L_0>0$ the constrained minimizer is zero near the
threshold. For a detached band, monotonicity of $-km$
from Section~\ref{sec:cone} places the two reflected loops
in opposite imaginary half-planes.
\end{proof}

\subsubsection{The critical curve at fixed positive lower compressibility}

\begin{proposition}\label{prop:positive-eps-critical}
In the setting of Theorem~\ref{thm:critical-continuation}, fix
small $r,\alpha$. There is an analytic function $D_{\rm f}(\varepsilon)$
such that
\[
 D_{\rm f}(0)=D_*,
 \qquad D_{\rm f}(\varepsilon)
 =D_*+\frac{L(1)|_{D_*}}{v}\varepsilon+O(\varepsilon^2).
\]
For each fixed sufficiently small $\varepsilon>0$, at
$D=D_{\rm f}(\varepsilon)$ and for all sufficiently small nonzero $s$,
the carrier traces one figure eight. There is a positive
$B_{\rm f}(\varepsilon)=B_*+O(\varepsilon)$ such that
\[
 b_{\rm c}=\frac{\sqrt{B_{\rm f}(\varepsilon)}}{|p(\varepsilon)|}
           s^2[1+O_\varepsilon(s^2)],
 \qquad
 \max\Re\Lambda=\frac{B_{\rm f}(\varepsilon)}{2|p(\varepsilon)|}
           s^4[1+O_\varepsilon(s^2)] .
\]
The nonzero collisions have algebraic multiplicity two and geometric
multiplicity one. For each such fixed $\varepsilon$ the amplitude
radius may depend on $\varepsilon$.
\end{proposition}

\begin{proof}
At fixed $\varepsilon>0$ the lower slow exponent with $\omega=kV$,
\[
 t=\frac{\varepsilon+\sqrt{\varepsilon^2+
                    4k^2(1-\varepsilon(V-U_b)^2)}}2,
\]
is even analytic in signed $k$ near zero on the carrier contour.
Choose the root equal to $\varepsilon$ at zero. The normalized
trace system of Section~\ref{sec:cone} extends analytically across
$k=0$: the upper mean and odd carrier rows use the same divisions
by $k$, and the scalar tail inverse is regular at $t=\varepsilon>0$.
Reflection sends $(k,\omega)$ to $(-k,-\omega)$, leaving $V$ fixed
and this tail unchanged. It preserves the unordered carrier speeds
and therefore their contour moments. Half-period translation
gives evenness in $s$. Thus $\mathcal D_{\rm c}$ is analytic in
$(a,k^2)$ at fixed positive $\varepsilon$.

At $k=0^+$ use $\kappa=\varepsilon,\theta=1$ in the analytic
expansion in the proof of Theorem~\ref{thm:critical-continuation}.
The coefficient of $-a$ is
$A_{\rm f}(D,\varepsilon)=A_*(D)-\varepsilon L(1;D)+O(\varepsilon^2)$,
analytic also at $\varepsilon=0$ in this chart. The coefficient
of $-a^2$ tends to $B_*$ at $(D_*,0)$. Since
$\partial_D A_*(D_*)=v>0$, solve $A_{\rm f}=0$ by the implicit
function theorem. On that depth curve, the analytic discriminant is
\[
 \mathcal D_{\rm c}=p(\varepsilon)^2k^2-B_{\rm f}(\varepsilon)a^2
             +O_\varepsilon(a^3+ak^2+k^4).
\]
Here $p(\varepsilon)$ is the dispersion coefficient at the chosen depth.
Lemma~\ref{lem:quartic-sign} and Theorem~\ref{thm:critical-continuation}
give $B_{\rm f}>0$ for small $\varepsilon$. The derivative in $k^2$
is positive near zero, giving a unique simple positive crossing in
$k^2$. For $z=k^2$ the squared growth is
$B_{\rm f} a^2 z-p(\varepsilon)^2 z^2+
O_\varepsilon(a^3 z+az^2+z^3)$, strictly concave in the band.
Its critical point gives the stated maximum. The carrier center
has nonzero speed and is monotone in temporal frequency for small
$k$ by Section~\ref{sec:cone}. The transverse collision and
reflection arguments of that section give the figure eight and
the stated multiplicities.
\end{proof}

\subsubsection{The sign of the long-wave tail correction}
\label{sec:tail-sign}

Use the analytic family of Section~\ref{sec:branch}, with $R_b=1$
and with $D$ near $D_{\rm WB}$. Let
$g_0=\sqrt{\tanh D_{\rm WB}}-
\left.\partial_\xi\sqrt{\xi\tanh(D_{\rm WB}\xi)}\right|_{\xi=1}$
be the one-layer group speed in the moving frame.

\begin{theorem}\label{thm:tail-sign}
Fix $U_b\ne0$, with $nU_b^2\ne1$ for every positive integer $n$
and $U_b\ne g_0$. For example, one may take $U_b=-2$. On the continued critical depth of
Theorem~\ref{thm:critical-continuation}, for sufficiently small
$r>0$ and $\alpha\ge0$, the coefficient $L_0$ is positive.
More precisely, $L_0/r$ extends analytically to $r=0$ and
is strictly positive at $(r,\alpha)=(0,0)$. In particular,
$D_{\rm band}(a)=D_{\rm org}(a)$ in the locally critical family
at $\varepsilon=0$.
\end{theorem}

\begin{proof}
Set $\varepsilon=0$ and $\omega=kV$. Use the pressure pencil on
the surface and interface displacements with gravity minus
the two kinetic contributions. If $B_Z\zeta$ denotes the
kinematic flux in \eqref{eq:kin} on a graph, then
$B_Z^*\phi=Rh$ there for real $k,V$, by integration by parts
in $x$ and tangency. The upper Neumann data enter with signs
$(+,-)$ at the surface and interface, and the lower datum enters
with sign $+$. Thus each eliminated kinetic contribution has
the form of a boundary Neumann inverse between a flux map
and its adjoint. The two gravity coefficients at the flat
state are $R_s$ and $R_b-R_i$.

For the lower conformal coordinate write its imaginary part
as $z+w$, where $w$ is bounded harmonic with trace $-I$.
Flattening and the flat Fourier inverse give an analytic
Dirichlet solve for $w$, with a constant limit at depth.
For the flat inverse the zero harmonic is solved with bounded
value and vanishing derivative at depth. On the nonzero
harmonics use the decaying inverse, and absorb the small
flattening terms by a Neumann series. The harmonic conjugate
of $w$ is periodic because the mean vertical derivative at
depth is zero. The resulting map is proper on the periodic
quotient, locally invertible by closeness of its derivative
to one, and has degree one at depth. Thus it maps the lower
domain conformally onto the lower half-plane. Write $Y(x)$ for
the real boundary coordinate and $X=Y^{-1}$. The formula
$Y'=1+(w_z-I_xw_x)^I$ gives analytic dependence of $Y-x$
on the graph. Evenness makes $X,Y$ odd, with the origin fixed.

In these coordinates the lower Neumann inverse is
$|D_\xi+k|^{-1}$ on Bloch amplitudes, where here
$D_\xi=-\ii\partial_\xi$. The pulled-back datum is
$X'e^{\ii k(X-\xi)}(B_I\zeta_I)\circ X/R_b$.
Its zero Fourier mode, before division by $R_b$, is
$\langle e^{\ii k(x-Y(x))}B_I\zeta_I\rangle$,
where brackets denote the normalized horizontal mean.
Hence the only nonanalytic term of the lower kinetic form is
\[
 -\frac{|k|}{R_b}\,|b(k,V)\zeta_I|^2,\qquad
 b(k,V)\zeta_I
 =\ii R_b\left\langle e^{\ii k(x-Y(x))}
                  \bigl(u_-^I Y'(x)-V\bigr)\zeta_I\right\rangle .
\]
This identity follows by moving $\partial_x$ in
$B_I=-\ii k V R_b+D_k(R_bu_-^I\,\cdot)$ onto the
exponential. The nonzero conformal Fourier modes obey reflection in signed $k$.
Their operator is analytic near zero: continue the pressure trace from
$k>0$ by the regularized lower solve of Section~\ref{sec:cone}, with
$t=k$, and subtract the displayed rank-one term. In analytic
extensions the two factors of the rank-one form are continued separately.

Near $V=g_0$ the normalized upper Neumann inverse is analytic
at $k=0$. To see this, write its constant potential as a
variable divided by $k$, solve the mean-zero problem, and divide
the integrated bulk row by $k$. The limiting mean pivot,
after division by the upper density, is nonzero at the
one-layer endpoint, where it is the strip depth. It stays
nonzero on the small family. The pressure trace is analytic
because the constant potential enters through $k\phi$.
After this elimination retain the two surface first harmonics
$\cos x,\sin x$. The complementary pressure block is invertible
near $V=g_0,k=0$: at the one-layer endpoint the upper long-wave
pivots are separated by $|g_0-\sqrt{\tanh D_{\rm WB}}|<\sqrt{D_{\rm WB}}$,
and the other upper and lower harmonics use the steady
nonresonance in Section~\ref{sec:branch}.

Replace $|k|$ in the displayed rank-one term by an independent
real parameter $\tau$. The resulting reduced Hermitian matrix
$M$ is obtained by the complementary Schur reduction, division
of the odd carrier row and column by $k$, and normalization
by $r$. It extends analytically at $k=0$ for $\tau$ small.
Indeed $b(0,V)$ annihilates odd data, so the rank-one term
preserves the regular divisions. For the regular pencil
reflection makes the mixed entries divisible by $k$, and
translation forces the even-in-$k$ odd diagonal to vanish
at $k=0$, as in Section~\ref{sec:cone}. On these scaled carrier
coordinates reflection makes $M$ even in signed $k$ at fixed
$\tau$, and the half-period shift makes it even in $s$.
Analyticity after normalization by $r$ follows by first
eliminating all the lower graph rows and dividing the upper
pressure rows by $r$. This gives the same matrix as the
Hermitian Schur reduction divided by $r$.

At $k=s=0$ write the flat folded speed as $c_g$ for the
background in use. The even diagonal is zero, the off-diagonal
has a simple zero at $V=c_g$, and the odd diagonal there
is negative. At the one-layer endpoint the latter is a
positive multiple of $f''(1)/f(1)$ for
$f(\xi)=\sqrt{\xi\tanh(D\xi)}$. Indeed the flat surface
pressure symbol after density normalization is
$1-(kV-U(1+k))^2/f(1+k)^2$ in the positive first harmonic,
with $U=f(1)$ and $V=U-f'(1)$. Its second-order coefficient
in $k$ is $f''(1)/f(1)<0$. The negativity and the simple
off-diagonal slope persist on the small family. The flat
carrier matrix at $k=s=0$ is independent of $\tau$, since
its lower zero-mode flux vanishes by Fourier decoupling.

Eliminate the odd pivot and denote the scalar by $F$.
At $k=s=0$, $F=C(V-c_g)^2+O((V-c_g)^3)$ with $C>0$,
independent of $\tau$. Let $Z(s)$ be the displacement lift
of the retained even coordinate one in this reduction
at $k=\tau=0,V=c_g$, including elimination of the odd
pivot. The differentiated Schur identity for the rank-one
form gives
\[
 \partial_\tau F\big|_{k=\tau=0,V=c_g}
       =-\frac{1}{rR_b}|b(0,c_g) Z_I(s)|^2 .
\]
In this formula the lift and functional are taken in the
scaled variables. Their odd-carrier component is analytic
at $k=0$. It does not enter the first $s$ derivative of
the product: the normalized off-diagonal at $V=c_g$ is
$O(s^2)$ by the half-period shift.

By scalar analytic preparation, $F$ is a nonvanishing
factor times $(V-m)^2-\mathcal D_{\rm c}$. At $s=k=0$
the factor at $V=c_g$ is $C$, and the center and discriminant
are independent of $\tau$. Differentiating first in $a=s^2$
at $V=c_g$ and then in $\tau$ therefore gives
\begin{equation}\label{eq:tail-square}
 L_0=\frac{|\partial_s(b(0,c_g) Z_I(s))|_{s=0}|^2}{C r R_b}.
\end{equation}
Here evenness in signed $k$ ensures that the first-order
coefficient on the physical branch $\tau=k>0$ comes
entirely from $\tau$. The identity applies at $D=D_*$.

It remains to show strict positivity after division by $r$.
At $r=\alpha=0$ set $U=\sqrt{\tanh D}$, $A=c_g-U=-f'(1)<0$.
To first order the steady potential in the upper fluid is
$Ux+s\Phi_1$ with
$\Phi_1=-U(\cosh z/\sinh D)\sin x$. The lifted even
mode has surface displacement $\cos x$ and potential
$\Phi_1$ at order zero. Write its mean surface displacement
as $s\mu+O(s^2)$ and its limiting uniform Bloch horizontal
velocity as $sQ+O(s^2)$. The constant potential in this
last term contributes $(c_g-U)sQ$ to the mean enthalpy.
Integrating incompressibility from the rigid bed to the
free surface gives at first order
\[
 -A\mu + DQ = 1/U .
\]
Indeed the displacement of the upper integration limit and
the $O(s)$ variation of the velocity in the surface flux
each contribute $-s/(2U)$ to the averaged flux.
At the surface, $u^S=U-s\cos x/U+O(s^2)$ and
$P_z^S/R_+=-1+sU^2\cos x+O(s^2)$ by the vertical Euler
equation. The tangential enthalpy trace and the pressure
row then give
\[
 \mu=AQ+\tfrac12(U^2-U^{-2}) .
\]
Since $D-A^2>0$, $A<0$ and $U<1$, these equations give
$Q=(U^{-1}+A(U^2-U^{-2})/2)/(D-A^2)>0$ and $\mu<0$.
At the bed the first $s$ coefficient of the mean enthalpy
is $AQ-U^2/(2\sinh^2 D)=\mu$.

For small $r$ the lower graph and its perturbation are
$O(r)$ near the one-layer limit. The mean lower enthalpy in
the regular pressure pencil at $k=0$ contributes no term
of order $rs$: its flat tangential derivative averages
to zero, and the variation of the steady tangential velocity
is $O(rs)$ multiplying an $O(r)$ potential perturbation.
The lower gravity coefficient differs from one by $O(rs)$
on the small wave. Thus the mean interface pressure row gives
$\partial_s\langle Z_I\rangle|_{s=0}=-r\mu+O(r^2)$ at
$\alpha=0$. For $b(0,c_g)$ the nonconstant part of
$u_-^I Y'-c_g$ is $O(rs)$ and its contribution to this
derivative is $O(r^2)$. Consequently
\[
 \left.\partial_s(b(0,c_g)Z_I(s))\right|_{s=0}
     =-\ii r (U_b-g_0)\mu\big|_{D_{\rm WB}}+O(r^2)
\]
along the critical depth at $\alpha=0$. This coupling
has an analytic factor $r$ also for small $\alpha$ because
the lower graph rows decouple at $r=0$. Equation
\eqref{eq:tail-square} gives the claimed positive limit
of $L_0/r$ and its persistence. The equality of thresholds
follows from Theorem~\ref{thm:critical-continuation}.
\end{proof}

\subsubsection{The critical depth uniformly across the lower incompressible limit}

\begin{theorem}\label{thm:uniform-neutral}
Fix $r,\alpha,U_b$ as in Theorem~\ref{thm:tail-sign}. There is
a unique analytic neutral depth $D_N(a,\varepsilon)$ near $D_*$,
where $a=s^2$, with
\[
 D_N(a,\varepsilon)
 =D_*+\frac{L(1)|_{D_*}}{v}\varepsilon-\frac{B_*}{v}a
       +O((a+\varepsilon)^2).
\]
For $a>0$ and $\varepsilon\ge0$ sufficiently small, the local
carrier cluster is imaginary for $D\le D_N(a,\varepsilon)$.
For $D>D_N(a,\varepsilon)$ it has exactly one positive unstable
interval $(0,b_{\rm c})$, giving one figure eight. Its edge satisfies
\begin{equation}\label{eq:uniform-opening}
 a(D-D_N)\asymp b_{\rm c}^2+
       a\bigl(\sqrt{\varepsilon^2+4b_{\rm c}^2}-\varepsilon\bigr)
 \asymp b_{\rm c}^2+\frac{a b_{\rm c}^2}{\varepsilon+b_{\rm c}}.
\end{equation}
The positive growth rate has a unique maximum, with
\[
 \max\Re\Lambda\asymp b_{\rm c}\sqrt{a(D-D_N)} .
\]
The comparison constants are independent of $a,\varepsilon,D$
in this neighborhood. The nonzero collisions have algebraic
multiplicity two and geometric multiplicity one.
\end{theorem}

\begin{proof}
In the reduction of Section~\ref{sec:cone}, set $J=k^2$.
The constant-tail identity at $k=t=0$ holds for every small
$\varepsilon$: the unit potential gives zero flux and pressure.
Analytic division and reflection give
\[
 \widetilde E=tE_1+JE_2,\qquad
 g_{\rm o}=tg_1+Jg_2,\qquad k g_{\rm e}=Jg_3,
\]
with $E_1\ne0$ at the endpoint. All factors are analytic in
$J,t,\varepsilon,s,V,D$. The normalized regular block and the
normalized row $(l_1,l_2)$ are even in signed $k$. In the
normalized tail column divide numerator and denominator by $t$
and use
\[
 J/t=(t-\varepsilon)/(1-\varepsilon(V-U_b)^2).
\]
The entire characteristic matrix is now the restriction of
an analytic matrix in the independent variables
$(J,t,\varepsilon,s,V,D)$, with no vanishing denominator.

Put $\rho=\sqrt{\varepsilon^2+4J}$ and $z=\varepsilon/\rho$.
On $0\le z\le1$,
\[
 J=\rho^2(1-z^2)/4,\qquad
 t=\frac{\rho}{2}
 \left(z+\sqrt{1-\rho z(1-z^2)(V-U_b)^2}\right).
\]
The first two contour moments are analytic in $(\rho,z)$
near this compact angular segment. At $a=0$ the flat
discriminant has the form $p(\varepsilon)^2J+O(J^2)$,
analytic in $(\varepsilon,J)$. Subtract it and divide by
$a$ using the half-period shift. The terms linear in
$\rho$ come only from $\varepsilon$ and $t$, with
$t=(\rho+\varepsilon)/2+O(\rho^2)$. Thus
\begin{equation}\label{eq:uniform-neutral-disc}
 \mathcal D_{\rm c}
 =\mathcal D_{\rm c}|_{a=0}+
 a\left(F(a,D)+\varepsilon H(a,D)
    +\frac{\rho-\varepsilon}{2}\mathcal L(a,D)
    +\rho^2 R(a,\rho,z,D)\right),
\end{equation}
where $R$ is analytic up to both ends of the segment.
Comparison on the two axes gives
$F=-A_*-Ba+O(a^2)$, $H(0,D_*)=L(1)|_{D_*}$ and
$\mathcal L(0,D_*)=L_0>0$.
At $J=0$, $\rho=\varepsilon$ and $z=1$,
so $\mathcal D_{\rm c}/a$ is analytic there and its depth
derivative at the endpoint is $-v$. The implicit function
theorem gives $D_N$ and its expansion.

For $J>0$, $\partial_J\rho=2/\rho$ and
$\partial_J z=-2z/\rho^2$. Hence
\[
 \partial_J\mathcal D_{\rm c}
 =p(\varepsilon)^2+O(J)+a\mathcal L/\rho+O(a)
 \asymp 1+a/\rho.
\]
At the upper end of a fixed sufficiently small carrier window
the discriminant is positive by its flat limit. Its monotonicity
gives the stated alternatives. The depth derivative at $J=0$
gives $-\mathcal D_{\rm c}(0)\asymp a(D-D_N)$ above the neutral
depth. Integration to $J=b_{\rm c}^2$ proves
\eqref{eq:uniform-opening}. For the squared growth
$-J\mathcal D_{\rm c}$, differentiate \eqref{eq:uniform-neutral-disc}
twice in $J$ to obtain
\[
 \partial_J^2(J\mathcal D_{\rm c})
 =2p(\varepsilon)^2+2a\mathcal L
    \left(\frac1\rho-\frac{J}{\rho^3}\right)+O(J+a)>0.
\]
Here $J/\rho^2\le1/4$ controls the twice differentiated
remainder. This proves uniqueness of the growth maximum.
At $J=b_{\rm c}^2/2$ the integral of $\partial_J\mathcal D_{\rm c}$
to the band edge is comparable to its integral over the whole
band by the derivative bound. This gives the lower
bound on the maximum, and $J\le b_{\rm c}^2$ and
$-\mathcal D_{\rm c}\le-\mathcal D_{\rm c}|_{J=0}$ give
the upper bound. Finally, the transverse zero and
the nonzero carrier center give the multiplicities and the
figure eight by the argument in Section~\ref{sec:cone}.
\end{proof}

\subsection{Counting the gap spectrum near the cutoffs}
\label{sec:count}

\begin{lemma}
\label{thm:count}
Choose the cone radius $C$ large enough to separate the frequency windows. Then there exist $\delta,k_0,s_0>0$ such that for
\[
 0<k<k_0,\qquad |\beta-2|<\delta,\qquad |s|\le s_0,
\]
all finite-energy discrete eigenvalues in $|\omega-kU_b|<\sqrt{E_{\rm e}}$ are exhausted by the four cone eigenvalues and the two edge windows. Their total algebraic multiplicity is
\begin{equation}\label{eq:uniformcount}
 4+\mathbf 1_{\{\beta<\beta_+(s,k)\}}
   +\mathbf 1_{\{\beta<\beta_-(s,k)\}} .
\end{equation}
A threshold resonance at equality contributes no eigenvalue. The amplitude radius $s_0$ is a physical amplitude bound independent of $k$.
\end{lemma}

\subsubsection{The intermediate-frequency variables}

 In the lower intrinsic frequency disk remove the two edge windows of Lemma~\ref{thm:uniform} and the cone $|\omega|<Ck$. In the remaining region put
\begin{equation}\label{eq:intermediate}
 u=\Omega,\qquad \eta=k/u,\qquad w=u^2/k,\qquad
 T=\beta/2+\ell,\qquad t=kT,\qquad
 \ell=\sqrt{\beta(E_{\rm e}-u^2)/k}.
\end{equation}
Use the physical square root, with $\Re\ell\ge0$. The variables $w,T$ stay in fixed bounded sets and $\Re T\ge\beta/2$. For $C>2|U_b|+2$,
\begin{equation}\label{eq:intermediatesmall}
 |\eta|\le 2/C,\qquad |u|\le c\sqrt{k}.
\end{equation}
Construct the analytic rows with $u,\eta,w,T,\beta,s$ independent. Restrict to \eqref{eq:intermediate} after inversion. On this set $k=u\eta$, $\omega=u(1+\eta U_b)$, and $\varepsilon=\beta u\eta$. In particular the estimates for the bulk and boundary terms require no relation between $w$ and $u$.

\begin{figure}[htbp]
\centering
\begin{tikzpicture}[font=\small,>=Stealth]
 \fill[gray!8] (0,0) circle (2.22);
 \draw[gray!75!black,thick] (0,0) circle (2.22);
 \begin{scope}
  \clip (0,0) circle (2.22);
  \fill[teal!24] (-2.2,0) circle (.53);
  \fill[teal!24] (2.2,0) circle (.53);
  \fill[blue!18] (-.12,0) circle (.48);
  \draw[teal!65!black,dashed] (-2.2,0) circle (.53) (2.2,0) circle (.53);
  \draw[blue!65!black] (-.12,0) circle (.48);
 \end{scope}
 \draw[->,gray!75!black] (-2.65,0)--(2.85,0) node[right] {$\Re\Omega$};
 \draw[->,gray!75!black] (0,-2.38)--(0,2.47) node[above] {$\Im\Omega$};
 \node[below left] at (-2.2,-.1) {$-\sqrt{E_{\rm e}}$};
 \node[below right] at (2.2,-.1) {$+\sqrt{E_{\rm e}}$};
 \draw[<-] (-.12,.48)--(-.56,1.01)--(-1.55,1.01)
  node[left,align=right] {Carrier cone\\four eigenvalues};
 \draw[<-] (1.92,.38)--(2.33,1.15)--(2.81,1.15)
  node[right,align=left] {Acoustic edge window\\zero or one eigenvalue};
 \node[align=center] at (0,-1.38) {No other gap eigenvalues};
\end{tikzpicture}
\caption{The three windows used in the uniform count. Their dimensions are schematic. In the intrinsic coordinate $\Omega$, the cone disk is centered at $-kU_b$. Each shaded acoustic window contributes one finite-energy eigenvalue on its bound side.}
\label{fig:uniform-windows}
\end{figure}
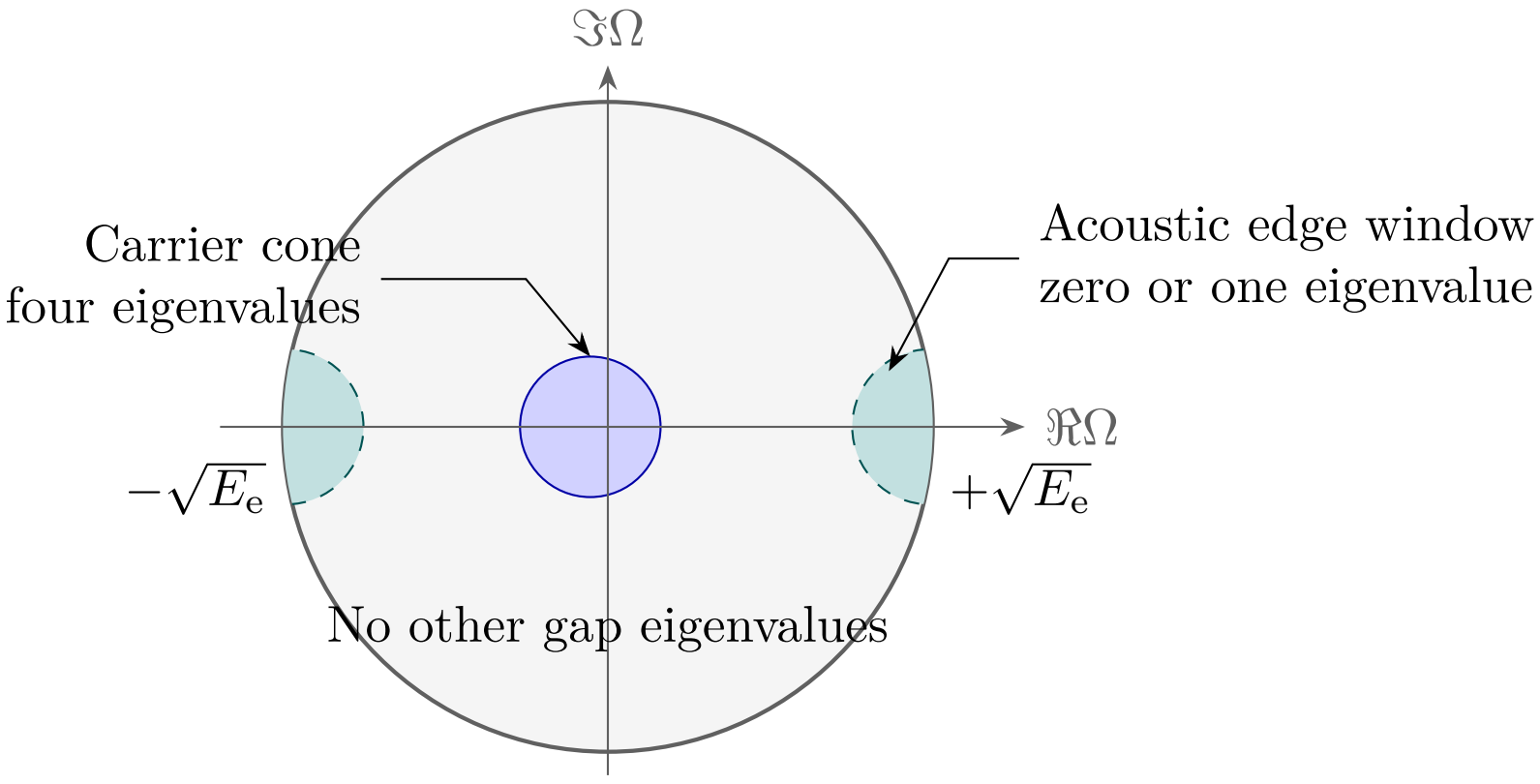
Figure~\ref{fig:uniform-windows} shows the cone and the two edge windows.

\subsubsection{The two mean flux rows}

Use an upper mean potential $m_+/u+\psi_+$ and a lower tail with amplitude $(u/k)m_-$:
\begin{equation}\label{eq:twointermediatescales}
 \phi_+=m_+/u+\psi_+,\qquad
 \phi_-=\phi_0+(u/k)m_-\big(e^{ty}+\phi_{\rm loc}\big).
\end{equation}
Use the projected upper and localized lower inverses of Section~\ref{sec:uniform}.

The upper constant input has horizontal velocity $\ii\eta m_+$ and enthalpy $\ii[1+\eta(U_b-u_+)]m_+$, with $u_+$ the steady horizontal velocity. The projected Neumann data are analytic and uniformly bounded. In the integrated row \eqref{eq:meanupper}, division by $u$ leaves the factors $\Lambda/u=-\ii(1+\eta U_b)$ and $k/u=\eta$. At $s=u=\eta=0$, \eqref{eq:meanlimit} holds with $h_0=\ii m_+$, and the free-surface row and hydrostatic identity give $h_0=e_S=e_I$.

The scaled bare tail in \eqref{eq:twointermediatescales} has gradient multipliers $\ii u,uT$ and enthalpy $\ii w+O(u)$, since $\Omega(u/k)=w$. Subtract the far-field residual before restricting the independent variables. The gradient terms carry $u$, the enthalpy flux carries $\varepsilon=\beta u\eta$, and the time term contributes another $u$. Hence the localized source and nonmean flux are analytic with factor $u$, vanish at $s=0$ and are $O(|su|)$. The scaled unit tail has mean boundary flux
\[
 u\,[R_b T + O(s)] .
\]
Tangency cancels the convective conormal term. Integration from depth gives the mean flux of $\phi_0$ with factors $k,\Lambda\varepsilon$. The prescribed flux also has a factor $u$, so the divided row is analytic. At $s=u=\eta=0$ it yields $T m_-=-\ii e_I$ and lower enthalpy $\ii w m_-=(w/T)e_I$. The bounds hold near the compact sets in \eqref{eq:intermediate}, uniformly in bounded $w,T,\beta$.

\subsubsection{Odd-carrier normalization throughout the intermediate region}

After the bounded interior solves retain $(e_S,e_I,m_+,m_-)$ and the two folded carrier directions. Invert the remaining pressure block by the flat nonresonance and order-one estimate of Section~\ref{sec:uniform}. This inverse is uniform near $s=u=\eta=0$: the nonmean modes there are the steady flat modes, independently of $w,T,\beta$. The reduced system is again written as
\[
 \mathcal A=\begin{pmatrix} A_{00}&A_{0c}\\ A_{c0}&A_{cc}\end{pmatrix}.
\]
Divide the odd carrier row and column by $u$. We verify the required divisibility in these coordinates, where $\eta$ is independent of $u$.

With no mean potential or tail, Lemma~\ref{lem:fixed-amplitude-normalization} gives an odd--odd zero and vanishing first derivatives at $k=\omega=0$, for each $\varepsilon,s$. Thus $k=u\eta$, $\omega=u(1+\eta U_b)$ and $\varepsilon=\beta u\eta$ give a factor $u^2$ for this entry and $u$ for mixed-parity entries.

At $u=0$, with $\eta,w,T,\beta$ independent and bounded, the upper mean input has horizontal velocity $\ii\eta m_+$ and even enthalpy $\ii[1+\eta(U_b-u_+)]m_+$. Its horizontal flux is even, vertical Piola flux odd, and the resulting odd potential correction has even pressure. The lower mean input has constant enthalpy $\ii w m_-$ and zero flux. Thus mean inputs miss the odd pressure row. Conversely, odd displacement gives even localized potential, odd enthalpy and odd horizontal flux. Both mean pressure traces and all divided compatibility averages vanish, including the upper term with factor $\eta$. The complement preserves parity: mixed blocks meeting an odd carrier have a factor $u$ and the normalized blocks are $O(s)$ by flat decoupling.

At $s=u=\eta=0$, the normalized carrier block has zero even--even entry and nonzero off-diagonal entries. In the signed harmonic basis these entries come from the opposite first temporal derivatives at the flat folded carrier, now with $\partial_u\omega=1$. Thus the normalized carrier inverse is bounded uniformly for small independent $s,u,\eta$ and bounded $w,T,\beta$. Writing hats for the normalized blocks, the mean matrix obeys
\begin{equation}\label{eq:intermediateschur}
 A_{00}-\widehat A_{0c}\widehat A_{cc}^{-1}\widehat A_{c0}
   = A_{\rm m}^\infty+O\bigl(|u|+|\eta|+s^2\bigr).
\end{equation}
Here $A_{\rm m}^\infty=A_{00}|_{u=\eta=s=0}$, and the $s^2$ estimate for its mean row follows from half-period translation. Equation \eqref{eq:intermediateschur} is the fixed-amplitude estimate. The odd normalization avoids a loss of one inverse temporal frequency in the carrier feedback.

Invert the limit mean block using its two compatibility rows and the mean free-surface pressure. The remaining scalar interface residual is
\[
 w/T-1=\frac{1-T^2}{\beta T}.
\]
In the gap disk $\Re T\ge\beta/2$, so $T=-1$ is impossible. The condition $T=1$ requires $\ell=1-\beta/2$ and lies in the removed acoustic edge windows for $\beta$ close to $2$. Thus this residual has modulus bounded away from zero on the remaining compact $(w,T,\beta)$ set, and the limit mean inverse is uniform. Choose $C$ large so that $|\eta|\le2/C$ is small, then choose $s_0$ and $k_0$ small using \eqref{eq:intermediateschur}. None of these choices requires $s$ to tend to zero with $k$. The resulting inverse excludes all additional roots. Combined with the uniform cone and edge counts this proves Lemma~\ref{thm:count}.

With unit mean interface displacement, put $\varkappa=k\ell>0$ and $A=m_-/q$ for the unscaled lower tail amplitude. Write $\| (\nabla_k\phi,h)\|_{\rm ac}^2$ for the lower-layer energy with normalized horizontal average, and use the subscript $\rm e$ for values at the cutoff. At fixed $k$,
\[
 \|( \nabla_k\phi,h )\|_{\rm ac}^2
 =\frac{R_b|A_{\rm e}|^2}{2\varkappa}
         \left(2k^2+\frac{\varepsilon_{\rm e}^2}{2}\right)+O_{s,k}(1).
\]
Integrate the squared slow tail with the density weight, using $t=\varepsilon_{\rm e}/2$ and $\varepsilon_{\rm e}\Omega_{\rm e}^2=k^2+\varepsilon_{\rm e}^2/4$ at cutoff. The cross terms with the localized remainder are bounded. Since $A_{\rm e}\ne0$, a unit-energy mode has mean interface displacement of order $\sqrt{\varkappa}$.

\subsection{Acoustic poles, reflection and cutoff order}
\label{sec:scattering}

\subsubsection{Pressure response and continuation across the edge}

\begin{proposition}
\label{thm:scattering}
Under the hypotheses of Lemma~\ref{thm:uniform}, write
$\ell_{\rm b}=\ell_{\rm b}(k,s,\beta,\sigma)$ for the real analytic
root through the actual cutoff. It is a simple pole of the
interface-pressure response continued in the coordinate $\ell$. The
pole is on the decaying sheet for $\beta<\beta_\sigma$, at the
branch point for $\beta=\beta_\sigma$, and on the growing sheet for
$\beta>\beta_\sigma$. On both sides it satisfies
\[
 \ell_{\rm b}=(\beta_\sigma-\beta)
 \big[\tfrac12+O(k+s^2+|\beta-\beta_\sigma|)\big],
 \qquad E_{\rm e}-\Omega_{\rm b}^2=k\ell_{\rm b}^2/\beta .
\]
For the propagation side, let $\nu>0$ be the vertical wave number
divided by $k$ and set $\ell=-\ii\sigma\nu$. Normalize the incident
conjugated lower wave $e^{-k\ell z}$ to amplitude one and let
$\mathcal R_\sigma$ be the amplitude of $e^{k\ell z}$. There is a
nonvanishing analytic function $H_\sigma(\ell)$, real on the real
$\ell$ axis, such that
\begin{equation}\label{eq:scatteringmain}
 \mathcal R_\sigma
 =\frac{\ell+\ell_{\rm b}}{\ell-\ell_{\rm b}}\,
   \frac{H_\sigma(-\ell)}{H_\sigma(\ell)},\qquad
 |\mathcal R_\sigma|=1,\qquad
 \frac{H_\sigma(-\ell)}{H_\sigma(\ell)}=1+O(\nu).
\end{equation}
The estimates are uniform on a fixed small amplitude interval and
in the edge coordinates of Lemma~\ref{thm:uniform}. The reflection
limit as $\nu\downarrow0$ is $-1$ away from the actual cutoff and
$+1$ at the cutoff.
\end{proposition}

Fix an edge sign and the parameters of Lemma~\ref{thm:uniform}. Hold all parameters except $\ell$ fixed in $\mathcal F_\sigma(\ell)$. Solve all rows except the normalized interface pressure row at interface mean one; call the solution $V(\ell)$ and its scaled tail coefficient $m(\ell)$. The complement, carrier and three mean pivots stay invertible for either sign of $\Re\ell$. The correction lies in a fixed decaying space and the explicit tail is $e^{(\varepsilon/2+k\ell)z}$, so the localized solution and tail coefficient are analytic. The omitted row is $\mathcal F_\sigma(\ell)$, and $m=-\ii W/T$ at the flat endpoint implies a uniform nonzero tail on a smaller neighborhood.

For forcing $f$ only in the omitted row the solution is $fV(\ell)/\mathcal F_\sigma(\ell)$. For general local data solve the other rows at zero interface mean; the last row has denominator $\mathcal F_\sigma(\ell)$ and an analytic numerator linear in the data. The singular part has rank one and is detected by interface pressure forcing.

By the implicit function theorem and analytic division,
\begin{equation}\label{eq:edgedivision}
 \mathcal F_\sigma(\ell)=(\ell-\ell_{\rm b})F_1(\ell),\qquad
 F_1(\ell)
 =\int_0^1\partial_\ell\mathcal F_\sigma
            \bigl(\ell_{\rm b}+v(\ell-\ell_{\rm b})\bigr)\,\dd v .
\end{equation}
The limiting derivative $-1$ keeps $F_1$ away from zero, giving interface-mean residue $1/F_1(\ell_{\rm b})$. Integration of the root derivative from $\beta_\sigma$ gives signed detachment: the flat derivative errors are $O(k+|\beta-\beta_\sigma|)$ and the differentiated wave corrections are $O(s^2)$. Use \eqref{eq:parameters} for the frequency. The conjugated tail decays, is constant or grows as $\ell_{\rm b}>0$, $=0$ or $<0$. On the growing sheet the frequency is real and the state has infinite energy. At cutoff the leading pressure response is $\ell^{-1}$, an inverse square root in temporal frequency.

\subsubsection{A single-channel reflection law}

The two choices $\ell,-\ell$ at a propagation frequency give the
same $\omega$. The group velocity of the conjugated zero channel
with vertical wave number $\xi$ is $\xi/(\varepsilon\Omega)$ by the
far-field dispersion relation. Thus the wave with $\ell=-\ii\sigma\nu$
travels towards depth, and the other wave travels towards the
interface. All nonzero harmonics are kept in the fixed localized
space. Indeed their flat far-field vertical exponents, in the
conjugated variable, are the square roots of
\[
 (n+k)^2+\varepsilon^2/4-\varepsilon(\omega-(n+k)U_b)^2,
 \qquad n\ne0.
\]
They have real parts bounded away from zero uniformly for small
$k$ in these windows, because $\omega=O(\sqrt{k})$, $\varepsilon=O(k)$
and $|n+k|\ge |n|/2$. Exponentially localized changes in the coefficients
are handled by the same inverse as for \eqref{eq:lowerdec}.

Normalize the tail in $V(\ell)$ to physical amplitude one by
multiplying by $q/m(\ell)$. A superposition with incoming amplitude
one and outgoing amplitude $\mathcal R_\sigma$ satisfies the last
row exactly when
\[
 \frac{\mathcal F_\sigma(-\ell)}{m(-\ell)}
 +\mathcal R_\sigma\frac{\mathcal F_\sigma(\ell)}{m(\ell)}=0 .
\]
The denominator for the outgoing amplitude cannot vanish for
$\nu>0$, by \eqref{eq:edgedivision} and the reality of $\ell_{\rm b}$.
The same coefficient determines uniqueness, since a homogeneous
outgoing solution is represented by the outgoing reduction.

For real $\ell$ the anti-linear symmetry sends
$\zeta(x)$ to $\overline{\zeta(-x)}$ and
$\phi(x,z)$ to $-\overline{\phi(-x,z)}$. It fixes the interface mean
one and the reduced equations, including the projected interior
problems and the omitted pressure row. Thus $m(\ell)$ is purely
imaginary and $\mathcal F_\sigma(\ell)$ is real for real $\ell$.
Analyticity then gives the conjugation identities for complex
$\ell$. Taking $H_\sigma=F_1/(\ii m)$ proves
\eqref{eq:scatteringmain}. The uniform $O(\nu)$ estimate follows
from the bounded analytic derivative and the lower bound for
$H_\sigma$. This also yields a uniform transition law as the
detuning scales with $\nu$: if $\ell_{\rm b}/\nu\to v\in\mathbb R$,
the limiting reflection amplitude is
$(-\ii\sigma+v)/(-\ii\sigma-v)$.

\subsection{Uniformity in the compressibility ratio}
\label{sec:allratio}

\begin{lemma}
\label{thm:allratio}
Assume the hypotheses of Lemma~\ref{thm:count}.
There exist $\omega_0,k_0,\varepsilon_0,s_0>0$ such that for
$0<k<k_0$, $0\le\varepsilon<\varepsilon_0$ and $|s|\le s_0$ the
number of discrete finite-energy eigenvalues in
\begin{equation}\label{eq:fullratio-window}
 |\Omega|<\min\{\omega_0,\sqrt{E_{\rm e}}\}
\end{equation}
is exactly
\[
 4+\mathbf 1_{\{\varepsilon<\varepsilon_+(s,k)\}}
   +\mathbf 1_{\{\varepsilon<\varepsilon_-(s,k)\}}.
\]
Here $E_{\rm e}=k^2/\varepsilon+\varepsilon/4$ for $\varepsilon>0$,
and $E_{\rm e}=+\infty$ for $\varepsilon=0$. The functions
$\varepsilon_\sigma(s,k)=k\beta_\sigma(s,k)$ are the actual local
cutoff curves of Lemma~\ref{thm:uniform}. The four cone
eigenvalues are counted with algebraic multiplicity. Every extra
eigenvalue is simple, has real intrinsic frequency of its indicated
sign, and, uniformly throughout its interval of existence, satisfies
\[
 \Omega_\sigma^2=k[1+O(k+s^2)].
\]
If $E_{\rm e}\le\omega_0^2$, the count covers the full acoustic-gap
disk. In particular, for every fixed $0<\varepsilon<\varepsilon_0$
the full disk contains exactly the four cone eigenvalues when $k$
is sufficiently small, uniformly for $|s|\le s_0$.
\end{lemma}

\subsubsection{A reduction uniform in the lower decay rate}

Let $u=\Omega$ and let
\[
 t=\varepsilon/2+\sqrt{k^2+\varepsilon^2/4-\varepsilon u^2}
\]
use the square root of positive real part in
\eqref{eq:fullratio-window}. At $\varepsilon=0$ this means $t=k$.
Thus $\Re t\ge\varepsilon/2$, $t\ne0$, and
\begin{equation}\label{eq:globaldecay}
 k^2=t^2-\varepsilon t+\varepsilon u^2,\qquad
 |t|\le c(k+\varepsilon+\sqrt{\varepsilon}|u|).
\end{equation}
Outside the cone use $\eta=k/u$, which has modulus at most $2/C$.
The inverse for the nonzero lower harmonics is uniform in the
whole window. At small parameters their far-field conjugated
vertical exponents are bounded away from zero by a fixed
multiple of $|n|$ for $n\ne0$, as follows from the symbols in
Section~\ref{sec:scattering}. The localized zero-mode inverse
and the nonzero Neumann inverses are therefore the same
fixed-weight inverses as in Section~\ref{sec:uniform}. The
physical slow tail $e^{tz}$ is the only permitted homogeneous
far-field zero-mode solution in the disk.

In both tail normalizations, use $m_+/u$ for the upper mean potential. Solve for the upper remainder by the projected Neumann inverse, and divide the two integrated compatibility rows by $u$.

On $|w|\le2$ with $w=u^2/t$, use lower tail amplitude $(u/t)m_-$. Then
$\chi=k/t$ stays bounded, since
\[
 |k/t|^2\le 1+(\varepsilon/|t|)(1+|w|)\le7.
\]
For unit $m_-$ the bare Bloch gradient is
$u(\ii\chi,1)e^{tz}$ and the enthalpy is
\[
 \big[\ii w+\ii u\chi(U_b-U^x_-)-uU^z_-\big]e^{tz},
\]
where $U^x_-,U^z_-$ are the horizontal and vertical steady
velocities. Mass conservation cancels the convective divergence of $R_-\mathbf U_-$. Differentiating the leading enthalpy $\ii w e^{tz}$ gives $tw=u^2$; Bloch or temporal terms carry $u$. Tangency cancels the convective conormal term. Thus the localized data are analytically divisible by $u$ and vanish at $s=0$, giving an $O(|su|)$ correction in the fixed local norms. These quotients are analytic in bounded independent $w,\chi$ and small $u,\eta,t,\varepsilon$. The divided bare mean flux is $\Pi[R_-^I e^{tI}(1-\ii\chi I_x)]$, with flat limit $R_b$ at $t=\varepsilon=0$.

On $|v|\le1$ with $v=t/u^2$, use lower tail amplitude $m_-/u$. Write $t=u^2v$ before forming the
projected lower equations. For unit $m_-$ the bare gradient
is $(\ii\eta,uv)e^{tz}$ and the enthalpy is
\[
 \big[\ii(1+\eta(U_b-U^x_-))-uv U^z_-\big]e^{tz}.
\]
The data for the localized correction are analytic and uniformly bounded. The bare horizontal conormal average $\Pi[-\ii\eta I_x R_-^I e^{tI}]$ vanishes by reflection. The divided vertical part is $v\Pi(R_-^I e^{tI})$. Integrate the localized bulk equation from depth. Its horizontal and temporal terms carry $k=u\eta$ and $\Lambda\varepsilon$; the remaining subtracted tail residual has horizontal and temporal factors $k,\Lambda$ and the true-minus-reference mean conormal trace. For the flat reference operator evaluated in physical coordinates, the horizontal average again vanishes, now with density $R_b e^{-\varepsilon I}$. Its vertical part carries $uv$, and the convective average vanishes since $I_x$ multiplies an even coefficient. Thus the integrated difference is divisible by $u$ with analytic quotient. On the dispersion relation the reference residual vanishes.

\subsubsection{Odd-carrier divisions in the two normalizations}

After the noncarrier elimination the purely nonmean pressure
block obeys the translation and reflection identities of
Lemma~\ref{lem:fixed-amplitude-normalization}. Since
$k=u\eta$ and $\omega=u(1+\eta U_b)$, the odd--odd entry is
divisible by $u^2$, and the even--odd and odd--even entries
are divisible by $u$. For the mixed mean and carrier rows
one needs parity at $u=0$. In the first normalization the
lower mean tail then has zero gradient and an even enthalpy,
with vanishing lower localized correction. In the second
normalization the bare horizontal gradient is even, the
vertical gradient is zero and the bare enthalpy is even. Its
projected correction is odd in $x$: the horizontal flux of
the bare input is even and the vertical convective flux is
odd, so the divergence and the pulled-back graph normal
data have odd parity. The pressure of this correction is
even. The upper mean input has the same parity property.
Thus a mean input cannot reach the odd carrier pressure
row at $u=0$. Conversely an odd carrier displacement
produces an even localized potential, odd enthalpy and odd
horizontal flux. The divided mean equations see only their
horizontal averages and averaged boundary and pressure
terms, all zero by parity. These statements persist after
the noncarrier complement is eliminated. Dividing the odd
row and column by $u$ therefore gives analytic blocks in
both cases.

At $u=\eta=\varepsilon=t=s=0$ the normalized carrier block
has zero even--even entry and nonzero off-diagonal entries
from the two opposite flat temporal derivatives. Its inverse
is uniformly bounded, and the mixed blocks are $O(s)$ by
flat Fourier decoupling. After carrier elimination the
mean matrix differs from its limiting flat value by
\begin{equation}\label{eq:fullratioestimate}
 O\big(|u|+|\eta|+\varepsilon+|t|+s^2\big)
\end{equation}
uniformly for the bounded parameters of either normalization.
The even amplitude estimate of the diagonal mean block
follows from half-period translation.

In the first normalization the two upper rows give
$h_+=e_S=e_I$ at the limit, and the lower mean flux gives
$m_-=-\ii e_I$. The scalar pressure limit is $w-1$.
In the second normalization use the upper rows and
interface pressure to give $h_-=\ii m_-=e_I$. The scalar
lower compatibility limit, up to a nonzero constant, is
$1-v$. The pivots in each elimination are uniformly
invertible, independently of the bounded chart parameters.
It follows that, outside the cone, any root must satisfy
$|w-1|\le e$ for an arbitrarily prescribed small $e>0$
after taking $C$ large and then taking
$\omega_0,k_0,\varepsilon_0,s_0$ small. Indeed in the first
normalization this is the scalar estimate itself, and in
the second one $v$ must be close to one, so $w=1/v$ is
close to one. The error bound \eqref{eq:fullratioestimate}
applies also at complex $u$ in the disk. All reductions use
invertible elimination for $u\ne0$ and select only the
admissible slow tail, so no finite-energy roots outside
the cone are lost.

\subsubsection{Localization, counting, and the two uniform limits}

Choose a sufficiently small fixed $\delta>0$ so the local
classification in Lemma~\ref{thm:count} applies when
$|\varepsilon/k-2|\le\delta$. For $\beta=\varepsilon/k\ge
2+\delta$ we have
\[
 |w|\le\frac{k^2/\varepsilon+\varepsilon/4}{\varepsilon/2}
       =\frac12+\frac{2}{\beta^2}
       \le\frac12+\frac{2}{(2+\delta)^2}<1 .
\]
Choosing $e$ smaller than this gap excludes every root
outside the cone in this region.

For $0\le\beta\le2-\delta$, write $T=t/k$. Equation
\eqref{eq:globaldecay} becomes $T^2+\beta T(w-1)=1$.
If $|w-1|\le e$, this quadratic gives bounded $T$ and
$|T^2-1|\le c e$. Since $\Re T\ge0$, it gives
$T=1+O(e)$. Thus $u^2/k=wT=1+O(e)$. In these two
frequency neighborhoods set $q=\sqrt{k}$ and $W=u/q$.
The physical normalized exponent is
\[
 T=\beta/2+\sqrt{1+\beta^2/4-\beta W^2}.
\]
At $W=\pm1$ the square root is $1-\beta/2\ge\delta/2$.
It follows that the first normalization and its compact
parameter estimates extend analytically in $(q,W,s,\beta)$
on uniform neighborhoods of $W=\pm1$, also through
$\beta=0$. The limiting scalar equation is
$W^2/T-1=0$, with
$\partial_W(W^2/T-1)=2W/(1-\beta/2)$ at $W=\pm1$.
Uniform analytic inversion, or the argument principle on
small fixed circles around these roots, gives one simple
root in each neighborhood. Reality follows by conjugation
with reflection. The roots are in the physical disk:
for $\beta>0$ the normalized edge square is
$1/\beta+\beta/4$, which is uniformly above one on
$0<\beta\le2-\delta$. For $\beta=0$ there is no acoustic
edge. The fixed temporal disk contains both roots after
shrinking $k_0$. The exact flat pressure identity
\eqref{eq:flatres} gives a flat residual correction
$O(k)$ in these neighborhoods, since $b$ and $k^2/b$
are $O(k)$ there. The nonlinear residual correction is
$O(s^2)$ by the even amplitude estimates, also for the
scalar obtained with interface mean one. This gives the
claimed estimate for $\Omega_\sigma^2$ away from the
transition. In the transition window Lemma~\ref{thm:uniform}
and the same scalar estimate about the flat root
$\ell=1-\beta/2$ give the identical frequency bound.

The cone theorem supplies four eigenvalues throughout:
$E_{\rm e}\ge k$ for $\varepsilon>0$, so the cone is
inside \eqref{eq:fullratio-window} for small $k$.
For $|\beta-2|\le\delta$ the whole gap lies below
$\omega_0$ for small $k$, and Lemma~\ref{thm:count} supplies
the two actual thresholds. Outside this window their
indicators agree with the counts just obtained, since
$\beta_\sigma=2+O(k^{3/2}+s^2)$. This proves
Lemma~\ref{thm:allratio}. Finally choose
$\varepsilon_0<2\omega_0^2$. At fixed
$0<\varepsilon<\varepsilon_0$, $E_{\rm e}\to\varepsilon/4$
as $k\to0$ while $\beta\to\infty$, so the four-root count
covers the full gap disk.

\subsection{The full disk and the acoustic continuum}
\label{sec:scope}

\subsubsection{Root localization on the physical sheet and its boundary}

Write $u=\Omega$. For $\varepsilon>0$ the physical sheet over the
disk $|u|<\omega_0$ slit along the real acoustic rays is specified
by
\[
 t=\varepsilon/2+\sqrt{k^2+\varepsilon^2/4-\varepsilon u^2},
 \qquad \Re(t-\varepsilon/2)>0 .
\]
For $\varepsilon=0$ set $t=k$. On either boundary value of the
slits $\Re t=\varepsilon/2$. Both identities in
\eqref{eq:globaldecay} hold throughout this domain including the
boundary values. In particular $t\ne0$ when $k>0$, and outside
the cone $|k/u|\le 2/C$. These are exactly the bounds used to
construct the two tail normalizations in
Section~\ref{sec:allratio}. The first normalization uses
$|k/t|\le\sqrt7$ if $|u^2/t|\le2$, a consequence of
\eqref{eq:globaldecay} and $|t|\ge\varepsilon/2$ for
$\varepsilon>0$. The second has no restriction on $k/t$.
The same fixed-weight localized inverses apply since the
nonzero harmonics stay uniformly elliptic at low temporal
frequency, and the chosen tail exponent remains small.
Thus a homogeneous solution with the single allowed tail
on the slit disk, or with either specified single tail on
the slits, satisfies the necessary condition
\begin{equation}\label{eq:whole-necessary}
 |u^2/t-1|\le e
\end{equation}
from \eqref{eq:fullratioestimate}. As before, $e$ can be
chosen small by choosing the cone radius and then the
frequency and amplitude constants. A finite-energy solution
at a propagation frequency is included in either single-tail
reduction with zero tail amplitude, as follows by the
far-field decomposition in Section~\ref{sec:uniform}.
At a threshold the same statement applies to a finite-energy
solution, and a bounded conjugated homogeneous solution may
have only the pure threshold tail.

For $\beta\ge2+\delta$ the identity
\eqref{eq:globaldecay} now gives an estimate independent of
any gap-disk bound on $u$:
\begin{equation}\label{eq:whole-large-ratio}
 |u^2/t-1|=\frac{|k^2-t^2|}{\varepsilon|t|}
 \ge \frac{|t|}{\varepsilon}-\frac{k^2}{\varepsilon|t|}
 \ge \frac12-\frac{2}{\beta^2}.
\end{equation}
It is uniformly positive for fixed $\delta>0$. For
$0\le\beta\le2+\delta$, put $T=t/k$ and $w=u^2/t$.
The equation $T^2+\beta T(w-1)=1$ gives
$T=1+O(e)$ and $u^2/k=1+O(e)$, using $\Re T\ge0$.
If $\beta\le2-\delta$ this localizes to the two
analytic neighborhoods of $u/\sqrt k=\pm1$ already
counted in Section~\ref{sec:allratio}, which lie strictly
inside the gap disk. The real propagation branch cannot
pass through these neighborhoods since
$E_{\rm e}/k$ is uniformly larger than one there.
If $|\beta-2|<\delta$, the same localization gives
$\ell=T-\beta/2=O(e+\delta)$ and
$u/\sqrt k=\pm(1+O(e))$. Choose $\delta,e$ sufficiently
small to bring every candidate into the edge reduction
of Section~\ref{sec:uniform}. Its unique root has real
$\ell$. It gives a finite-energy state only for
$\ell>0$, which entails real $u$ with $u^2<E_{\rm e}$.
On the propagation rays the continued single-tail
exponent has nonzero imaginary $\ell$ and therefore
cannot yield a kernel. At the endpoint the root occurs
only at the actual cutoff and its tail coefficient is
nonzero. This proves both the full point-spectrum count and
the exclusion of embedded eigenvalues. It also proves
injectivity of the outgoing and incoming problems at
every interior propagation frequency. The cone itself
lies strictly inside the gap disk since $E_{\rm e}\ge k$.

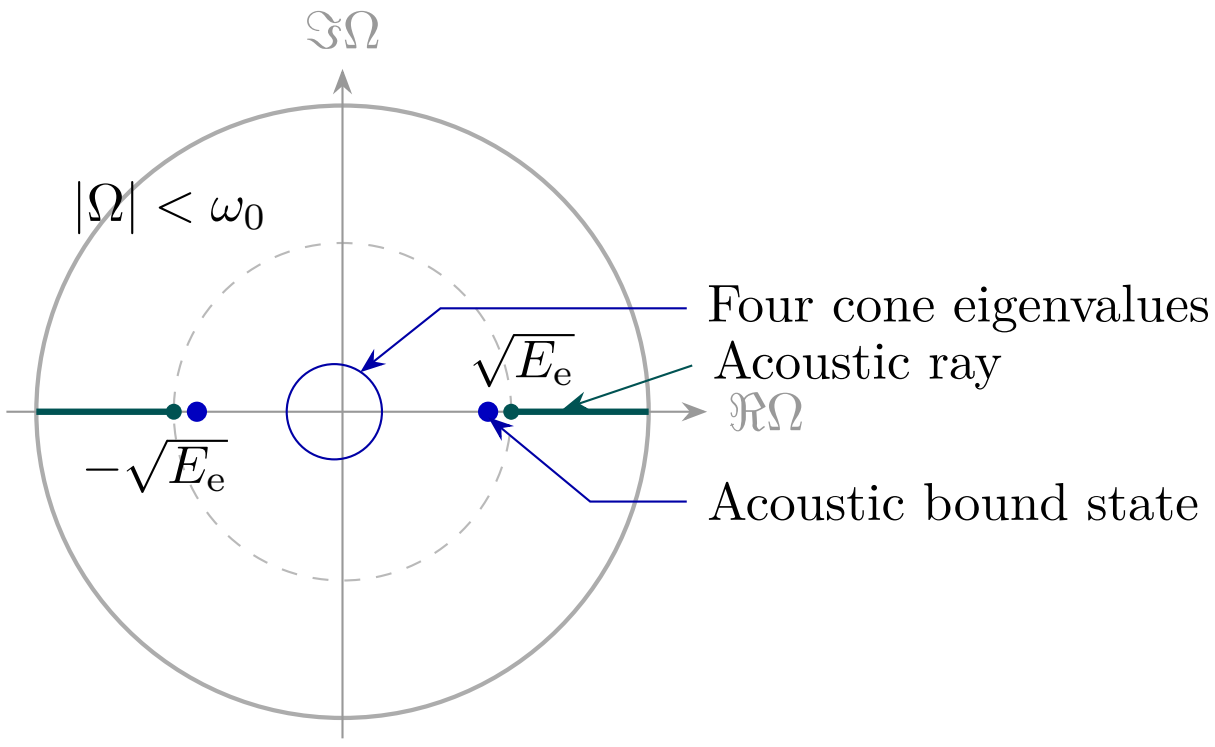
\begin{figure}[htbp]
\centering
\begin{tikzpicture}[x=.90cm,y=.90cm,>=Stealth,font=\small]
 \draw[thick,gray!65] (0,0) circle (2.25);
 \draw[dashed,gray!55] (0,0) circle (1.24);
 \draw[->,gray!80] (-2.47,0)--(2.68,0) node[right] {$\Re\Omega$};
 \draw[->,gray!80] (0,-2.40)--(0,2.52) node[above] {$\Im\Omega$};
 \draw[very thick,teal!65!black] (-2.25,0)--(-1.24,0);
 \draw[very thick,teal!65!black] (1.24,0)--(2.25,0);
 \fill[teal!65!black] (-1.24,0) circle (1.5pt);
 \fill[teal!65!black] (1.24,0) circle (1.5pt);
 \fill[blue!75!black] (-1.07,0) circle (1.9pt);
 \fill[blue!75!black] (1.07,0) circle (1.9pt);
 \draw[blue!65!black] (-.06,0) circle (.35);
 \draw[<-,blue!65!black] (.13,.29)--(.72,.76)--(2.53,.76)
   node[right,black] {Four cone eigenvalues};
 \draw[<-,teal!65!black] (1.62,.02)--(2.57,.34)
   node[right,black] {Acoustic ray};
 \draw[<-,blue!65!black] (1.07,-.04)--(1.82,-.66)--(2.53,-.66)
   node[right,black] {Acoustic bound state};
 \node[below] at (-1.38,-.04) {$-\sqrt{E_{\rm e}}$};
 \node[above] at (1.32,.03) {$\sqrt{E_{\rm e}}$};
 \node[anchor=west] at (-2.14,1.50) {$|\Omega|<\omega_0$};
\end{tikzpicture}
\caption{The fixed low-frequency disk, with the smaller gap disk
shown dashed. The acoustic rays are essential spectrum. The cone
and the two possible acoustic bound states exhaust the
finite-energy eigenvalues throughout the fixed disk. Distances
are schematic.}
\label{fig:full-slit}
\end{figure}
Figure~\ref{fig:full-slit} illustrates the slit disk when both
edges lie inside the low-frequency window and both bound states
are present.

\subsubsection{Reflection with one open channel}

\begin{proposition}\label{prop:disk-scattering}
In the slit disk above, at each real propagation frequency
$\sqrt{E_{\rm e}}<|\Omega|<\omega_0$, let $\mathcal R$ be the
outgoing amplitude for unit incoming amplitude of the conjugated
lower tail. This problem has a unique solution with localized
nonzero harmonics, and $|\mathcal R|=1$. Put $u=\Omega$,
$\xi=\sqrt{\varepsilon u^2-k^2-\varepsilon^2/4}$,
$t_{\rm out}=\varepsilon/2-\ii\operatorname{sgn}(u)\xi$ and
$v=t_{\rm out}/u^2$. For each fixed $c>0$, uniformly where
$|1-v|\ge c$,
\begin{equation}\label{eq:full-reflection}
 \mathcal R=-\frac{1-\bar v}{1-v}
       +O_c\bigl(|u|+k/|u|+\varepsilon+|t_{\rm out}|+s^2\bigr).
\end{equation}
The exact edge formula \eqref{eq:scatteringmain} covers the
neighborhoods where the leading denominator can vanish.
For exponentially localized forcing, the solution operator
has outgoing and incoming boundary values on each open ray.
At an endpoint it is holomorphic in the signed vertical
exponent, except at the actual cutoff where it has a simple
rank-one pole in that exponent.
\end{proposition}

For real propagation frequencies,
$|t_{\rm out}|^2=\varepsilon u^2-k^2$. For
$\beta\le2$, maximizing
$\varepsilon/u^2-k^2/u^4$ for $u^2>0$ gives
$|v|^2\le\beta^2/4\le1$. For $\beta\ge2$ the maximum
over $u^2\ge E_{\rm e}$ occurs at $E_{\rm e}$,
and $|v|\le(\varepsilon/2)/E_{\rm e}\le2$.
Thus both single-tail solves can be made in the second
normalization of Section~\ref{sec:allratio}, whose
bounded analytic blocks extend to $|v|\le2$ by the same
proof. Prescribe the scaled lower tail $m_-=1$ and impose
all but the normalized lower mean compatibility row.
The upper compatibility, upper pressure and interface
pressure rows have invertible limiting pivots: they
determine $h_+=e_S=e_I=\ii m_-$ and the upper mean
potential. The noncarrier and normalized carrier
inverses are the same as before. With a choice of the
sign of the remaining row its residual $J(t)$ satisfies
\[
 J(t)=1-t/u^2+
       O\bigl(|u|+|k/u|+\varepsilon+|t|+s^2\bigr).
\]
Its zero would be a single-tail kernel, ruled out on
the open propagation rays. For unit physical tail
amplitude the residual is $uJ(t)$, so the superposition
with incoming amplitude one and outgoing coefficient
\[
 \mathcal R=-J(\bar t_{\rm out})/J(t_{\rm out})
\]
solves the homogeneous equations. Invertibility of
the outgoing problem establishes uniqueness. Reflection
combined with conjugation maps the solution with those
tail amplitudes to one with incoming amplitude
$-\overline{\mathcal R}$ and outgoing amplitude $-1$.
Linearity and uniqueness give $|\mathcal R|=1$.
When $|1-v|\ge c$, the displayed estimate for $J$ and
unit modulus give \eqref{eq:full-reflection}. Indeed
one can multiply the difference by $1-v$ and estimate
the errors in $J(t)$ and $J(\bar t)$ without dividing
by a perturbed small denominator. If $|1-v|$ can be
arbitrarily small, the localization arguments following
\eqref{eq:whole-necessary} place the frequency in the
two edge neighborhoods, where the exact formula of
Proposition~\ref{thm:scattering} applies.

\subsubsection{Fredholm spectrum and localized forcing}

\begin{proposition}\label{prop:essential}
For every fixed $\varepsilon>0$, the zero horizontal channel of the lower far field produces Fredholm essential spectrum at real frequencies
\[
 (\omega-kU_b)^2=\frac{k^2+\xi^2}{\varepsilon}+\frac{\varepsilon}{4},
 \qquad \xi\in\mathbb R.
\]
A fixed time-frequency disk about zero therefore meets essential spectrum when $\varepsilon\to0$ and $k=O(\varepsilon)$. These acoustic rays stay outside the fixed speed cone for small $\varepsilon$.
\end{proposition}
\begin{proof}
Conjugation by the square root of the far-field density gives the zero-channel operator
\[
 \partial_z^2-k^2-\varepsilon^2/4+\varepsilon(\omega-kU_b)^2.
\]
Cut off $e^{\ii\xi z}$ on intervals of increasing width and translate them to disjoint depths \cite{Davies,ReedSimon}. Undo the conjugation and use the potential gradient and Bernoulli relation with zero graph displacements. Cutoff derivatives and exponential coefficient convergence give an energy-normalized residual tending to zero. The disjoint supports give a weakly null singular sequence, excluding Fredholmness. Set $\xi=0$ for the shrinking edge; the intrinsic phase speed has magnitude at least $\varepsilon^{-1/2}$.
\end{proof}

Use the Bloch pencil of Section~\ref{sec:bloch} after Bernoulli elimination. In the lower layer conjugate by
$e^{-\varepsilon z/2}$ at depth. At fixed $k>0$ the
Bloch derivative and the density-weighted vertical derivative
control the bulk energy norm of the potential, including
its weighted $L^2$ norm. Equivalently one may work with
Sobolev-order residual and trace spaces for the elliptic
pencil as in Section~\ref{sec:uniform}. On the slit disk
the constant far-field pencil on the full vertical line
is invertible in these spaces. Its Fourier symbols are
$-(\xi_z^2+(n+k)^2+\varepsilon^2/4-
\varepsilon(\omega-(n+k)U_b)^2)$, where
$\xi_z\in\mathbb R$ is the Fourier variable in depth.
For $n\ne0$ the real quadratic lower bound follows
from small $\varepsilon$ and bounded $\omega$;
for $n=0$ the symbol has no real $\xi_z$ zero
off the slits. For each fixed parameter away from the
slits this supplies the bounded Sobolev inverse by the
Fourier multiplier estimate.

For unweighted conjugated data, cut off the far-field forcing and lift it with the extended full-line inverse. Cut off this lift near the interface and subtract it. The cutoff commutator has compact support and the coefficient difference decays exponentially, leaving localized data. Projected interior inversion reduces these data to the same finite square boundary matrix with an inhomogeneous right-hand side. Invertible elimination gives Fredholm index zero throughout the slit disk and an inverse whenever the matrix is invertible. The singular sequences in Proposition~\ref{prop:essential} give essential spectrum on the rays, including the endpoints.

For localized input use the decaying particular solutions, explicit slow tail and finite matrix directly. A weight below the coefficient decay rate, allowing small growth of the conjugated tail, gives operator-valued holomorphy in $t$. Substitute the two exponents to obtain the boundary values on the open rays: the single-tail matrices are invertible by \eqref{eq:whole-necessary}--\eqref{eq:whole-large-ratio} and the edge argument. At an endpoint the dependence on $t-\varepsilon/2$ is holomorphic except at an actual cutoff. There \eqref{eq:edgedivision} has a simple zero in $\ell=(t-\varepsilon/2)/k$ and all other pivots are invertible. The inverse has a rank-one pole detected by mean interface pressure forcing. This proves Theorem~\ref{thm:fullplane}.

\subsubsection{The order and coincidence of the acoustic cutoffs}

\begin{proposition}\label{thm:ordering}
For fixed $d\ne0$, the inverse cutoffs $K_\sigma$ at fixed
positive $\varepsilon$ exist on the fixed amplitude interval
of Theorem~\ref{thm:signedsplit}. With $h=\varepsilon/2$ they
satisfy
\[
 K_\sigma=h+O(h^2s^2+h^{5/2}),\qquad
 K_--K_+=h^{5/2}\bigl(8rM_\alpha d+O(s^2+h)\bigr).
\]
The gap count increases from four to six through five,
and the single bound state between the cutoffs has intrinsic
frequency of sign $\operatorname{sgn}d$.
\end{proposition}

\begin{proof}
For $f_\sigma(k)=k\mathcal B(\sigma\sqrt{k},s^2)$,
Theorem~\ref{thm:signedsplit} and the flat expansion give
$f_\sigma=2k+O(k^2s^2+k^{5/2})$ and
$f_\sigma'=2+O(ks^2+k^{3/2})$. This proves invertibility
and the individual bound. Evaluate $f_+-f_-$
at $K_-$ and divide by the mean derivative of $f_+$
between $K_+$ and $K_-$. The sign and the count follow
from Lemmas~\ref{thm:uniform} and \ref{thm:count}.
\end{proof}

\begin{proposition}\label{prop:acoustic-coincidence}
Fix $D$ and a small positive density ratio on the family of
Section~\ref{sec:branch}. Suppose the velocity-matched flat
background is nonresonant, as on the small-$r,\alpha$ family
near $D_{\rm WB}$. Parametrize nearby flat backgrounds
by $d=U_b-U_+$. There is a unique analytic jump $d_N(k,a)$,
$a=s^2$, near zero at which the cutoffs coincide. It satisfies
$d_N(k,0)=0$ and $d_N(k,a)=O(a)$. For $k>0$, the sign of
$\varepsilon_+-\varepsilon_-$ is that of $d-d_N(k,a)$.
At equality there are two threshold resonances at distinct
frequencies and the interval with five gap eigenvalues closes.
At fixed $\varepsilon>0$ the inverse cutoffs coincide at an
analytic jump $\widehat d_N(\varepsilon,a)$, and the sign
of $K_--K_+$ is that of $d-\widehat d_N(\varepsilon,a)$.
\end{proposition}

\begin{proof}
At $r=0$ the upper flat velocity is independent of $U_b$,
so $\partial_{U_b}d=1+O(r)$ on the analytic branch.
By Theorem~\ref{thm:signedsplit},
$k^{-5/2}(\varepsilon_+-\varepsilon_-)$ is analytic in
$(k,a,d)$, with derivative $16rM_\alpha>0$ in $d$
at $(0,0,0)$. The flat cutoffs coincide for $d=0$ by
the exact flat solution following \eqref{eq:flatres}.
The implicit function theorem gives the graph and the
sign. The two acoustic edges have opposite nonzero
intrinsic frequencies, so Lemma~\ref{thm:uniform} counts
two separate resonances at coincidence.

On the coincidence graph the common cutoff equals the
even part of $k\mathcal B$ evaluated at $d_N(k,a)$.
It is analytic in $(k,a)$ with $k$ derivative $2$ at $k=0$.
Invert it to obtain $\widehat d_N$. At fixed $\varepsilon$
the sign of $K_--K_+$ is the sign of $d-d_N(K_-,a)$
by monotonicity of $f_+$. This expression is strictly
increasing in $d$ since $\partial_d K_-$ is bounded and
$\partial_k d_N=O(a)$. Its unique zero is $\widehat d_N$.
\end{proof}

\section{Joint thresholds and acoustic response}\label{sec:joint-response}

\subsection{Low-frequency coexistence and joint thresholds}\label{sec:coexistence}

\begin{corollary}\label{thm:coexistence}
On the subfamily with $A_*>0$ in Lemma~\ref{thm:cone}, fix a sufficiently small $d_0>0$ and take $2-2d_0\le\beta\le2-d_0$. Given $B>|p_0|/\sqrt{A_*}$, shrink $s_0>0$ if necessary. For sufficiently small $k>0$ every physical amplitude in
\begin{equation}\label{eq:corridor}
 Bk\le |s|\le s_0
\end{equation}
has exactly six eigenvalues in the gap disk, with one growing carrier eigenvalue and two simple acoustic bound states at the same Bloch exponent $k$. The carrier occurs at temporal scale $O(k)$ and the two bound states at scale $O(\sqrt k)$. In the respective edge windows,
\begin{equation}\label{eq:boundfrequency}
 \Omega_\sigma^2=k\,[1+O(k+s^2)] .
\end{equation}
\end{corollary}

\begin{proof}
On \eqref{eq:corridor} the remainder in \eqref{eq:carrier}
is $O((k+s_0^2)(s^2+k^2))$. The strict inequality for $B$
gives $\mathcal D_{\rm c}<0$ when $s_0,k$ are small, and the
growing root has real part $k\sqrt{-\mathcal D_{\rm c}}$.
By \eqref{eq:shift} both cutoffs are $2+O(k^{3/2}+s^2)$,
so both states bind on the prescribed interval.
Lemma~\ref{thm:count} gives the total count.
The limiting root in \eqref{eq:leading} is $\ell=1-\beta/2$.
Its derivative in the residual stays separated from zero.
The $O(k)$ flat correction in \eqref{eq:upper} and the
$O(s^2)$ wave correction in \eqref{eq:uniformresid} therefore
shift this root by $O(k+s^2)$. Substitute in \eqref{eq:parameters}
to obtain \eqref{eq:boundfrequency}.
\end{proof}

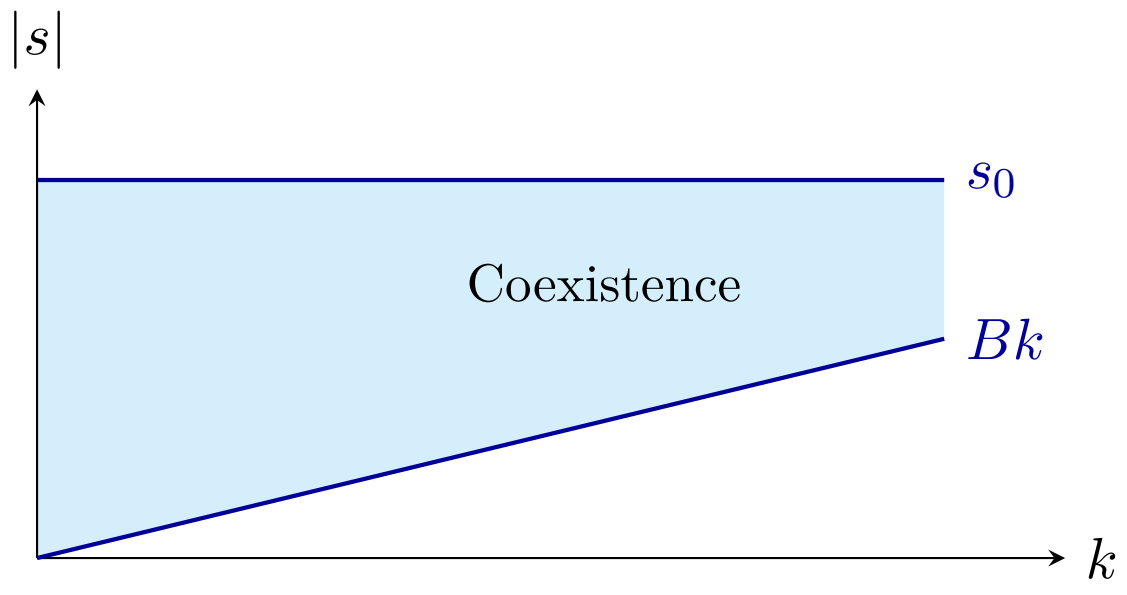
\begin{figure}[htbp]
\centering
\begin{tikzpicture}[x=1.0cm,y=1.0cm,>=stealth]
\fill[cyan!15] (0,0)--(6,1.45)--(6,2.5)--(0,2.5)--cycle;
\draw[->] (0,0)--(6.8,0) node[right] {$k$};
\draw[->] (0,0)--(0,3.1) node[above] {$|s|$};
\draw[blue!60!black,thick] (0,0)--(6,1.45) node[right] {$Bk$};
\draw[blue!60!black,thick] (0,2.5)--(6,2.5) node[right] {$s_0$};
\node[font=\small] at (3.75,1.82) {Coexistence};
\end{tikzpicture}
\caption{The coexistence range for a compact $\beta$ interval below the limiting cutoffs. The upper amplitude bound is fixed independently of the Floquet exponent.}\label{fig:coexist}
\end{figure}
Figure~\ref{fig:coexist} shows the range of coexistence.

\Needspace{10\baselineskip}
\subsubsection{Growth with a single acoustic bound state}
\label{sec:five}

\begin{corollary}\label{cor:five-state}
Let $s_0$ be in the fixed amplitude interval of Theorem~\ref{thm:signedsplit}.
On the open family with $A_*>0$, take $B>|p_0|/\sqrt{A_*}$, and choose the cone and upper parameters as in Lemma~\ref{thm:count}. For every
\[
 Bk\le |s|\le s_0,
 \qquad \min_\sigma\varepsilon_\sigma(s,k)<\varepsilon<
                     \max_\sigma\varepsilon_\sigma(s,k),
\]
the gap disk contains exactly five eigenvalues. There is one growing carrier root and one simple acoustic bound state, whose intrinsic frequency has the sign of $d$. For fixed $L>0$, the explicit choice $\varepsilon=2k$ is in this five-eigenvalue regime for all $Bk\le |s|\le L\sqrt{k}$ and small $k$. Its bound-state detachment is
\begin{equation}\label{eq:fivebinding}
 E_{\rm e}-\Omega_{\rm b}^2
 =8r^2 M_\alpha^2 d^2 k^4[1+O_L(\sqrt{k})].
\end{equation}
Here $\Omega_{\rm b}$ denotes the intrinsic frequency of the surviving acoustic state.
\end{corollary}

\begin{proof}
Theorem~\ref{thm:signedsplit} gives the sign of the separation uniformly for $|s|\le s_0$. Between the two cutoffs only the state at the larger cutoff is bound by Lemma~\ref{thm:uniform}. Its intrinsic frequency has the sign of $d$. In this strip $\beta$ tends uniformly to $2$, so the intermediate exclusion and the uniform gap count apply. For $|s|\ge Bk$, the strict inequality $B>|p_0|/\sqrt{A_*}$ and \eqref{eq:carrier} give one growing carrier eigenvalue. Thus the four cone eigenvalues and the single bound state give precisely five gap eigenvalues, counted algebraically.

For $|s|\le L\sqrt k$ the wave correction is
$O(k^2s^2)=O_L(k^3)$ in $\varepsilon$ units by
Theorem~\ref{thm:signedsplit}. Formula \eqref{eq:flatcutoff} gives
\[
 \varepsilon_\sigma(s,k)-2k=\sigma\,8rM_\alpha d\,k^{5/2}+O_L(k^3).
\]
Hence $\varepsilon=2k$ lies strictly between the cutoffs, and $E_{\rm e}=k$ there. For the surviving sign $\sigma=\operatorname{sgn}d$, square the positive detuning $8rM_\alpha|d|k^{5/2}[1+O_L(\sqrt k)]$ and use \eqref{eq:uniformgap}. The result is \eqref{eq:fivebinding}. The conjugate Bloch exponent has the corresponding reflected spectrum.
\end{proof}

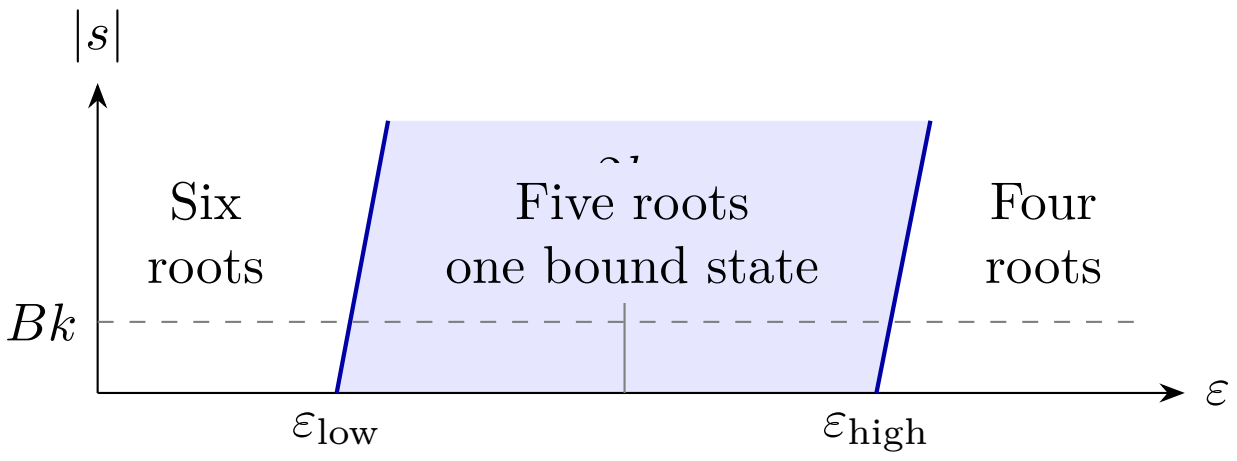
\begin{figure}[htbp]
\centering
\begin{tikzpicture}[x=1.7cm,y=1cm,>=Stealth,font=\small]
 \fill[blue!10] (-1.12,0)--(.98,0)--(1.19,1.8)--(-.92,1.8)--cycle;
 \draw[->] (-2.05,0)--(2.18,0) node[right] {$\varepsilon$};
 \draw[->] (-2.05,0)--(-2.05,2.05) node[above] {$|s|$};
 \draw[blue!65!black,thick] (-1.12,0)--(-.92,1.8);
 \draw[blue!65!black,thick] (.98,0)--(1.19,1.8);
 \draw[gray] (0,0)--(0,1.19) node[above,black] {$2k$};
 \draw[gray,dashed] (-2.05,.47)--(2,.47);
 \node[left] at (-2.05,.47) {$Bk$};
 \node[below] at (-1.12,0) {$\varepsilon_{\rm low}$};
 \node[below] at (.98,0) {$\varepsilon_{\rm high}$};
 \node[align=center] at (-1.63,1.06) {Six\\roots};
 \node[align=center,fill=blue!10] at (.03,1.06) {Five roots\\one bound state};
 \node[align=center] at (1.63,1.06) {Four\\roots};
\end{tikzpicture}
\caption{Local gap counts near the two actual cutoffs. In the five-root interval, $|s|\ge Bk$ guarantees one growing carrier root and one simple acoustic bound state. The central line $\varepsilon=2k$ lies between the cutoffs for $Bk\le |s|\le L\sqrt k$ with fixed $L$. The slopes and dimensions are schematic.}
\label{fig:five-roots}
\end{figure}
Figure~\ref{fig:five-roots} shows the five-eigenvalue interval between the two cutoffs.

\begin{corollary}
\label{cor:fixedwave}
Fix $\varepsilon>0$ and put $k_0=\varepsilon/2$. Take a fixed wave with $Bk_0\le |s|\le L\sqrt{k_0}$, with $B,L$ as in Corollary~\ref{cor:five-state}. For small $\varepsilon$ there are two local positive Floquet cutoffs
\[
 k_\sigma(s,\varepsilon)=k_0-4\sigma rM_\alpha d\,k_0^{5/2}
                +O_L(k_0^3).
\]
Their separation is $8rM_\alpha |d|\,k_0^{5/2}+O_L(k_0^{7/2})$. As $k$ increases through this interval, the local gap count changes from four to five to six, and the carrier is growing throughout a neighborhood of both cutoffs. Between them precisely one acoustic state is bound.
\end{corollary}

\begin{proof}
On $k/k_0$ in a sufficiently small closed neighborhood of one, the strict margin in the choice of $B$ keeps the carrier inside its growth band. Hold $s$ fixed and differentiate the analytic cutoff expansion in the signed parameter. The wave part of $\varepsilon_\sigma(s,k)$ is $O(k^2s^2)$ with $k$ derivative $O(ks^2)$ by the analytic factor in Theorem~\ref{thm:signedsplit}. The flat derivative is $2+O(k^{3/2})$. Hence each cutoff is strictly increasing in $k$ and has a unique inverse near $k_0$. Substituting the individual expansions gives the stated two locations. Subtracting the two inverse equations and using \eqref{eq:signedsplit} and the uniform derivative gives their sharper separation. Since binding for a given sign occurs exactly when $\varepsilon<\varepsilon_\sigma(s,k)$, the ordering in $k$ gives the claimed counts. The actual thresholds contribute resonances rather than discrete eigenvalues.
\end{proof}

\subsubsection{The joint transition at fixed lower compressibility}
\label{sec:joint}

\begin{theorem}\label{thm:joint}
Assume the hypotheses of Lemma~\ref{thm:allratio},
$A_*>0$, $p_0\ne0$ and $d\ne0$. Fix lower compressibility
$\varepsilon=2h>0$, write $a=|s|$, and set
$\gamma_{\rm c}=|p_0|/\sqrt{A_*}$. Let $a_*(h)$ be the exact
carrier-neutral amplitude at $k=h$. Then
$a_*(h)=\gamma_{\rm c}h+O(h^2)$. Introduce
\[
 x=\frac{k-h}{h^{5/2}},\qquad
 y=\frac{a-a_*(h)}{h^{5/2}},\qquad
 x_{\rm c}(y,h)=\frac{b_{\rm c}(a,2h)-h}{h^{5/2}},
 \quad
 x_\sigma(y,h)=\frac{K_\sigma(a,2h)-h}{h^{5/2}},
\]
where $b_{\rm c}$ is the actual carrier band edge and $K_\sigma$
is the actual Floquet cutoff at acoustic edge $\sigma$. On any
fixed bounded set of these coordinates the three curves satisfy
\begin{equation}\label{eq:jointlocations}
 x_{\rm c}=\gamma_{\rm c}^{-1}y+O(h),\qquad
 x_\sigma=-4\sigma rM_\alpha d+O(h^{1/2}),\qquad
 \partial_y x_{\rm c}=\gamma_{\rm c}^{-1}+O(h),\quad
 \partial_y x_\sigma=O(h^2).
\end{equation}
The carrier-neutral curve intersects each acoustic cutoff
transversely at exactly one nearby point. Their amplitudes
$a_\sigma^{\rm j}$ satisfy
\[
 a_\sigma^{\rm j}
 =a_*(h)-4\sigma\gamma_{\rm c}rM_\alpha d\,h^{5/2}+O(h^3),
 \qquad
 |a_+^{\rm j}-a_-^{\rm j}|
 =8\gamma_{\rm c}rM_\alpha|d|\,h^{5/2}+O(h^{7/2}).
\]
In the scaled window the exact gap count is
$4+\sum_\sigma\mathbf 1_{\{x>x_\sigma\}}$.
There is one growing carrier eigenvalue if $x<x_{\rm c}$,
and the carrier pair is imaginary if $x\ge x_{\rm c}$.
At $x=x_{\rm c}$ the pair has algebraic multiplicity two and
geometric multiplicity one. At $x=x_\sigma$ the acoustic
mode of sign $\sigma$ is a threshold resonance. The two
transitions at an intersection occur at distinct frequencies.

On the growing side and the respective bound sides,
\begin{align}
 \Re\Lambda_{\rm grow}
  &=\sqrt{2}\,|p_0|h^{11/4}\sqrt{x_{\rm c}-x}\,[1+O(h)],
   \label{eq:joint-growth}\\
 \sqrt{E_{\rm e}}-|\Omega_\sigma|
  &=\tfrac14 h^{7/2}(x-x_\sigma)^2[1+O(h)].
   \label{eq:joint-binding}
\end{align}
The relative estimates are uniform up to the exact curves.
For propagation at the same Floquet exponent with vertical
wave number of magnitude $k h^{3/2}v$, $v>0$ bounded,
the acoustic reflection amplitude satisfies
\begin{equation}\label{eq:joint-reflection}
 \mathcal R_\sigma=
  \frac{-\ii\sigma v+(x-x_\sigma)}{-\ii\sigma v-(x-x_\sigma)}
  [1+O(h)] .
\end{equation}
This error is uniform as $v$ and $x-x_\sigma$ approach zero.
Every combination of gap count four, five or six and growing
or imaginary carrier pair occurs on an open subset of the
scaled parameter plane.
\end{theorem}

The analytic carrier contour
moments in Section~\ref{sec:cone} are even in $s$. Their
squared half-difference can be written as
\begin{equation}\label{eq:jointD}
 \mathcal D_{\rm c}
 =a^2[-A_*+O(a^2+\varepsilon+k)]
   +k^2[p(\varepsilon)^2+O(k^2)].
\end{equation}
The error in the amplitude coefficient is jointly analytic in
$a^2,\kappa,\theta,x_0$ in the notation of
Section~\ref{sec:cone}; the flat coefficient is analytic in
$\varepsilon,k^2$ because the two signed harmonics decouple.
These statements give
$\partial_a\mathcal D_{\rm c}=-2A_*a+O(h^2)$ and
$\partial_k\mathcal D_{\rm c}=2p_0^2k+O(h^2)$ when
$\varepsilon=2h$ and $a,k$ are comparable to $h$.
For the second bound one may use the $k\partial_k$ estimate
in Lemma~\ref{thm:cone}. At $k=h$, divide
\eqref{eq:jointD} by $h^2$ and write $a=h v$.
The angular variable $\theta$ is constant on this slice,
so the equation is analytic in $h,v$ and its limiting root
$v=\gamma_{\rm c}$ is simple. This gives a unique positive
$a_*(h)$ near $\gamma_{\rm c}h$. In the full scaled window
the actual band edge obeys
\[
 \partial_a b_{\rm c}
   =-\frac{\partial_a\mathcal D_{\rm c}}{\partial_k\mathcal D_{\rm c}}
   =\gamma_{\rm c}^{-1}+O(h).
\]
Here $a/b_{\rm c}=\gamma_{\rm c}+O(h)$, by the band-edge
asymptotics. Integrating from $a_*(h)$ gives the first formula
in \eqref{eq:jointlocations} without an error from recentering
the carrier-neutral curve.

For the acoustic curves, set
$f_\sigma(a,k)=k\mathcal B(\sigma\sqrt{k},a^2)$ with
$\mathcal B$ as in Section~\ref{sec:edge-residual}. In
$a,k\asymp h$ its derivatives satisfy
$\partial_k f_\sigma=2+O(h^{3/2})$ and
$\partial_a f_\sigma=O(h^2)$. The signed flat expansion and
the $O(ka^2)$ wave correction give
\[
 K_\sigma=h-4\sigma rM_\alpha d\,h^{5/2}+O(h^3),
 \qquad \partial_a K_\sigma=O(h^2).
\]
In addition,
\begin{equation}\label{eq:jointsignedinverse}
 K_--K_+=8rM_\alpha d\,h^{5/2}+O(h^{7/2}).
\end{equation}
Indeed evaluate $f_+-f_-$ at $K_-$, use
\eqref{eq:signedsplit} with $a=O(h)$, and divide by
the mean $k$ derivative of $f_+$ between the two inverse
points. The estimates are uniform for all $a$ in the scaled
window. This proves the acoustic bounds in \eqref{eq:jointlocations}.

For fixed small $h$, $x_{\rm c}-x_\sigma$ has opposite signs at the ends of a sufficiently large fixed $y$ interval and a derivative bounded below. Its zero is unique and transverse; substitution into \eqref{eq:jointlocations} gives its location. Subtract $b_{\rm c}(a_\sigma^{\rm j},2h)=K_\sigma(a_\sigma^{\rm j},2h)$ at the two intersections. Use \eqref{eq:jointsignedinverse} at common amplitude, absorb the amplitude change by $\partial_a K_\sigma=O(h^2)$, and divide by the mean slope $\gamma_{\rm c}^{-1}+O(h)$.

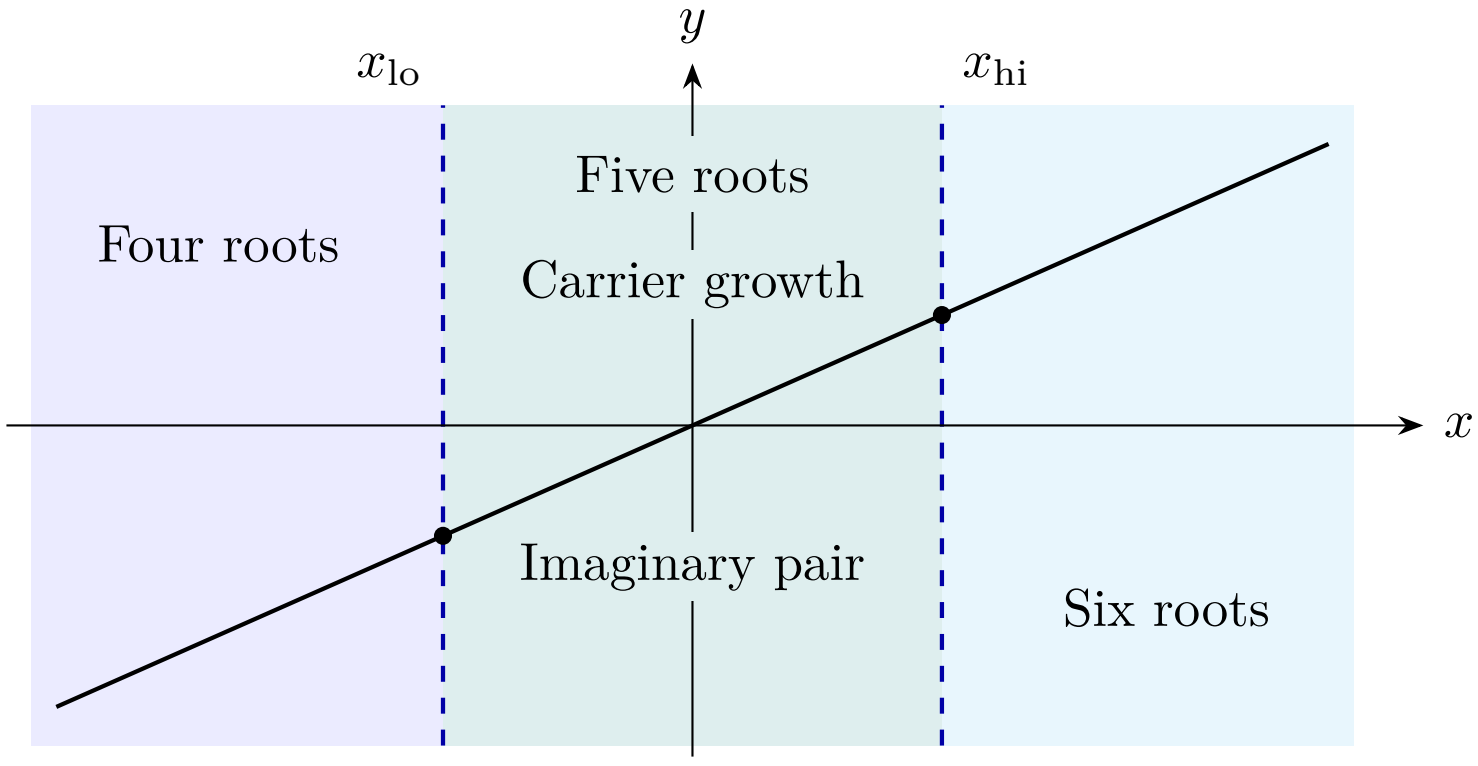
\begin{figure}[htbp]
\centering
\begin{tikzpicture}[x=1.65cm,y=.73cm,>=Stealth,font=\small]
 \fill[blue!8] (-2.65,-2.9) rectangle (-1,2.9);
 \fill[teal!13] (-1,-2.9) rectangle (1,2.9);
 \fill[cyan!8] (1,-2.9) rectangle (2.65,2.9);
 \draw[dashed,blue!65!black,thick] (-1,-2.9)--(-1,2.9);
 \draw[dashed,blue!65!black,thick] (1,-2.9)--(1,2.9);
 \draw[->] (-2.75,0)--(2.93,0) node[right] {$x$};
 \draw[->] (0,-3)--(0,3.28) node[above] {$y$};
 \draw[thick,black] (-2.55,-2.55)--(2.55,2.55);
 \fill (-1,-1) circle (1.7pt);
 \fill (1,1) circle (1.7pt);
 \node[above left] at (-1,2.9) {$x_{\rm lo}$};
 \node[above right] at (1,2.9) {$x_{\rm hi}$};
 \node at (-1.9,1.65) {Four roots};
 \node at (0,2.28) [fill=teal!13] {Five roots};
 \node at (1.9,-1.65) {Six roots};
 \node[fill=teal!13,inner sep=2pt] at (0,1.28) {\small Carrier growth};
 \node[fill=teal!13,inner sep=2pt] at (0,-1.28) {\small Imaginary pair};
\end{tikzpicture}
\caption{Joint threshold diagram in the scaled plane. The vertical
lines are the limiting acoustic cutoffs $x_{\rm lo}=-4rM_\alpha|d|$ and $x_{\rm hi}=4rM_\alpha|d|$.
The diagonal represents the carrier-neutral curve. Its two
intersections with the cutoffs occur at different amplitudes.
The relative axis scales show the limiting geometry.}
\label{fig:joint-onset}
\end{figure}
Figure~\ref{fig:joint-onset} shows the limiting lines.

For bounded $x,y$ the acoustic edge lies in the fixed
low-frequency window and $\beta$ tends to $2$. Each
acoustic sign contributes an eigenvalue exactly at
$k>K_\sigma$, by strict monotonicity of $f_\sigma$.
Lemma~\ref{thm:allratio} supplies the exact gap count;
Lemma~\ref{thm:cone} supplies the carrier signs and
the Jordan multiplicity on its neutral curve. At an
intersection the carrier is at temporal scale $O(h)$
while the threshold has intrinsic frequency of order
$\sqrt h$, so the two frequencies are distinct.
The limiting acoustic lines in \eqref{eq:jointlocations}
are distinct because $d\ne0$. On each of the three open
$x$ intervals they determine, one chooses bounded $y$
above or below $\gamma_{\rm c}x$ with a fixed margin.
For small $h$ these six choices give open sets with
the stipulated counts and carrier signs. In particular
the growing part of the five-eigenvalue interval first
appears at the lower of the two intersection amplitudes
and covers the entire open interval at the higher one.

To prove the rate uniformly on the growing side,
integrate $\partial_k\mathcal D_{\rm c}$ from $k$
to $b_{\rm c}$. Throughout that segment $k=h+O(h^{5/2})$,
so
\[
 -\mathcal D_{\rm c}
   =2p_0^2 h^{7/2}(x_{\rm c}-x)[1+O(h)] .
\]
Multiplication of its square root by $k$ proves
\eqref{eq:joint-growth}. For the bound state,
integrate $\partial_k f_\sigma$ from $K_\sigma$ to $k$:
\[
 \varepsilon_\sigma(a,k)-2h
   =2h^{5/2}(x-x_\sigma)[1+O(h^{3/2})].
\]
Thus the exact detachment formula \eqref{eq:uniformgap}
gives $E_{\rm e}-\Omega_\sigma^2=
\tfrac12 h^4(x-x_\sigma)^2[1+O(h)]$. Since
$\sqrt{E_{\rm e}}+|\Omega_\sigma|=2\sqrt h[1+O(h)]$
uniformly by Lemma~\ref{thm:allratio} and the formula
for $E_{\rm e}$, division proves \eqref{eq:joint-binding}.
Factoring the differences from the exact curves before
estimating the coefficients gives the relative bounds
even arbitrarily close to either intersection.

For the reflection law, use the same calculation of the
signed detuning on both sides of the cutoff. The pole
coordinate of Proposition~\ref{thm:scattering} is
$\ell_{\rm b}=h^{3/2}(x-x_\sigma)[1+O(h)]$ with real
relative error. At propagation coordinate
$\ell=-\ii\sigma h^{3/2}v$ its analytic prefactor is
$1+O(h^{3/2}v)$. Replacing $\ell_{\rm b}/h^{3/2}$ by
$x-x_\sigma$ in the quotient incurs a relative $O(h)$
error uniformly: the two denominators have magnitude
at least a fixed multiple of
$\sqrt{v^2+(x-x_\sigma)^2}$, and the detuning change
is bounded by $O(h)|x-x_\sigma|$. This proves
\eqref{eq:joint-reflection}.

\begin{figure}[htbp]
\centering
\begin{tikzpicture}[x=1cm,y=.64cm,>=Stealth,font=\small]
\foreach \offset/\numstates/\regime in {0/0/{$k<K_{\rm lo}$},3.8/1/{$K_{\rm lo}<k<b_{\rm c}$},7.6/2/{$K_{\rm hi}<k$}} {
 \begin{scope}[shift={(\offset,0)}]
  \draw[->] (-1.15,0)--(1.4,0);
  \draw[->] (0,-2.5)--(0,2.65);
  \draw[teal!70!black,very thick] (0,1.85)--(0,2.38) (0,-1.85)--(0,-2.35);
  \draw[gray,dotted] (-.65,1.85)--(.65,1.85) (-.65,-1.85)--(.65,-1.85);
  \fill[black] (0,-.45) circle (1.65pt) (0,-.21) circle (1.65pt);
  \ifnum\numstates<2
   \fill[blue!75!black] (-.47,.30) circle (2pt) (.47,.30) circle (2pt);
  \else
   \fill[blue!75!black] (0,.17) circle (2pt) (0,.40) circle (2pt);
  \fi
  \ifnum\numstates>0
   \fill[orange!80!black] (0,-1.52) circle (2.3pt);
  \fi
  \ifnum\numstates>1
   \fill[orange!80!black] (0,1.52) circle (2.3pt);
  \fi
  \node at (0,-2.95) {\regime};
 \end{scope}
}
\node[anchor=west] at (9.02,0) {$\Re\Lambda$};
\node[anchor=south] at (7.6,2.65) {$\Im\Lambda$};
\node[anchor=west,teal!70!black] at (8,2.20) {acoustic rays};
\node[anchor=west,orange!80!black] at (8,1.46) {bound state};
\node[anchor=west,blue!75!black] at (8,.66) {carrier pair};
\end{tikzpicture}

\smallskip
\begin{tikzpicture}[x=1.5cm,y=1.02cm,>=Stealth,font=\small]
\begin{scope}
 \draw[->] (-.9,0)--(.9,0) node[right] {$X$};
 \draw[->] (0,-1.2)--(0,1.2) node[above] {$Y$};
 \draw[blue!75!black,thick] plot[domain=0:360,samples=121,variable=\ang]
   ({sin(\ang)*cos(\ang)},{cos(\ang)});
 \node at (0,-1.59) {Band adjoining the origin};
\end{scope}
\begin{scope}[shift={(3.9,0)}]
 \draw[->] (-1,0)--(1,0) node[right] {$X$};
 \draw[->] (0,-1.2)--(0,1.2) node[above] {$Y$};
 \foreach \sign in {-1,1} {
  \draw[blue!75!black,thick] plot[domain=0:360,samples=121,variable=\ang]
   ({(.74+.28*cos(\ang))*sin(\ang)},{\sign*(.74+.28*cos(\ang))});
 }
 \node at (0,-1.59) {Detached band, conditional on $L_0<0$};
\end{scope}
\end{tikzpicture}
\caption{Top: three positive-Floquet fibers in the joint window with
$d>0$ and $K_{\rm lo}<b_{\rm c}<K_{\rm hi}$, where $K_{\rm lo}$ and
$K_{\rm hi}$ are the smaller and larger acoustic cutoffs. Black dots
are the two long-wave roots. The vertical axis is schematic because
the carrier cluster and acoustic rays have distinct scales.
Bottom: the two alternatives in
Theorem~\ref{thm:critical-continuation}. The detached locus requires
$L_0<0$ and is excluded on the family of
Theorem~\ref{thm:tail-sign}.}
\label{fig:joint-spectral-topology}
\end{figure}
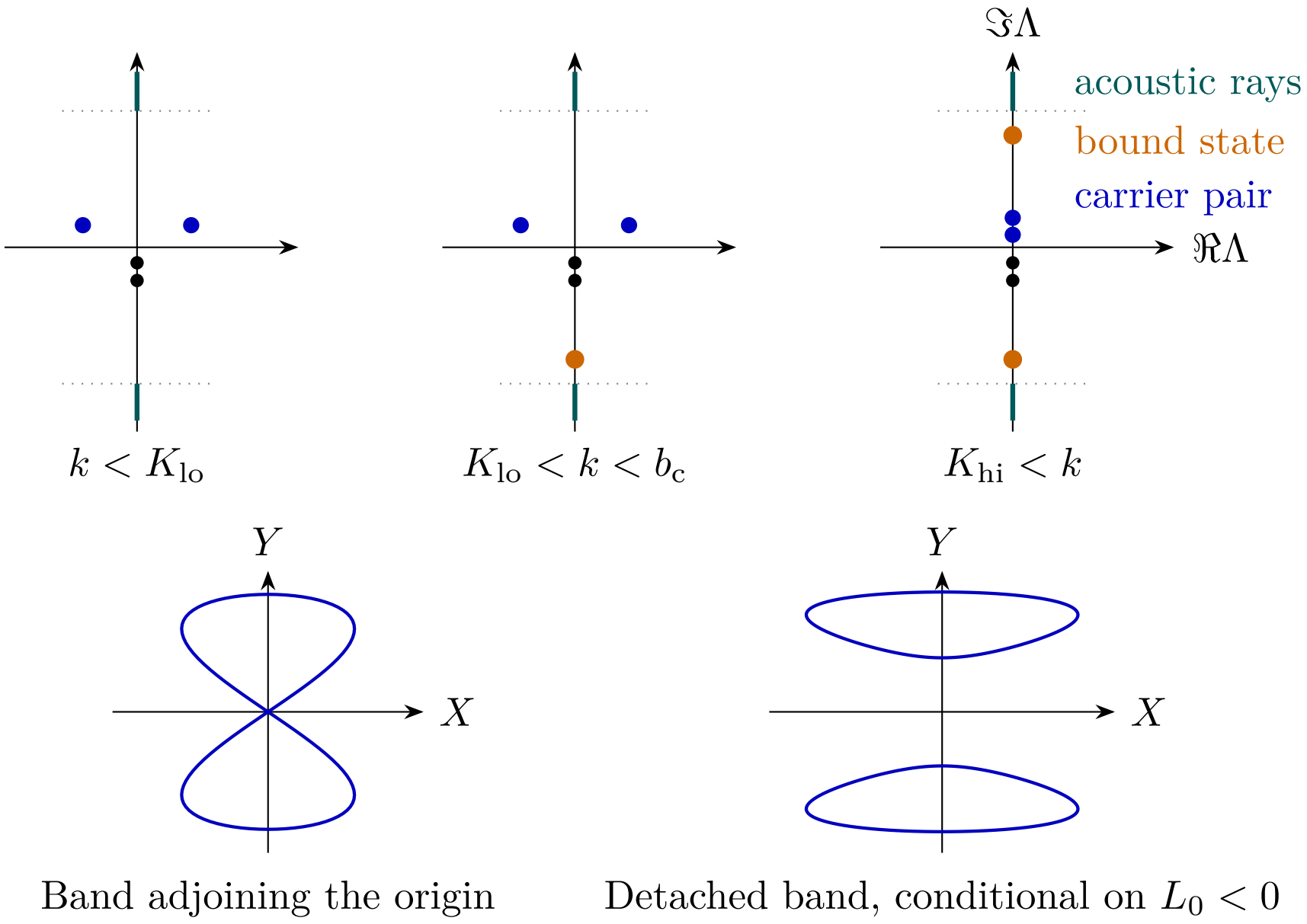
In Figure~\ref{fig:joint-spectral-topology} an acoustic cutoff adds
one imaginary eigenvalue. The unique carrier pair supplies the
off-axis branches. Thus the two threshold intersections in the
joint window still give a single carrier figure eight.

In the critical regime $\varepsilon=2h$, $s^2=\zeta h$,
Proposition~\ref{thm:ordering} gives
$K_--K_+=8rM_\alpha d\,h^{5/2}+O(h^{7/2})$
uniformly for bounded $\zeta$.

\subsection{Interaction on the quartic carrier scale}

Fix a small positive-density, positive-upper-compressibility
background in Theorem~\ref{thm:tail-sign}, with $d\ne0$ at $D_*$.
Evaluate $p,v,B_*,L$ and $L_0$ at $D_*$. In this subsection
$a=s^2$. Set
\[
 C_{\rm a}=4rM_\alpha d,\qquad
 \chi_\zeta=2p^2+\zeta L_0/\sqrt 2,
 \qquad
 \nu_\zeta=\frac{p^2-\zeta^2 B_*+3\zeta L(2/3)}{v\zeta}.
\]
\begin{theorem}\label{thm:quartic-joint}
Fix any $\zeta>0$. Let $a=\zeta h$,
$\varepsilon=2h$, $h>0$. Write $\bar K(D,h)=(K_++K_-)/2$
for the mean of the two acoustic cutoffs. There is an analytic
depth curve
\[
 D_{\rm j}(h)=D_*+\nu_\zeta h+O(h^2)
\]
on which the carrier discriminant vanishes at $k=\bar K(D,h)$.
In the coordinates
\[
 x=\frac{k-\bar K(D,h)}{h^{5/2}},\qquad
 y=\frac{D-D_{\rm j}(h)}{h^{5/2}},
\]
the two acoustic thresholds $x_\sigma(y,h)$ and the carrier
threshold $x_{\rm c}(y,h)$ satisfy, uniformly on bounded sets,
\[
 x_\sigma=-\sigma C_{\rm a}+O(h),\qquad
 x_{\rm c}=\frac{v\zeta}{\chi_\zeta}y+O(h),\qquad
 \partial_y x_\sigma=O(h),\quad
 \partial_y x_{\rm c}=\frac{v\zeta}{\chi_\zeta}+O(h).
\]
The carrier curve meets each acoustic cutoff transversely. The two
crossing depths differ by
$2|C_{\rm a}|\chi_\zeta h^{5/2}/(v\zeta)+O(h^{7/2})$.

The point-spectrum count in the low-frequency gap is
$4+\sum_\sigma\mathbf 1_{\{x>x_\sigma\}}$. Each of the counts
four, five and six occurs with both carrier stability types in
this scaled plane. On the unstable and bound sides, respectively,
\[
 \Re\Lambda_{\rm grow}
  =\sqrt{\chi_\zeta}\,h^{11/4}\sqrt{x_{\rm c}-x}\,[1+O(h)],
 \qquad
 \sqrt{E_{\rm e}}-|\Omega_\sigma|
  =\tfrac14 h^{7/2}(x-x_\sigma)^2[1+O(h)].
\]
At an intersection the carrier collision and the threshold resonance
occur at distinct frequencies. These statements use a physical wave
amplitude $|s|=\sqrt{\zeta h}$.
\end{theorem}

\begin{proof}
Here $C_{\rm a}\ne0$ and $\chi_\zeta>0$ by
Theorem~\ref{thm:tail-sign}. Write $K_\sigma=hZ_\sigma$ and $q=\sqrt h$. The inverse acoustic
equation is $Z_\sigma\mathcal B(\sigma q\sqrt{Z_\sigma},\zeta q^2)=2$.
Its derivative in $Z_\sigma$ at $q=0,Z_\sigma=1$ is $2$.
Thus $Z_\sigma$ is analytic in $D,q$ and the two solutions are
interchanged by $q\mapsto-q$. In particular $\bar K/h=1+O(h)$
is analytic in $h,D$ and $\partial_D\bar K=O(h^2)$.
The signed separation derived above gives
$K_--K_+=2 C_{\rm a} h^{5/2}+O(h^{7/2})$ for $D-D_*=O(h)$.
Analyticity in $D,q$ and $Z_--Z_+=O(q^3)$ also give
$\partial_D(K_--K_+)=O(h^{5/2})$.

Set $D=D_*+h\nu$ and $k=ht$. The discriminant expansion in the
proof of Theorem~\ref{thm:critical-continuation}, divided by $h^2$,
is analytic in $(h,\nu,t)$ near $t=1$. Its value at $h=0$ is
\[
 F_0(\nu,t)=p^2t^2-v\zeta\nu-\zeta^2B_*
                     +\zeta(2+t)L\bigl(2/(2+t)\bigr).
\]
Thus $F_0(\nu_\zeta,1)=0$,
$\partial_\nu F_0=-v\zeta$ and
$\partial_t F_0(\nu_\zeta,1)=\chi_\zeta$ by
\eqref{eq:uniform-neutral-disc}: the $t$-dependent part
of its term linear in $a$ at this order is
$\zeta L_0(\sqrt{1+t^2}-1)$. Substituting
$t=\bar K(D,h)/h$ and applying the implicit function theorem
gives $D_{\rm j}(h)$. Taylor expansion about that exact zero yields
\[
 h^{-7/2}\mathcal D_{\rm c}
   =\chi_\zeta x-v\zeta y+O(h)
\]
in $C^1$ on bounded $(x,y)$ sets. Here the term from variation of
$\bar K$ in $D$ has an extra factor $h$ by the bound above.
The threshold expansions and their derivatives follow. In particular
$x_{\rm c}-x_\sigma$ is strictly increasing in $y$ and changes sign
near $y=-\sigma C_{\rm a}\chi_\zeta/(v\zeta)$, giving the two
crossings and their separation.

Theorem~\ref{thm:fullplane} gives the count, and
$\partial_x\mathcal D_{\rm c}>0$ gives the two carrier types.
Each of the three intervals delimited by the limiting values of
$x_\sigma$ admits open regions on both sides of $x_{\rm c}$
by varying $y$ in a sufficiently large fixed interval.
Integration of $\partial_x\mathcal D_{\rm c}=
h^{7/2}\chi_\zeta[1+O(h)]$ from the actual carrier threshold gives
the relative growth estimate, since $k=h[1+O(h)]$.
At fixed $D,a$, the derivative of $k\mathcal B(\sigma\sqrt k,a)$
is $2+O(h)$ in this window. Integration from $K_\sigma$ gives
$\varepsilon_\sigma-\varepsilon=2h^{5/2}(x-x_\sigma)[1+O(h)]$.
Substitution in \eqref{eq:uniformgap} and division by
$\sqrt{E_{\rm e}}+|\Omega_\sigma|=2\sqrt h[1+O(h)]$ give
the binding estimate. The carrier frequency is $O(h)$ and the
acoustic threshold scale is $\sqrt h$, which separates the
two transitions.
\end{proof}

\subsection{Time response near an acoustic edge}
\label{sec:timedecay}

\subsubsection{An exact formula for the cut jump}

Set $b=\ell_{\rm b}$, $L_\beta=1/\beta+\beta/4$,
$\omega_{\rm e}=kU_b+\sigma q\sqrt{L_\beta}$,
$\omega_{\rm b}=kU_b+\sigma q\sqrt{L_\beta-b^2/\beta}$ and
$G_\sigma(\ell)=1/\mathcal F_\sigma(\ell)$.

Use the normalized mean interface pressure forcing from
Section~\ref{sec:scattering}. Analytic division in
\eqref{eq:edgedivision} gives
\begin{equation}\label{eq:time-division}
 G_\sigma(\ell)=\frac{A_\sigma}{\ell-b}+H_\sigma^{\rm r}(\ell),
 \qquad A_\sigma=F_1(b)^{-1}.
\end{equation}
Here $H_\sigma^{\rm r}$ is analytic and uniformly bounded, with
uniform derivatives on a smaller fixed neighborhood; $A_\sigma$
is real and bounded away from zero. Indeed subtract the value
at $b$ of $1/F_1$ and divide by $\ell-b$.

Write a point on the real propagation ray as
$\omega=\omega_{\rm e}+\sigma q x$, $x>0$. Then
\[
 v=\sqrt{\beta x(2\sqrt{L_\beta}+x)}
   =\sqrt x\,g(x),\qquad g(x)=\sqrt{\beta(2\sqrt{L_\beta}+x)}.
\]
The upper and lower temporal boundary values correspond to
$\ell=-\ii\sigma v$ and $\ell=\ii\sigma v$, respectively.
Fix a real smooth cutoff $\chi(x)$ equal to one near zero, with
compact support in a sufficiently small fixed edge interval.
The cut response in the Cauchy convention used here is
\begin{equation}\label{eq:time-definition}
 \begin{split}
 K_\sigma^{\rm cut}(T)
 &=\frac{q e^{-\ii\omega_{\rm e}T}}{2\pi\ii}
   \int_0^\infty e^{-\ii\sigma qTx}\chi(x)
     [G_\sigma(-\ii\sigma v)-G_\sigma(\ii\sigma v)]\,\dd x,\\
 K_\sigma(T)
 &=K_\sigma^{\rm cut}(T)
 -\mathbf 1_{\{b>0\}}e^{-\ii\omega_{\rm b}T}
       \operatorname{Res}_{\omega=\omega_{\rm b}}G_\sigma .
 \end{split}
\end{equation}
The measure is $q\,\dd x$ on both rays. In this convention a term
$B/(\omega_{\rm b}-\omega)$ contributes $B e^{-\ii\omega_{\rm b}T}$.

Write $\operatorname{erfc}(w)=1-(2/\sqrt\pi)\int_0^w e^{-v^2}\,\dd v$ and $z_+=\max(z,0)$ for real $z$.

\begin{theorem}\label{thm:timedecay}
In the uniform edge windows of Lemma~\ref{thm:uniform},
put $g_0=\sqrt{2\beta\sqrt{L_\beta}}$, $\rho=b/g_0$ and
$C_\sigma=\sigma A_\sigma/(\pi g_0)$. Write $K_\sigma(T)$ for the inverse-frequency response of the
acoustic cut jump localized near $\omega_{\rm e}$, with the
discrete residue included when $b>0$, in the convention of
\eqref{eq:time-definition}. Set $\tau=qT$ and
\[
 \mathcal P_\sigma(z)=
 \int_0^\infty e^{-\ii\sigma y}\frac{\sqrt y}{y+z^2}\,\dd y ,
 \qquad z\in\mathbb R .
\]
For $\tau\ge1$ and $|\rho|\sqrt{\tau}\le M$,
\begin{equation}\label{eq:time-universal}
 K_\sigma(T)=q e^{-\ii\omega_{\rm e}T} C_\sigma\tau^{-1/2}
     \left[\mathcal P_\sigma(z)+2\pi z_+e^{\ii\sigma z^2}\right]
      +O_M(q\tau^{-3/2}),\qquad z=\rho\sqrt\tau .
\end{equation}
The bracket is the restriction of an entire function of $z$:
\begin{equation}\label{eq:time-entire}
 \sqrt\pi e^{-\ii\sigma\pi/4}
 +\pi z e^{\ii\sigma z^2}
     \operatorname{erfc}(-z e^{\ii\sigma\pi/4}).
\end{equation}
The estimate is uniform in the small Floquet exponent and in
the fixed physical amplitude interval. The continuous component
alone satisfies the same estimate with only $\mathcal P_\sigma(z)$,
for all small detunings without the bound on $z$.

At the actual cutoff the continuous response has a nonzero
$\tau^{-1/2}$ leading term. At each fixed nonzero detuning it has
a nonzero $\tau^{-3/2}$ leading term, after separating the
discrete contribution on the bound side. The outgoing-minus-incoming
solution operator for exponentially localized forcing has rank one
on each open ray of the low-frequency disk. At fixed $k>0$ the
operator version of \eqref{eq:time-universal} holds in exponentially
weighted local response spaces, with $A_\sigma$ replaced by the
rank-one pole residue of the solution operator.
\end{theorem}

By \eqref{eq:time-division}, the jump density divided by
$2\pi\ii$ has the exact form
\begin{equation}\label{eq:time-jump}
 j_\sigma(x)=\frac{\sigma A_\sigma}{\pi}
       \frac{\sqrt x\,g(x)}{b^2+x g(x)^2}
       +\frac{H_\sigma^{\rm r}(-\ii\sigma v)-
                     H_\sigma^{\rm r}(\ii\sigma v)}{2\pi\ii}.
\end{equation}
It follows that
\begin{equation}\label{eq:time-remainder}
 j_\sigma(x)=C_\sigma\frac{\sqrt x}{x+\rho^2}+r_\sigma(x),
 \qquad
 |\partial_x^j r_\sigma(x)|\le C_j x^{1/2-j}\quad (j=0,1,2).
\end{equation}
For the second term in \eqref{eq:time-jump} this follows
from oddness in $v$ and analyticity. For the first term use
$g(x)-g_0=O(x)$ and
$g(x)^2-g_0^2=O(x)$ after subtracting the constant-$g_0$
model. The denominators are comparable to $b^2+x$.
The numerator of the first difference contains the factor
$x^{3/2}(b^2+x)$, so it is bounded by
$C x^{3/2}/(b^2+x)\le C\sqrt x$. After differentiation
each denominator costs at most $C/x$, giving the two
derivative bounds and uniformity as $b\to0$.

\subsubsection{Decay, transition profile, and the bound contribution}

Split the $\chi r_\sigma$ integral at $x=\tau^{-1}$. Below it the $O(\sqrt x)$ bound gives $O(\tau^{-3/2})$; above it two integrations by parts give the same bound, including endpoint terms, by \eqref{eq:time-remainder}. For the leading model, removing the cutoff costs $O_N(\tau^{-N})$: the difference is supported away from zero, decays as $x^{-1/2}$ and has integrable positive-order derivatives uniformly in detuning. The substitution $y=\tau x$ yields $\tau^{-1/2}\mathcal P_\sigma(\rho\sqrt\tau)$. The integral is oscillatory at infinity and locally integrable also at $z=0$.

At $b=0$,
$\mathcal P_\sigma(0)=\sqrt\pi e^{-\ii\sigma\pi/4}$,
by the elementary gamma integral with positive Abel
damping and passage to zero damping. For fixed $b\ne0$,
the actual jump density expands at $x=0$ as
\[
 j_\sigma(x)=
 \frac{\sigma g_0}{\pi}
       \left(\frac{A_\sigma}{b^2}-(H_\sigma^{\rm r})'(0)\right)
 \sqrt x+O_b(x^{3/2}).
\]
The leading coefficient is nonzero for small $b\ne0$, since $A_\sigma$ stays away from zero and the regular derivative is bounded. The Abel-damped gamma integral gives the leading factor $\Gamma(3/2)e^{-3\ii\sigma\pi/4}\tau^{-3/2}$. The removed tail has integrable derivatives from order two and contributes arbitrary decay by repeated integration by parts with damping. The remainder is $x^{3/2}$ times an analytic factor near zero. Splitting at $\tau^{-1}$ and integrating three times above it gives $O_b(\tau^{-5/2})$. Restore $q e^{-\ii\omega_{\rm e}T}$ by \eqref{eq:time-definition}.

For $b>0$, the pole on the physical sheet satisfies
\[
 \omega_{\rm b}=\omega_{\rm e}-\sigma q x_{\rm b},
 \qquad
 x_{\rm b}=\sqrt{L_\beta}-\sqrt{L_\beta-b^2/\beta}
           =\rho^2+O(\rho^4).
\]
Changing variables from $\ell$ to $\omega$ at this simple
pole gives
\[
 -\operatorname{Res}_{\omega=\omega_{\rm b}}G_\sigma
   =\frac{\sigma qA_\sigma b}{\beta\sqrt{L_\beta-b^2/\beta}}
   =2\pi q C_\sigma\rho[1+O(\rho^2)].
\]
On $|\rho|\sqrt{\tau}\le M$ the oscillatory factor
$e^{\ii\sigma\tau x_{\rm b}}$ differs from
$e^{\ii\sigma z^2}$ by $O_M(\tau^{-1})$. These estimates
give the discrete term of \eqref{eq:time-universal}
and its stated error. No pole is included on the
growing sheet or at the endpoint itself.

To identify the full profile, put $a=|z|>0$.
For $\Re p>0$, differentiation in $p$ of
\[
 I(a,p)=\int_0^\infty \frac{e^{-p y}}{\sqrt y(y+a^2)}\,\dd y
\]
gives $\partial_p I=a^2 I-\sqrt\pi\,p^{-1/2}$.
The value at $p=0$ is $\pi/a$, by the substitution
$y=a^2u^2$. Solving the scalar equation gives
$I(a,p)=(\pi/a)e^{p a^2}\operatorname{erfc}(a\sqrt p)$,
with the square root of positive real part.
Taking $p\to\ii\sigma$ from $\Re p>0$ and using
$\sqrt y/(y+a^2)=1/\sqrt y-a^2/(\sqrt y(y+a^2))$
yields
\[
 \mathcal P_\sigma(z)=\sqrt\pi e^{-\ii\sigma\pi/4}
 -\pi |z|e^{\ii\sigma z^2}
         \operatorname{erfc}(|z|e^{\ii\sigma\pi/4}).
\]
The formula at $z=0$ follows by continuity. Adding the
bound-state term and using
$\operatorname{erfc}(-w)=2-\operatorname{erfc}(w)$
gives \eqref{eq:time-entire}. In particular, the cusp in the
continuous profile is canceled when the physical bound pole
is included.

\subsubsection{Operator jump and a time scale resolving both edges}

On an open acoustic ray the difference of the outgoing and
incoming responses to the same localized forcing solves the
homogeneous equations. It has only the two conjugated wave
components in the zero harmonic and a localized remainder.
The space of such homogeneous solutions is one-dimensional:
fixing the incoming amplitude determines a solution by
Theorem~\ref{thm:fullplane}, and a difference with zero incoming
amplitude would be a homogeneous outgoing solution.
The jump therefore has rank at most one. It is nonzero
at each open-ray point. For a direct test, take as prescribed
force the potential pencil applied to a bare incoming wave
cut off at depth, with zero boundary displacements.
This force is localized by the far-field equation,
exponential coefficient convergence and the compact
cutoff derivatives. The cutoff wave itself solves the
incoming problem for that force. Its difference from
the outgoing solution has a nonzero incoming coefficient.
Thus the rank is exactly one.

At fixed $k$ and in common exponentially weighted input
and output spaces, the inhomogeneous elimination in
Section~\ref{sec:scope} gives an operator Laurent formula
as in \eqref{eq:time-division}. The residue is rank one:
only the last scalar pivot can vanish, and the prescribed
mean pressure data detect its pole. The analytic remainder
is bounded uniformly in nearby detunings for those fixed
spaces and fixed $k$. Applying the estimates of
\eqref{eq:time-jump}--\eqref{eq:time-remainder} in operator
norm gives \eqref{eq:time-universal} with the operator
residue and fixed-$k$ constants. This proves
Theorem~\ref{thm:timedecay}.

\begin{corollary}\label{cor:time-twoedge}
Take $d\ne0$, $\varepsilon=2k$ and $|s|\le L_0\sqrt{k}$ for fixed
$L_0$. Put $T=k^{-7/2}\mathfrak t$ with $\mathfrak t$ in
a compact subset of $(0,\infty)$. The two modal parameters
in \eqref{eq:time-universal} converge to
$z_\sigma^0=2\sigma rM_\alpha d\sqrt{\mathfrak t}$, and
\[
 k^{-2}e^{\ii\omega_{{\rm e},\sigma}T} K_\sigma(T)
 \ \longrightarrow\
 -\frac{\sigma}{2\pi\sqrt{\mathfrak t}}
   \left[\mathcal P_\sigma(z_\sigma^0)
             +2\pi(z_\sigma^0)_+e^{\ii\sigma(z_\sigma^0)^2}\right].
\]
The convergence is uniform over the stated amplitude and time
ranges. Exactly one of the two limits contains a discrete
contribution, at the edge with $\sigma=\operatorname{sgn}d$.
\end{corollary}
\begin{proof}
The individual cutoff shift from Theorem~\ref{thm:signedsplit},
the flat expansion \eqref{eq:flatcutoff}, and the signed detachment in Proposition~\ref{thm:scattering}
give $b_\sigma=4\sigma rM_\alpha d\,k^{3/2}+O_{L_0}(k^2)$.
Here $\beta=2$ and $g_0=2$, so
$\rho_\sigma=2\sigma rM_\alpha d\,k^{3/2}+O_{L_0}(k^2)$.
Since $\tau=k^{-3}\mathfrak t$ and $q=\sqrt k$,
$q\tau^{-1/2}=k^2/\sqrt{\mathfrak t}$.
At the joint flat endpoint $F_1(b)\to-1$, so
$C_\sigma\to-\sigma/(2\pi)$. The oscillatory integral
$\mathcal P_\sigma$ is continuous in real $z$:
on bounded intervals of $y$ use domination by $y^{-1/2}$,
and its tail is uniformly small on compact $z$ sets
by one integration by parts. Substitution in
\eqref{eq:time-universal} proves the asserted limits.
\end{proof}

\section{High-frequency interface mechanisms}\label{sec:high-mechanisms}

\subsection{Kelvin--Helmholtz modes and ill-posedness}
\label{sec:kh}

The upper and lower materials allow a tangential velocity jump.
The short-wave limit of this interface has the classical
compressible vortex-sheet dispersion \cite{MilesVortex,CoulombelSecchi}.
Here we derive its consequences for the hydrostatic waveguide
and for the actual small Stokes waves. For the effect of surface
tension on the competing shear and gravity terms in an
incompressible two-fluid model, see \cite{lannes}.

\subsubsection{A simple unstable phase speed and exact flat eigenmodes}

For $\Im c>0$, let
\[
 \mu_+(c)=\sqrt{1-\alpha(c-U_+)^2},\qquad
 \mu_-(c)=\sqrt{1-\varepsilon(c-U_b)^2}
\]
have positive real parts. These are analytic there: the square
root argument can meet the real axis inside this half-plane
only at $c-U_j$ purely imaginary, where it is positive.
The limiting equation is
\begin{equation}\label{eq:kh-symbol}
 F_{\rm sh}(c)=
  r\,\frac{(c-U_+)^2}{\mu_+(c)}
    +\frac{(c-U_b)^2}{\mu_-(c)}=0 .
\end{equation}
\begin{proposition}
\label{thm:kh}
Fix $D>0$, $r\in(0,1)$, $\alpha\ge0$ and a flat velocity jump
$d=U_b-U_+\ne0$. Assume the strictly subsonic branch setting of
Section~\ref{sec:model} when considering nonflat waves.
There is $\varepsilon_*>0$ such that for
$0\le\varepsilon<\varepsilon_*$ the flat wave has a simple
Kelvin--Helmholtz root $c_\star$ of the limiting phase-speed
equation \eqref{eq:kh-symbol}, with $\Im c_\star>0$. At
$\varepsilon=0$ it is the unique root in the upper half-plane.
For each fixed Bloch exponent $k$ and all sufficiently large
positive integers $n$, there is an exact finite-energy modal
eigenfrequency
\[
 \omega_n=(n+k)c_\star+O(1).
\]
The flat evolution therefore cannot generate a strongly continuous
semigroup on a Sobolev phase space containing these smooth modes
with their modal evolution.

For $0<\alpha$ and $0<\varepsilon<\varepsilon_*$, the
high-frequency obstruction persists on every sufficiently small
analytic Stokes wave on this branch. More precisely, at any fixed
Bloch exponent and in every integer bulk Sobolev order $m\ge0$,
the linearized forced Euler problem fails an a priori estimate
with no loss of derivatives, even with homogeneous pressure and
two-sided kinematic conditions at the interfaces. The estimate uses the same Sobolev order for the response and the bulk forcing. The obstruction is obtained by localized
irrotational packets at the interface.
\end{proposition}

At $\varepsilon=0$, use the equivalent holomorphic function
\[
 r z^2+(z-d)^2\sqrt{1-\alpha z^2},\qquad z=c-U_+.
\]
For $|z|\ge8|d|$, the estimate $|(1-d/z)^{-2}-1|<1$ puts $z^2/(z-d)^2$ in the right half-plane, so a zero would force the square root to have negative real part. On the real subsonic interval the two terms are nonnegative and cannot vanish together. Beyond it the second term is imaginary while $rz^2>0$; at the sonic endpoints the first is nonzero. The real-axis nonvanishing also holds at $\alpha=0$. Joint continuity on the compact range from zero to the chosen $\alpha$ gives a uniform lower bound on the compact real interval. A common contour above the real axis counts all upper zeros, independently of $\alpha$. At $\alpha=0$ the sole upper root is
\[
 c_\star=\frac{rU_++U_b}{1+r}
                +\ii\frac{\sqrt r\,|d|}{1+r}.
\]
It is simple and is the only upper root, counted with
multiplicity. This proves the same conclusion for every
finite $\alpha$ at $\varepsilon=0$. The simple root
persists analytically for small $\varepsilon$, with
positive imaginary part and positive real parts of both
vertical decay factors.

To realize it in the flat physical problem, put $N=n+k$,
$\omega=Nc$, and $b_j=N^2(c-U_j)^2$ (with $U_-=U_b$).
The enthalpy equation in either layer is
$h_j''-\gamma_j h_j'-(N^2-\gamma_j b_j)h_j=0$.
The kinematic conditions read $h_j'(0)=b_j e_I$.
At the free surface the two conditions give
$h_+'(D)=b_+h_+(D)$. With $e_I=1$, the lower solution
has trace $h_-(0)=b_-/\lambda_{-,N}^+$, where
\[
 \lambda_{j,N}^{\pm}=\gamma_j/2
        \pm N\sqrt{\mu_j(c)^2+\gamma_j^2/(4N^2)} .
\]
It has finite energy since the growing real part in
$\lambda_{-,N}^+$ gives decay at depth after conjugating
by the square root of the density. In the upper strip
write $h_+=A e^{\lambda_{+,N}^+ z}+
 B e^{\lambda_{+,N}^- z}$. The free-surface row gives
\[
 \frac{A}{B}=
 \frac{b_+-\lambda_{+,N}^-}{\lambda_{+,N}^+-b_+}
       e^{-(\lambda_{+,N}^+-\lambda_{+,N}^-)D}.
\]
Uniformly on a small complex disk about $c_\star$, the
coefficient before the exponential is bounded and the
exponential is $O(e^{-c_0N D})$ for some $c_0>0$. Thus
\[
 h_+(0)=\frac{b_+}{\lambda_{+,N}^-+O(N e^{-c_0 ND})}.
\]
Substitute both traces into
$r h_+(0)-h_-(0)+(1-r)e_I=0$ and divide by $-N$.
The resulting analytic scalar is $F_{\rm sh}(c)+O(N^{-1})$,
uniformly on the disk. Rouch\'e's theorem gives one
simple upper root there, and the nonvanishing derivative
of the limiting scalar gives $c_N=c_\star+O(N^{-1})$.
This proves the exact frequency asymptotic. In particular
$\Re(-\ii\omega_n)\to+\infty$ on each Bloch fiber.
A strongly continuous semigroup is exponentially bounded
in time; on the normalized modal vectors it would have
norm at least $e^{T\Re(-\ii\omega_n)}$ at any fixed
$T>0$, a contradiction.

\subsubsection{Packets satisfying the exact moving-interface rows}

We now fix a small wave and positive compressibilities in both
layers. Use an arc-length coordinate $\theta$ on a patch of its
interface, centered at $\theta=0$, and a signed normal coordinate
$y$, positive into the upper layer. Choose the patch away from
the free surface. Denote the steady tangential velocity and the
density at its center by $u_j^0$ and $R_j^0$. For small waves the
frozen equation \eqref{eq:kh-symbol}, with these velocities and
density ratio, still has a simple upper root $c^0$ by analytic
persistence and the strict flat inequalities. Write
$\mu_j^0=\sqrt{1-\gamma_j(c^0-u_j^0)^2}$ with positive real
part, $d_+=-1$, $d_-=1$ and
\[
 a_j=-\ii(c^0-u_j^0)/(d_j\mu_j^0),\qquad
 H_j^0=\ii(c^0-u_j^0)a_j.
\]
Hence $d_j\mu_j^0 a_j=-\ii(c^0-u_j^0)$ and
$R_+^0 H_+^0=R_-^0 H_-^0$.

Work in physical coordinates on the patch. A compactly supported
packet defines an element of any fixed Bloch fiber by extending
quasiperiodically, or equivalently by multiplying by $e^{-\ii kx}$
before periodic extension. Let $\chi$ be a nonzero smooth function
supported in a bounded interval about zero. Set
$f_N(\theta)=e^{\ii N\theta}\chi(\sqrt N\theta)$ and
$\lambda_N=-\ii N c^0$. Let $\psi(y)$ be a smooth cutoff equal
to one near $y=0$, supported inside the normal coordinate patch.
Take normal displacement $\eta_N=N^{-1} f_N$, zero free-surface
displacement, and profiles
\[
 \phi_j^{(0)}=N^{-1}a_j f_N(\theta)e^{d_jN\mu_j^0 y}\psi(y),
 \qquad
 h_j^{(0)}=H_j^0 f_N(\theta)e^{d_jN\mu_j^0 y}\psi(y).
\]
All fields have time dependence $e^{\lambda_N T}$.
These profiles solve the frozen principal bulk equations
when cutoff derivatives are omitted.

Writing vertical graph displacement as
$\sqrt{1+I_x^2}\,\eta_N$, the two kinematic conditions
\eqref{eq:kin} in these coordinates take the form
\[
 \partial_y\phi_j|_{y=0}
 =(\lambda_N+u_j^\tau(\theta)\partial_\theta+B_j(\theta))\eta_N .
\]
Here $u_j^\tau$ is the tangential trace and $B_j$ is the order-zero term from the interface metric and $R_j u_j$ in \eqref{eq:kin}. Let $D_{j,N}$ be the right-hand side minus $\partial_y\phi_j^{(0)}|_{y=0}$. The frozen identity cancels the leading term. On the support, the speed difference is $O(|\theta|)$, differentiated cutoff contributes $N^{-1}O(\sqrt N)$, and the zeroth-order term is $O(N^{-1})$. Thus $e^{-\ii N\theta}D_{j,N}=O(N^{-1/2})$ with cost $O(\sqrt N)$ per envelope derivative. Add $D_{j,N}(\theta)y e^{d_jN\mu_j^0 y}\psi(y)$, of zero trace and normal derivative $D_{j,N}$.

The Lagrangian pressure row is $R_+^I h_+-R_-^I h_-+B_p(\theta)\eta_N=0$ with smooth $B_p$. Its residual $D_{p,N}$ on $h_j^{(0)}$ has the same $O(N^{-1/2})$ envelope bounds by the frozen pressure identity. Subtract $(D_{p,N}/R_+^I)e^{-N\mu_+^0y}\psi(y)$ from the upper enthalpy. This imposes exact pressure continuity, with zero free-surface traces by support and no interface forcing.

\subsubsection{The resulting obstruction to a Sobolev estimate}

With $\gamma_j>0$, the linearized Bernoulli and mass equations
with bulk forcing may be written
\begin{align*}
 (\partial_T+\mathbf U_j\cdot\nabla)\phi_j+h_j&=f_j,\\
 \gamma_j(\partial_T+\mathbf U_j\cdot\nabla)h_j+
      R_j^{-1}\nabla\cdot(R_j\nabla\phi_j)&=g_j .
\end{align*}
The second identity uses steady mass conservation.
The first source produces an irrotational momentum source
$\nabla f_j$. For integer $m\ge0$, let $X_m$ measure the
piecewise bulk $H^m$ norms of $(\nabla\phi_j,h_j)$, with
density weight, and the graph $H^{m+1/2}$ norms of displacement.
Measure the bulk source in $Y_m$ by the $H^m$ norms of
$(\nabla f_j,g_j)$ with the same bulk weights.
The factors $\gamma_j$ and the smooth densities are fixed
and positive and do not affect the packet powers.
The estimate excluded is the following, for any fixed
$T_0>0$ with a constant independent of the smooth solution:
\begin{equation}\label{eq:kh-apriori}
 \|W(T)\|_{X_m}\le C_{T_0}
   \left(\|W(0)\|_{X_m}+\int_0^T\|(\nabla f,g)(t)\|_{Y_m}\,\dd t\right),
 \qquad 0\le T\le T_0 .
\end{equation}
Here $W$ comprises the bulk perturbations and the two graph
displacements.

Define $f,g$ as the corrected packet residuals. At $T=0$ the leading bulk fields $(\nabla\phi_j^{(0)},h_j^{(0)})$ have order-one amplitudes, with at least one nonzero since $\Im c^0>0$. The tangential and normal widths are $N^{-1/2},N^{-1}$, and $m$ tangential derivatives give leading multiplier $(\ii N)^m$ while envelope derivatives cost at most $O(\sqrt N)$. Both lifts are $O(N^{-1/2})$ in these bulk fields: the velocity lift has effective factor $y=O(N^{-1})$ before taking the gradient, and the enthalpy lift has that amplitude directly. Thus $\|W_N(0)\|_{X_m}\ge c_m N^{m-3/4}$.

The normal-rate equation and Bernoulli coefficients cancel the frozen principal residual. Freezing and metric errors are $O(|\theta|+|y|)$, hence effectively $O(N^{-1/2})$: $|y|e^{-N\Re\mu_j^0|y|}$ is bounded by $CN^{-1}$ times a weaker exponential. Tangential envelope derivatives cost $O(\sqrt N)$ and normal cutoff errors are exponential. The first-order operator on $(\nabla\phi_j,h_j)$, after taking $\nabla f_j$, gives errors at most $O(\sqrt N)$ in the leading scale, also on the $O(N^{-1/2})$ lifts. The bounds include curvature, lower-order density terms and $m$ derivatives, each costing at most $N$; derivatives of coefficients contribute no oscillatory multiplier. The support widths give the source bound $C_mN^{m-3/4}\sqrt N$, with constants for the fixed wave, patch and fiber.

At time $T$ both norms acquire the factor
$e^{\Re\lambda_N T}$, where
$\Re\lambda_N=N\Im c^0$. Substituting into
\eqref{eq:kh-apriori} and dividing by
$e^{\Re\lambda_N T}\|W_N(0)\|_{X_m}$ yields
\[
 1\le C_{T_0}\bigl(e^{-N\Im c^0 T}+O(N^{-1/2})\bigr).
\]
At any fixed $T\in(0,T_0]$ the right-hand side tends to zero.
This proves Proposition~\ref{thm:kh}. The flat proof gives actual
modal eigenvalues, and the nonflat proof gives failure of the
stated forced estimate on each wave. In particular the
low-frequency time response of Theorem~\ref{thm:timedecay}
is meaningful in its frequency window even on a family for
which the all-frequency estimate fails.

\begin{corollary}\label{cor:kh-coexistence}
On a positive-density, positive-compressibility subfamily, a
growing Benjamin--Feir carrier and two simple acoustic bound
states coexist at a single small Floquet exponent on waves for
which \eqref{eq:kh-apriori} fails at high frequency.
\end{corollary}
\begin{proof}
Use the open focusing family of Lemma~\ref{thm:cone}, with
$U_b$ chosen away from the integer resonances and different
from the upper flat velocity. Take $\alpha>0$, and fix $\beta$
in the compact coexistence interval of
Corollary~\ref{thm:coexistence}. Let $\varepsilon=\beta k<\varepsilon_*$
and take $Bk\le |s|\le s_0$, shrinking the common amplitude
bound so that Proposition~\ref{thm:kh} applies. Both conclusions
then apply to the same waves, including in the same Bloch
fiber in the forced estimate.
\end{proof}

\subsubsection{A variable phase and arbitrarily accurate packets}
\label{sec:kh-finiteloss}

\begin{theorem}
\label{thm:kh-finiteloss}
Consider a small analytic Stokes wave in the setting of
Section~\ref{sec:model}, with both compressibilities positive.
Suppose the local frozen interfacial equation has a simple
upper half-plane root $c(\theta)$ near an interface point of
arc length $\theta_0$, and that
\begin{equation}\label{eq:kh-phasecondition}
 \Im\frac{c'(\theta_0)}{c(\theta_0)}<0
\end{equation}
Then, at every fixed Bloch exponent,
for each pair of integers $m,L\ge0$ and any $T_0>0$, the
forced Sobolev estimate \eqref{eq:kh-apriori} fails also
with $X_{m+L}$ on the initial data and $Y_{m+L}$ on the bulk
forcing. More precisely, at the complex growth frequencies
$\lambda_N=-\ii N c(\theta_0)$ there exist packets satisfying
both material kinematic conditions and the pressure condition
exactly, whose residual relative to the packet size is smaller
than every prescribed negative power of $N$.

The phase condition holds on a positive-density, positive-
compressibility open subfamily of sufficiently small nonflat
Stokes waves with $A_*>0$ and $d\ne0$. This subfamily includes
waves carrying the low-frequency Benjamin--Feir mode and both
simple acoustic bound states of Corollary~\ref{thm:coexistence}.
\end{theorem}

Construct the packets in normal coordinates using a complex phase \cite{DenckerSjostrandZworski}.

Translate $\theta_0$ to zero and put $c_0=c(0)$.
Use the local phase
\[
 \varphi(0)=0,\qquad p(\theta)=\varphi'(\theta)
       =c_0/c(\theta).
\]
Since $p(0)=1$ and
$\Im p'(0)=-\Im(c'(0)/c_0)>0$, a small fixed arc has
$\Im\varphi(\theta)\ge c_1\theta^2$ with $c_1>0$.
Write $\delta=N^{-1}$ and $Y=|y|/\delta$, with $y$ the signed
normal coordinate. The temporal factor is
$e^{-\ii c_0 T/\delta}$.
The upper and lower signs of $\partial_y$ relative to
$\partial_Y$ are denoted by
$\sigma_+=1$ and $\sigma_-=-1$.

Eliminate enthalpy by \eqref{eq:bulk}. To order $J$ in $\delta$, take interface displacement
and bulk potentials with spatial profiles
\begin{equation}\label{eq:beam-ansatz}
 \eta=\delta e^{\ii\varphi/\delta}\sum_{j=0}^J\delta^j b_j(\theta),
 \qquad
 \phi_\pm=\delta e^{\ii\varphi/\delta}
       \sum_{j=0}^J\delta^j a_{\pm,j}(\theta,Y).
\end{equation}
At leading order the bulk equations are
$(\partial_Y^2-\kappa_\pm^2)a_{\pm,0}=0$, where
\[
 u_\pm=u_\pm^\tau(\theta),\qquad
 q_\pm=c_0-u_\pm p,\qquad
 \kappa_\pm=\sqrt{p^2-\gamma_\pm q_\pm^2}.
\]
The roots extend from the positive-real-part choices at
$\theta=0$ and satisfy $\Re\kappa_\pm\ge c_2>0$
on the arc. Let $A_\pm$ denote boundary traces of the
decaying exponential profiles. The leading boundary matrix
$M(\theta,p)$ acting on $(A_+,A_-,b)$ has equations
\begin{equation}\label{eq:beam-matrix}
 -\sigma_j\kappa_j A_j+\ii q_j b=0\quad(j=+,-),
 \qquad
 R_+^I \ii q_+ A_+-R_-^I \ii q_- A_-=0 .
\end{equation}
These follow from the kinematic row
$\partial_y\phi_j=(\partial_T+u_j\partial_\theta+B_j)\eta$,
and enthalpy trace $h_j=\ii q_j A_j$ at leading order.
The two kinematic pivots are nonzero.
Eliminating them leaves a nonzero multiple of
$pF_{\rm sh}(c_0/p)$ with the local densities and velocities,
since $\kappa_j=p\sqrt{1-\gamma_j(c_0/p-u_j)^2}$.
Thus the chosen phase gives a one-dimensional kernel,
spanned by a smooth vector $r_0$ with displacement component
one. For any smooth nonzero left null row $l_0$,
\begin{equation}\label{eq:beam-simple}
 l_0 (\partial_p M)r_0\ne0
\end{equation}
there, because $c(\theta)$ is a simple phase-speed root and
$\partial_p(c_0/p)\ne0$.

For the recursion, Taylor-expand the bulk coefficients in the normal
coordinate at $y=0$, conjugate by $e^{\ii\varphi/\delta}$,
and use $\delta\partial_y=\sigma_j\partial_Y$.
After multiplication by $\delta$ the bulk equation for
\eqref{eq:beam-ansatz} starts at order zero.
At any higher order $j$ the known bulk source is a polynomial
in $Y$ times $e^{-\kappa_\pm Y}$. This follows inductively:
normal Taylor factors give powers of $Y$, and tangential
differentiation of the exponential gives another polynomial
factor. A particular solution of
$(\partial_Y^2-\kappa_\pm^2)a=P(Y)e^{-\kappa_\pm Y}$
with trace zero has the same form: for $a=Qe^{-\kappa_\pm Y}$
solve $Q''-2\kappa_\pm Q'=P$ on polynomials and fix $Q(0)=0$.
The homogeneous decaying part then has a free boundary trace.
At each order, insert the particular profiles in the three
boundary rows and use the matrix $M$ on the remaining traces
and displacement.

At order $j\ge1$, the free scalar coefficient of $r_0$
from order $j-1$, denoted $b_{j-1}$ up to a fixed choice of
complement, enters the projected equation as
\begin{equation}\label{eq:beam-transport}
 \frac1{\ii}l_0 M_p r_0\,\partial_\theta b_{j-1}
       +B(\theta)b_{j-1}=f_{j-1}(\theta).
\end{equation}
Here $B$ is smooth and $f_0=0$, and for higher orders the
right-hand side involves only coefficients already fixed.
To verify the derivative coefficient, freeze at the point
$\theta$ and keep just terms where a first derivative lands
on the scalar amplitude. For the principal parts of each
bulk and boundary equation these terms are obtained by
replacing $p$ by $p+\delta \xi$ and identifying
$\xi b$ with $\partial_\theta b/\ii$. In the bulk the
derivative with respect to $p$ of the decaying profile
$A_j e^{-\kappa_j Y}$ solves the resulting differentiated
equation with zero boundary trace when $A_j$ is held fixed.
It is precisely the trace-zero particular solution in the
recursion. Substitution of its normal derivative in the
boundary equations supplies the $p$ derivative of the
normal symbol in \eqref{eq:beam-matrix}. The direct
tangential derivatives in those equations produce the
remaining entries of $M_p$. Terms where a derivative lands
on $p$, the eigenvector or a coefficient act on $b$ without
differentiating it, and lower principal orders cannot
differentiate $b$ at this same order in $\delta$.
Projection by $l_0$ gives \eqref{eq:beam-transport}.

By \eqref{eq:beam-simple} the transport equation is a regular
complex scalar ordinary differential equation on the arc.
Choose $b_0(0)=1$ and zero initial values for the later free
coefficients. At each order the transport equation fixes the
previous scalar, then invert $M$ on its fixed local complement
to compute the remaining components of the new traces.
This determines profiles through every finite $J$. The last
free scalar may be set to zero, since it is first differentiated
at order $J+1$.

Multiply the profiles by cutoffs equal to one near
$\theta=y=0$ and supported in the patch. The tangential
cutoff derivatives give exponentially small errors by
$\Im\varphi\ge c_1\theta^2$ on their support, and likewise
for normal cutoff derivatives by $\Re\kappa_\pm\ge c_2$.
The normalized bulk and interface remainders are of
order $\delta^{J+1}$ in the profile amplitudes. More
explicitly, after extraction of the oscillatory factor,
Taylor's formula in $y=\pm\delta Y$ bounds them by
$C_J\delta^{J+1}$ times a polynomial in $Y$ and a
decaying exponential; on the graph the amplitude bound
is $C_J\delta^{J+1}$. The same bounds hold for each
fixed number of envelope derivatives. At the distant
cutoff supports these bounds can be weakened by any
fixed power of $\delta$ without affecting the estimates.

Apply the lifts of Section~\ref{sec:kh}. The kinematic mismatch $D_j(\theta)$ is canceled by $D_j(\theta)y e^{-\kappa_j|y|/\delta}\psi(y)$. The trace and Bernoulli pressure trace are unchanged, the latter by steady tangency. Cancel the pressure mismatch with a decaying upper enthalpy lift, which contributes a bulk Bernoulli source. Both lifts are $O(\delta^{J+1})$ in velocity and enthalpy and $O(\delta^J)$ in the first-order bulk residual. Graph sources and free-surface traces vanish. Extend in the Bloch fiber as in Section~\ref{sec:kh}.

At the center the leading fields are nonzero by $b_0(0)=1$ and \eqref{eq:beam-matrix}. The widths $\sqrt\delta,\delta$ give $\|W_N(0)\|_{X_m}\asymp N^{m-3/4}$: restrict the lower bound to $|\theta|\lesssim N^{-1/2}$, $|y|\lesssim N^{-1}$ and integrate the Gaussian and normal decay for the upper bound. Tangential derivatives have leading multiplier $(\ii N p)^m$ with $p$ bounded away from zero. For $\eta$ of size $N^{-1}$, interpolation of the two integer surface norms gives the same upper bound in $H^{m+1/2}$. With $L$ extra derivatives,
\[
 \|W_N(0)\|_{X_{m+L}}\le C N^L\|W_N(0)\|_{X_m},\qquad
 \|(\nabla f_N,g_N)(0)\|_{Y_{m+L}}
     \le C_J N^{L-J}\|W_N(0)\|_{X_m}.
\]
The power $J$ may be chosen arbitrarily. All these norms
acquire the factor $e^{N\Im c_0 T}$ in time. In the
finite-loss version of \eqref{eq:kh-apriori}, divide by
$e^{N\Im c_0 T}\|W_N(0)\|_{X_m}$ at fixed $T>0$.
The right-hand side is bounded by
$C[N^L e^{-N\Im c_0 T}+N^{L-J-1}]$, which tends
to zero with $J>L$. This proves the obstruction
with every finite integer loss. A noninteger finite loss would likewise imply an estimate with the next larger integer loss.

\subsubsection{Verification on a physical open subfamily}

At the incompressible endpoint of Section~\ref{sec:branch} choose $U_+>0$ at $r=0$ and $U_b\ne0$ away from the lower resonances and $U_+$. The rigid-bed carrier has $U_+^2=\tanh D$ and potential $-sU_+(\cosh z/\sinh D)\sin x$, with normal derivatives $0$ at the bed and $-sU_+\sin x$ at the surface. Hence the first cosine coefficient $a_+$ of the interface tangential speed tends to $-U_+/\sinh D\ne0$. At $r=0$ the lower equation is independent of the upper wave and its integer derivative invertible, giving $a_-=O(r)$ by analyticity. The interface metric changes only at $O(s^2)$, so the coefficients also apply in arc length.

At $\alpha=\varepsilon=0$ the local upper root has real
and imaginary parts
\[
 A=\frac{r u_++u_-}{1+r},\qquad
 B=\frac{\sqrt r\,|u_--u_+|}{1+r}.
\]
Write their coefficients of $s\cos\theta$ as $A_1,B_1$
and their flat values as $A_0,B_0$. Then
$A_0\to U_b$, $A_1=O(r)$, $B_0=O(\sqrt r)$, and
$B_1/\sqrt r\to-\operatorname{sgn}(d)a_+|_{r=0}\ne0$.
The coefficient of $s\cos\theta$ in $\arg c$ is
$(A_0B_1-B_0A_1)/(A_0^2+B_0^2)$ and hence is nonzero
for fixed sufficiently small $r>0$. At this fixed $r$,
the coefficient remains nonzero for both compressibilities
positive and sufficiently small by smooth continuation
of the wave and simple phase-speed root. Thus $\arg c$
is nonconstant for every sufficiently small nonzero $s$.
Its continuous periodic derivative has both signs, so
\eqref{eq:kh-phasecondition} holds at some point.
Choose $D$ large and the parameters within the open
focusing subfamily where $A_*>0$. Finally the coexistence
interval of Corollary~\ref{thm:coexistence} can be used with
$\varepsilon=\beta k$ sufficiently small and nonzero
$|s|\ge Bk$. The conditions persist and apply on the
same waves. This completes the proof of
Theorem~\ref{thm:kh-finiteloss}.

\subsection{Wave-generated shear at zero flat jump}
\label{sec:createdshear}

\begin{theorem}
\label{thm:createdshear}
There is a strictly subsonic analytic focusing family of
positive-density, positive-compressibility Stokes waves
that contains flat states with $U_b=U_+$. The flat jump
$d=U_b-U_+$ is a local parameter. On this family the
following assertions hold, for $|d|$ and $|s|$ sufficiently
small.
\begin{enumerate}
\item At $d=s=0$ the flat linearized problem has a positive
energy conserved on every Bloch fiber. In particular no
finite-energy mode grows exponentially at any wave number.
\item For every $s\ne0$, the tangential velocity jump
$\Delta(x)=u_-^\tau(x)-u_+^\tau(x)$ of the nonflat wave
satisfies
\begin{equation}\label{eq:created-Delta}
 \Delta(x)=d+s\Delta_1\cos x+O_{C^1}(s^2),
 \qquad |\Delta_1|\ge a_0>0 .
\end{equation}
The constants are uniform in a sufficiently small background
parameter neighborhood. At some point of the interface
the local upper half-plane phase-speed branch has
$\Im c\ge c_1(|d|+|s|)$ and
$\Im(\partial_\theta c/c)\le -c_2|s|$, where $\theta$
is arc length and $c_1,c_2>0$. Consequently
Theorem~\ref{thm:kh-finiteloss} applies to every such
nonflat wave, including the equal-flat-velocity slice
$d=0$. The packets there have growth frequencies with
real parts bounded below by $c_1|s|N$.
\item A sufficiently small wave on this family with
identically continuous tangential velocity across the
interface is flat. This rigidity follows directly from
the two Bernoulli laws, the density jump and the lower
steady nonresonance.
\end{enumerate}
On the equal-flat-velocity slice, these high-frequency
conclusions hold on waves with the low-frequency
Benjamin--Feir growth and two acoustic bound states of
Corollary~\ref{thm:coexistence}.
\end{theorem}

\subsubsection{An analytic family across the equal-velocity slice}

Choose $D$ large and finite with $\tanh D>1/2$, and set
$U_0=\sqrt{\tanh D}$. At the endpoint $r=\alpha=\varepsilon=0$,
the normalized upper equation has the rigid-bed
wave-number-one carrier at upper speed $U_0$. If the lower
speed is also $U_0$, no steady lower harmonic resonates:
$U_0^2<1$ and $nU_0^2>1$ for $n\ge2$.
Fix this finite depth before perturbing the parameters,
so the lower complementary inverse is bounded.
The normalized carrier bifurcation in
Section~\ref{sec:branch} then gives an analytic family
near this background.

To see that zero flat jump is an actual parameter slice,
let $U_+^{\rm flat}=V(U_b,r,\alpha,\varepsilon)$ denote the
upper speed selected by the flat carrier condition. The
simple and transverse upper carrier gives analyticity.
At $r=\alpha=\varepsilon=0$, the normalized upper
rigid-bed problem is independent of $U_b$, hence
$\partial_{U_b}V=0$ there. The equation
$U_b-V(U_b,r,\alpha,\varepsilon)=d$ therefore determines
$U_b$ analytically for $d$ near zero. For each such
background we hold the prescribed lower far-field speed
fixed as we follow its amplitude branch. The adjusted
upper speed on the branch is even in $s$ by half-period
translation, and differs from $U_+^{\rm flat}$ by
$O(s^2)$. We now take $r>0,\alpha>0,\varepsilon>0$
small. The separation of carrier and long-wave speeds
and the sign $A_*>0$ persist as in
Section~\ref{sec:cone}, since they already hold at the
large finite depth rigid-bed endpoint. Strict steady
subsonicity also persists.

\subsubsection{The conserved energy of the flat, common-speed problem}

Let $U=U_b=U_+^{\rm flat}$ and
$\mathcal D=\partial_T+U\partial_x$; on a Bloch fiber
the horizontal derivative is $D_k$. Use the complex
quadratic energy
\begin{equation}\label{eq:created-energy}
 \mathcal E=
 \frac12\sum_j\int R_j
      \bigl(|\nabla_k\phi_j|^2+\gamma_j|h_j|^2\bigr)
 +\frac12\int_{\mathbb T}
        \bigl(R_s|\zeta_S|^2+(R_b-R_i)|\zeta_I|^2\bigr).
\end{equation}
The volume integrals are over one horizontal period
and the corresponding layer. In the bulk the linear
equations are $\mathcal D\phi_j=-h_j$ and
$\gamma_j R_j\mathcal D h_j=-\nabla_k\cdot(R_j\nabla_k\phi_j)$.
Differentiate the energy of each layer, multiply the
equations by the conjugate energy variables and take
real parts. Tangential convection contributes zero
by periodic integration; the bulk terms cancel after
integration by parts. The top boundary flux is
$-\Re\int R_s\bar h_+\,\mathcal D\zeta_S$;
the interface contributions add to
$\Re\int(R_i\bar h_+-R_b\bar h_-)\mathcal D\zeta_I$
because both kinematic rows have the same convective
derivative. The top pressure row gives $h_+=\zeta_S$.
The interface pressure row gives
$R_i h_+-R_b h_-=-(R_b-R_i)\zeta_I$.
Thus the boundary fluxes cancel the derivatives of
the two gravitational terms in \eqref{eq:created-energy}.
For finite-energy eigenfunctions, this integration
can first use a depth cutoff and then pass to depth
infinity by the bulk energy bound. The resulting
identity for a mode is
$2\Re\lambda\,\mathcal E=0$, where $\lambda$ is its
temporal exponent. The energy is positive on nonzero
physical perturbations, so no finite-energy exponentially
growing mode exists at common flat velocity.

\subsubsection{Quantitative production of shear and localization}

At the endpoint $r=\alpha=\varepsilon=0$, the first
upper potential over the rigid bed is
\[
 -s\,U_0\,\frac{\cosh z}{\sinh D}\sin x .
\]
It solves the Laplace equation, has zero bottom normal
derivative, and has the required normal derivative
$-sU_0\sin x$ on the flat free surface. Hence the
coefficient of $s\cos x$ in its trace tangential
velocity is $-U_0/\sinh D$. The lower interface and
lower potential at first order are independent of the
upper wave at $r=0$, and the lower integer problem is
invertible at this endpoint. The lower trace has zero
first amplitude coefficient there. At nonzero small
parameters the first coefficients persist continuously.
The tangent length factor has no first-order correction
at a flat interface, and varying the upper steady speed
gives no first-order mean by the $s\mapsto-s$ symmetry.
This proves \eqref{eq:created-Delta}, with
$\Delta_1$ tending to $U_0/\sinh D>0$.
The same smooth expansion implies
$\partial_x u_+^\tau=O(s)$ and
$\partial_x r_I=O(s)$ for the local density ratio
$r_I=R_+^I/R_-^I$. Choose its background in a fixed small
positive interval separated from zero, and choose
$u_+^\tau$ uniformly positive by continuity from $U_0$.

Next let $\Delta=\Delta(x)\ne0$ and set
$c=u_+^\tau+\Delta z$ in the local frozen equation
\eqref{eq:kh-symbol}. Dividing by $\Delta^2$ gives
\begin{equation}\label{eq:created-root}
 r_I\frac{z^2}{\sqrt{1-\alpha\Delta^2 z^2}}
   +\frac{(z-1)^2}{\sqrt{1-\varepsilon\Delta^2(z-1)^2}}=0.
\end{equation}
At $\Delta=0$ the two roots are
$z=(1\pm\ii\sqrt{r_I})/(1+r_I)$, both simple.
The analytic implicit function theorem in $\Delta^2$,
uniform for the local positive density ratios and small
compressibilities, gives a conjugate pair with
corrections $O(\Delta^2)$ and smooth parameter derivatives.
The upper root of $c$ uses the sign of $\Delta$ in the
choice of the imaginary part of $z$. Thus on a patch of
fixed sign of $\Delta$,
\[
 \Re c=u_+^\tau+\frac{\Delta}{1+r_I}+O(\Delta^3),
 \qquad
 \Im c=\frac{\sqrt{r_I}}{1+r_I}|\Delta|+O(|\Delta|^3).
\]
In particular the upper root is simple at every point
where $\Delta\ne0$. Differentiating the phase, using
$\partial_x\Delta=O(|s|)$ and the steady derivative
bounds, yields uniformly on each such patch
\begin{equation}\label{eq:created-arg}
 \partial_x\arg c
  =\frac{\sqrt{r_I}}{(1+r_I)u_+^\tau}
         \operatorname{sgn}(\Delta)\,\partial_x\Delta
          +O(|\Delta|\,|s|).
\end{equation}
For this estimate one differentiates the two analytic
root branches separately. It does not require
differentiability of the chosen upper root through a
zero of $\Delta$.

Consider $x=\pi/4$ and $x=3\pi/4$. Among the two leading
values $d\pm s\Delta_1/\sqrt2$, one has absolute value
$|d|+|s\Delta_1|/\sqrt2$. At that point
$|\Delta|\ge c(|d|+|s|)$ for small $s$, while
$|\partial_x\Delta|\ge c'|s|$ by the same expansion.
The leading coefficient in \eqref{eq:created-arg}
has a positive lower bound. Within a small enough
neighborhood the error is less than half the leading
derivative magnitude. The steady tangential velocities
and density traces are even in $x$, so the local root
is also even on the reflected patch. Reflect the
selected point if necessary to give negative phase
derivative. Conversion from $x$ to $\theta$ multiplies
the derivative by a positive bounded metric factor.
These are the two bounds in the theorem. Apply
Theorem~\ref{thm:kh-finiteloss} at this point for each
fixed nonzero wave. Its packet construction gives
growth $N\Im c$ and excludes the finite-loss estimate.
The residual constants can depend on the chosen wave
as $s\to0$; the stated bound on the growth coefficient
does not require a uniform localization radius.

\subsubsection{Rigidity of a continuous tangential velocity}

For completeness consider a small steady configuration
on the same family whose tangential velocities agree
everywhere on the interface. Both velocity vectors
are tangent to the stationary graph, so their traces
agree as vectors. In each irrotational layer the steady
Bernoulli law is $H_j+z+|\mathbf U_j|^2/2=C_j$.
Their difference along the interface shows that
$H_+^I-H_-^I$ is constant. Since the pressure traces agree,
differentiating the pressure equality gives
\[
 (R_+^I-R_-^I)\,\partial_\theta H_+^I=0 .
\]
The strict density jump persists on the small branch,
so both traces of enthalpy and pressure are constant
along the interface.

The lower steady problem is now a free-surface problem
with a constant prescribed pressure and its given
far-field state. The local lower projected Neumann
solve used in Section~\ref{sec:branch} gives an analytic
lower pressure map for this problem. Its derivative
at the flat endpoint has symbol $|n|U_0^2-1$ for
$n\ne0$, with nonzero constant coefficient $-1$ after
normalizing by density. It is invertible between
the boundary Sobolev orders by the lower integer
nonresonance and order-one principal bound. The
derivative remains invertible for the nearby
backgrounds used here. Therefore for a constant
pressure near the flat pressure there is a unique
nearby lower graph. The translated horizontal
interface with the prescribed pressure is such a
solution: its hydrostatic pressure is a strictly
monotone function of height. The lower flow is
accordingly uniform tangentially.

The upper potential on this horizontal interface
has constant tangential derivative and zero normal
derivative. By periodicity its tangential derivative
after subtracting the uniform upper flow is zero.
Subtract an additive constant from that perturbation
potential as well. The potential and its normal
derivative now vanish on the lower boundary of the
upper layer. The strictly subsonic analytic
potential equation is noncharacteristic there:
it determines the second normal derivative, and
successive normal differentiations determine all
normal derivatives from these Cauchy data. They
are all zero, since the constant potential solves
the same equation. Analyticity implies uniform
upper flow first near the boundary and then
through the connected upper layer. The Bernoulli
law and constant free-surface pressure then give
a horizontal free surface. This proves the claimed
rigidity.

Finally choose $\beta$ in the coexistence interval
of Corollary~\ref{thm:coexistence}, set
$\varepsilon=\beta k$ and use the family parameter
$d=0$ at that value of $\varepsilon$. The focusing
sign and the speed separation are uniform for small
$k$. For $Bk\le |s|\le s_0$ after shrinking $s_0$,
Corollary~\ref{thm:coexistence} supplies the growing
carrier and both simple acoustic states while the
present theorem supplies the high-frequency
obstruction. This completes the proof of
Theorem~\ref{thm:createdshear}.

\subsection{Angular confinement and pseudomodes}
\label{sec:high-directions}

\subsubsection{The boundary pencil and its norms}

For parameter-elliptic background see \cite{AgranovichVishik}. Eliminate enthalpy by the Bernoulli equation
\eqref{eq:bulk}. The exact bulk expression, divided
by the steady density, is
\[
 P_j(\Lambda)\phi_j=
 R_j^{-1}\nabla_k\cdot(R_j\nabla_k\phi_j)
  -\gamma_j(\Lambda+\mathbf U_j\cdot\nabla_k)^2\phi_j .
\]
Here $\nabla\cdot(R_j\mathbf U_j)=0$ by steady mass conservation.
The two surface rows and the three interface rows
are the kinematic and Lagrangian pressure equations
of Section~\ref{sec:bloch}, written in normal
graph displacement. Let $\mathcal P(\Lambda)$ be
this full pencil, including the bulk rows. Below a
fixed depth use the density conjugation
$e^{-\varepsilon z/2}$, continued smoothly as a
positive factor into the upper part of the lower
domain. In these coordinates the deep lower
coefficients tend exponentially to constants.

For $\varpi=|\Lambda|\ge1$, use local Fourier weight $(\varpi^2+|\xi|^2)^{\ell/2}$ in $H^\ell_\varpi$, equivalent at integer order to $\sum_{j=0}^{\ell}\varpi^{\ell-j}\|D^j f\|_{L^2}$. Use fixed partitions of unity and half-space extension and restriction. The $\mathcal X_\varpi$ norm uses $H^2_\varpi$ for two bulk potentials and $H^{3/2}_\varpi$ for the two displacements. The $\mathcal Y_\varpi$ norm uses $L^2$ for the bulk residuals and $H^{1/2}_\varpi$ for the five boundary residuals. Equivalence constants are uniform in $\varpi$. In a fixed Bloch fiber, a limiting direction admits superalgebraically accurate pseudomodes if $\Lambda_j/|\Lambda_j|$ tends to that direction, $|\Lambda_j|\to\infty$, and unit $\mathcal X_{|\Lambda_j|}$ states have $\mathcal Y_{|\Lambda_j|}$ residuals $O(|\Lambda_j|^{-M})$ for every fixed $M$.

\begin{theorem}
\label{thm:high-directions}
Fix a sufficiently small analytic Stokes wave with strictly
subsonic bulk velocities, positive compressibilities and
nonzero tangential traces at both material graphs. Fix
$0<\eta<1$, and let $\mathcal S_\eta$ be the set of directions
$\Lambda/|\Lambda|$ with $\Re\Lambda\ge\eta|\Lambda|$.
Let $\mathcal A_\eta$ be the closed set of directions in
$\mathcal S_\eta$ obtained from
$-\ii c(x)$ and its conjugate, where $c(x)$ ranges over
the upper-half-plane roots of the frozen interfacial equation
\eqref{eq:kh-symbol} at the wave interface.
Only roots whose directions belong to $\mathcal S_\eta$
are included.

For every closed subset of the unit circle contained in
$\mathcal S_\eta\setminus\mathcal A_\eta$, the exact
finite-energy boundary pencil is invertible for
all sufficiently large $|\Lambda|$. Its inverse is uniformly bounded from $\mathcal Y_\varpi$ to $\mathcal X_\varpi$. In particular,
every accumulation direction of unbounded
finite-energy eigenfrequencies in this sector
belongs to $\mathcal A_\eta$.

For the positive-density, nonzero-flat-jump family of
Section~\ref{sec:kh-finiteloss}, take the lower compressibility
and amplitude sufficiently small and choose $\eta$ so that the
continued Kelvin--Helmholtz branch lies strictly inside this
sector. Then $\mathcal A_\eta$ consists of two reflected
angular intervals, which may overlap. On the physical
subfamily with nonconstant phase of the simple local root,
every regular phase value in the interiors of those intervals
has a sequence of arbitrarily accurate quasimodes on its
exact ray. Every direction in $\mathcal A_\eta$ is the limit
of directions of such sequences. Thus the closed set of
directions admitting superalgebraically accurate pseudomodes
is exactly $\mathcal A_\eta$.
\end{theorem}

\subsubsection{The constant-coefficient inverses}

For bulk points the frozen Fourier multiplier,
up to sign, is
\[
 |\zeta|^2+\gamma_j(\Lambda+\ii\mathbf U_j\cdot\zeta)^2,
       \qquad \zeta\in\mathbb R^2 .
\]
Normalize $|\zeta|+\varpi=1$. At a zero with $\varpi>0$ the imaginary part forces $\Im\Lambda+\mathbf U_j\cdot\zeta=0$, giving a strictly positive real part. At $\varpi=0$ positivity follows from subsonicity. Compactness gives the uniform lower bound $c(|\zeta|+\varpi)^2$, including the discrete horizontal frequencies of the deep bulk. Thus the full-space inverse maps $L^2$ to $H^2_\varpi$.

At a boundary point use arc-length and signed
normal coordinates. The frozen flow is tangent
to the boundary. For tangential Fourier frequency
$\xi$ put $b_j=\Lambda+\ii u_j^\tau\xi$ and
\[
 \kappa_j=\sqrt{\xi^2+\gamma_j b_j^2},\qquad \Re\kappa_j>0 .
\]
The same compactness argument gives
$\Re\kappa_j\ge c(\varpi+|\xi|)$.
Also $|b_j|\ge c(\varpi+|\xi|)$: for
$\varpi>0$ use the real part of $\Lambda$ and
compactness, and at $\varpi=0$ use the nonzero
trace velocity. For a free surface, the pressure
condition at principal order determines the
decaying potential amplitude by its coefficient
$-R_+ b_+$, and the kinematic row then determines
the displacement. At the interface, denote the
decaying amplitudes by $A_\pm$. The three
principal boundary equations are
\[
 -\kappa_+A_+-b_+\zeta_I=0,\qquad
 \kappa_-A_--b_-\zeta_I=0,\qquad
 -R_+^I b_+A_++R_-^I b_-A_-=0 .
\]
After the two normal-rate pivots, the scalar
coefficient is
\[
 \frac{R_+^I b_+^2}{\kappa_+}
       +\frac{R_-^I b_-^2}{\kappa_-}.
\]
At $\xi=0$ it equals
$\Lambda(R_+^I/\sqrt\alpha+R_-^I/\sqrt\varepsilon)$.
At $\varpi=0$ it is nonzero by strict subsonicity
and nonzero speeds. At $\xi>0$, set $c=\ii\Lambda/\xi$;
its zeros are exactly those of the local
\eqref{eq:kh-symbol}. Negative $\xi$ gives the
conjugate $\Lambda$ directions. It follows by
compactness after $\varpi+|\xi|=1$ that, outside
the prescribed angular set, the full boundary
matrix inverse has size $C/(\varpi+|\xi|)$.

For bulk forcing, solve the constant
bulk equation with zero trace. This can be
done by a full-line Fourier inverse of the
odd reflection in the normal variable, since
there is no mixed normal convection at the
frozen boundary. Its normal flux trace in
$H^{1/2}_\varpi$ is bounded by the $L^2$
bulk data. Subtract these flux traces from the
boundary data and use the decaying amplitudes
just found. The $H^2_\varpi$ size of an exponential
with boundary amplitude $A$ is controlled by
the $H^{3/2}_\varpi$ size of $A$: for each
frequency the two derivatives cost at most
$C(\varpi+|\xi|)^2$ and the normal $L^2$
integration gives $C(\varpi+|\xi|)^{-1/2}$.
The matrix bound gives exactly the same
$H^{3/2}_\varpi$ control for the graph unknown.
This proves the frozen inverses with constants
uniform over the chosen closed angular set.

\subsubsection{Patching and the full inverse}

Cover the bounded part of the layers and the graphs
with finitely many small coordinate patches, together
with a single deep lower patch. Use coverings of bounded overlap. On the deep patch take
the far-field model, choosing the cutoff depth so that
the highest-order coefficient errors are small. Use
the same cutoffs on each graph and its adjacent bulk
sides, and choose their squares to sum to one.
Freeze the highest-order bulk and boundary coefficients
on each remaining patch. The continuity of the
coefficients permits an arbitrarily small bound on
their variation in $L^\infty$ by shrinking the patches.
When applied to $H^2_\varpi$ functions in bulk,
the corresponding highest-order remainder has norm
bounded by that small factor times the domain norm.
The same conclusion holds on the boundaries in
$H^{1/2}_\varpi$. In detail, for multiplication by a
coefficient of sup norm at most $\delta$ with bounded
first derivative, its $L^2$ multiplier bound is
$\delta$, and its $H^1_\varpi$ bound is at most
$C(\delta+\varpi^{-1}\|\partial_\theta a\|_\infty)$.
Interpolation gives the asserted small bound in
$H^{1/2}_\varpi$ for large $\varpi$.
The gravity terms, coordinate lower-order terms,
density conjugation terms and cutoffs' commutators
are one parameter order lower, giving an additional
$O(\varpi^{-1})$ relative bound.

For the summation use the squared local norms. The
multiplication by the cutoffs has a square-sum estimate
with a leading constant controlled by the overlap, first
in $L^2$ and $H^1_\varpi$ by the product rule and then at
fractional orders by interpolation. Derivatives of these
cutoffs enter only in terms small at large $\varpi$.
The same argument bounds the sum of localized outputs
of the frozen inverses. Thus the leading constants in
the absorption do not grow with the number of patches.
The frozen estimates applied to localized unknowns
can therefore be summed and absorbed to give
\begin{equation}\label{eq:kh-parameter-bound}
 \|W\|_{\mathcal X_\varpi}\le
 C\|\mathcal P(\Lambda)W\|_{\mathcal Y_\varpi}.
\end{equation}
For existence, apply each frozen inverse to the
correspondingly cut-off right-hand side, multiply
the resulting unknowns by the same cutoff and sum.
This defines an approximate right inverse bounded
from $\mathcal Y_\varpi$ to $\mathcal X_\varpi$.
Applying the true pencil gives the identity
because the squared cutoffs sum to one, plus
coefficient errors and commutators with the bounds
just described. For the deep patch the inverse
is the constant-coefficient inverse on the
Bloch cylinder, with data extended past the
cutoff before inversion. Shrink the patches
and then increase the frequency threshold so that
the right error has norm less than one.
Its Neumann inverse gives surjectivity; the
estimate already gives injectivity. The pressure
pencil is equivalent to the energy mode equations
by exact Bernoulli elimination. The frozen estimates
also hold one derivative lower by the same Fourier
bounds, with the data and graph orders shifted
together. Tangential difference quotients in the
localized equations then raise the regularity of a
homogeneous energy solution, and the bulk equation
recovers the normal regularity. Thus an energy
eigenmode belongs to the domain of the inverse and
\eqref{eq:kh-parameter-bound} excludes actual
eigenvalues as stated.

\subsubsection{The angular set and its optimality}

Consider the open subfamily near a flat nonzero-jump
background with $\alpha>0$ fixed. In any fixed
sector $\Im c\ge\eta|c|$, all local upper roots
stay in a compact subset of the open half-plane
for small $s,\varepsilon$, provided $c$ is a root.
Near zero the flat, strictly subsonic principal sum
in \eqref{eq:kh-symbol} is positive and separated
from zero, uniformly on the small wave.
For large $|c|$ the upper term is $O_\alpha(|c|)$:
its denominator has size bounded below by a
constant times $\sqrt\alpha|c|$. The absolute size
of the lower term is at least
$C|c|^2/(1+\sqrt\varepsilon|c|)$.
First take the large-radius bound sufficiently
large, and then take $\varepsilon$ small.
The lower term then strictly dominates the
upper one beyond that bound. On the remaining
compact sector, the local frozen equation
converges to the flat equation at $s=\varepsilon=0$.
That equation has exactly one simple upper
root by Proposition~\ref{thm:kh}. Uniform analytic
continuation on a small disk around the root
and a lower bound on the complementary
compact set give the unique branch $c(x)$.
Choose $\eta$ below the angular ratio of
this limiting root and take the wave and
compressibility smaller so the branch stays
strictly inside the sector. The local branch
is near a fixed nonzero complex number so
its phase can be chosen real-valued and
periodic. Thus its continuous range is an
interval, and conjugation gives the other
reflected interval in the $\Lambda$-plane.
On the open family where the first amplitude coefficient
of the phase is nonzero, as proved in
Section~\ref{sec:kh-finiteloss}, write it as
$\arg c(x)=\arg c_\star+b_{\rm ph}s\cos x+O(s^2)$
at fixed background compressibilities. The endpoints
of that range are $\arg c_\star\pm |b_{\rm ph}s|+O(s^2)$.
The two high-frequency angular intervals therefore open
to first order in wave amplitude on this family.

On the subfamily of
Section~\ref{sec:kh-finiteloss} the phase is
nonconstant. A regular value strictly between
its minimum and maximum has a point with
negative phase derivative on the circle:
crossings at a regular value are transverse
and the periodic crossings in each direction
balance. Use the phase construction of
Section~\ref{sec:kh-finiteloss} at such a point.
In the present pencil norms its truncated
profiles \eqref{eq:beam-ansatz} are already
quasimodes before exact boundary lifting:
the bulk normalized residual has absolute
size $O(N^{-J})$ in the leading bulk amplitude
scale, and the first-order boundary residuals
have size $O(N^{-J-1})$ in their trace amplitudes.
These powers follow by extracting the
temporal and tangential frequency and using
the recursion there. In the bulk $H^2_\varpi$
norm the potential has leading size
$N^{1-3/4}$, while the bulk residual in $L^2$
has size at most $C_JN^{-J-3/4}$.
On the interface the $H^{1/2}_\varpi$
normalization costs $N^{1/2}$ and the
tangential localization contributes $N^{-1/4}$.
Thus these residuals too are superalgebraically
small relative to the packet size by increasing
$J$. The entire packet is supported in a
single local patch before Bloch extension.
Conjugation gives the reflected phase rays
in any fixed fiber by the same local
extension argument.

Regular phase values are dense in the phase
range by analyticity and nonconstancy.
To include the endpoints and any critical
values, choose regular values approaching
them and at the $j$th value take order $J$
and then frequency sufficiently large that
the normalized residual is at most
$|\Lambda_j|^{-j}$. This yields the
limiting directions claimed. Conversely,
a sequence converging to a direction outside
the closed angular set contradicts
\eqref{eq:kh-parameter-bound} on a small
closed angular neighborhood there. This
proves Theorem~\ref{thm:high-directions}.
The sharp direction statement is for
pseudomodes; it does not assert existence
of actual eigenvalues along each ray.

\section{Exact unstable point spectrum}\label{sec:exact-spectrum}

\subsection{Continuation of unstable spectral clusters}
\label{sec:exact-nonflat}

\begin{proposition}
\label{thm:exact-nonflat}
Fix the strictly subsonic analytic branch at a background with
$0<\alpha$, $0<r<1$, $U_+U_b\ne0$ and $d\ne0$ at
$\varepsilon=0$. Consider the flat, periodic spectral problem
at $(s,k,\varepsilon)=(0,0,0)$. Let
$\{\mathcal C_j\}_{j=1}^J$ be any finite collection of pairwise
disjoint closed disks contained in $\Re\Lambda>0$ whose
boundaries contain no flat eigenvalue. Then, for sufficiently
small $|s|,k,\varepsilon$ with $k>0$ and $\varepsilon\ge0$,
each disk contains the same number of finite-energy
eigenvalues of the exact Stokes-wave problem, counted with
algebraic multiplicity. The smallness bounds may depend on the
disks. If a disk contains just one flat eigenvalue as a point,
of multiplicity $m_j$, the eigenvalues in that disk lie within
\[
 O\bigl((|s|+k+\sqrt{\varepsilon})^{1/m_j}\bigr)
\]
of the flat eigenvalue.
\end{proposition}

Continue each flat cluster through the exact boundary pencil. The lower zero Fourier channel requires a separate inverse as $k,\varepsilon\to0$.

\subsubsection{A high-temporal-frequency reduction at the singular endpoint}

Fix a compact set $\mathcal K$ in $\Re\Lambda>0$
containing the disks of Proposition~\ref{thm:exact-nonflat}
in its interior. The constants below may depend on
$\mathcal K$. For the upper potential use the full
Neumann solve with both kinematic data. At the flat
endpoint its homogeneous kernel is trivial throughout
$\mathcal K$. Indeed, with zero prescribed flux, each
upper harmonic $n$ satisfies
\[
 \int_0^D R_+\bigl(|\phi_n'|^2+n^2|\phi_n|^2\bigr)
 +\alpha(\Lambda+\ii nU_+)^2\int_0^D R_+|\phi_n|^2=0 .
\]
If $\Im(\Lambda+\ii n U_+)\ne0$, its imaginary part
rules out a nonzero solution; otherwise its real part
does, since $\Re\Lambda>0$ and $\alpha>0$. This includes
the mean harmonic. The large harmonics obey a
uniform elliptic estimate because their principal
horizontal factor is $1-\alpha U_+^2>0$.
For the finite remaining harmonics the one-dimensional
Neumann solution is holomorphic on an open neighborhood
of $\mathcal K$. The flat inverse is therefore bounded
uniformly there in the elliptic and trace orders of
Section~\ref{sec:uniform}. A Neumann series gives
the full upper inverse after flattening for small
$|s|,k,\varepsilon$, uniformly on $\mathcal K$.
There is no division by $k$ in this solve.

The lower tail exponent is
\begin{equation}\label{eq:exact-tail}
 t=\frac{\varepsilon}{2}
       +\sqrt{k^2+\frac{\varepsilon^2}{4}
                    +\varepsilon(\Lambda+\ii kU_b)^2}.
\end{equation}
For real small $k,\varepsilon$ with $k>0$ take the
root of positive real part. For $\varepsilon>0$ the
argument cannot be on the nonpositive real axis:
if its imaginary part vanishes, then
$\Im(\Lambda+\ii kU_b)=0$ and the argument is positive.
For $\varepsilon=0$ it gives $t=k$. The root is
holomorphic in $\Lambda$ and
$|t|\le C_{\mathcal K}(k+\sqrt{\varepsilon})$.
Extend $t$ to zero at the endpoint.

Use the unscaled lower potential
\begin{equation}\label{eq:exact-decomp}
 \phi_-=\phi_{\rm loc}(\zeta_I)
               +A\bigl(e^{tz}+\psi_{\rm loc}\bigr).
\end{equation}
The two localized potentials solve the bulk equation
and match the nonmean part of the kinematic data;
the tail correction has the opposite nonmean flux
to the bare exponential. To compute it, subtract
the far-field residual of the bare exponential
before applying the localized inverse. The omitted
reference residual vanishes by \eqref{eq:exact-tail}.
At the endpoint $\varepsilon=k=s=0$ the lower bulk
operator is the Laplacian independent of $\Lambda$.
The nonzero horizontal modes have bounded
exponentially weighted Neumann inverses, and the
mean is solved by two integrations from depth with
its interface flux left free. These are the
localized inverses of Section~\ref{sec:uniform}.
They extend by a Neumann series, with uniform bounds
on $\mathcal K$, since the lower density and the
flattened coefficients differ from their reference
operators by small bounded terms in these spaces.
Use a fixed weight smaller than the lower coefficient
decay rate and the nonzero-mode vertical rates at
the endpoint. On this weight the subtracted tail
data depend analytically on $t,\Lambda$ and the
other small parameters. The dependence on the
actual $k,\varepsilon$ after \eqref{eq:exact-tail}
is continuous, with modulus
$O_{\mathcal K}(k+\sqrt\varepsilon)$ relative to
$k=\varepsilon=0$.

The remaining lower kinematic equation is its mean
flux condition. Keep this scalar equation undivided
and keep $A$ as an independent coordinate in the
pressure rows. This leaves two graph pressure
equations and one scalar lower mean flux equation.
They define a boundary pencil
\[
 \mathcal B(\Lambda;s,k,\varepsilon):
  H^{m+1}(\mathbb T)^2\times\mathbb C
     \longrightarrow H^m(\mathbb T)^2\times\mathbb C
\]
for fixed sufficiently high Sobolev order $m$.
The kinematic forcing uses one tangential derivative
of the graphs; their Neumann traces gain one derivative
in the potential, and pressure takes a tangential
derivative of that trace. Together with the ordinary
trace and product bounds this gives, in these
spaces,
\begin{equation}\label{eq:exact-modulus}
 \|\mathcal B(\Lambda;s,k,\varepsilon)
     -\mathcal B(\Lambda;0,0,0)\|
 \le C_{\mathcal K}(|s|+k+\sqrt\varepsilon).
\end{equation}
All these pencils are holomorphic in $\Lambda$ near
$\mathcal K$. At physical parameters the reduction
is exact: the two interior solves and the far-field
decomposition are invertible eliminations. In
particular the sole permissible slow zero harmonic
in the lower energy space is the exponential in
\eqref{eq:exact-decomp}, with decay after density
conjugation by \eqref{eq:exact-tail}. The other
harmonics use the fixed weighted inverse. The same
decomposition applies to any finite-energy mode:
subtract the localized particular solutions from
its far-field constant-coefficient equations and
use the energy condition to select the allowable
homogeneous exponentials.

At $s=k=\varepsilon=0$ the lower mean kinematic
equation becomes $\Lambda R_b e_I=0$, where $e_I$
is the interface mean. It fixes $e_I=0$ since
$\Re\Lambda>0$. The upper mean problem remaining
after this constraint is the free surface over
a rigid bottom. Its homogeneous pressure row has
no root in the right half-plane, by the positive
upper bulk plus free-surface energy of
\eqref{eq:created-energy} with the lower layer
omitted and zero bottom flux. This gives a
nonzero pivot for the surface mean $e_S$.
Finally the lower constant tail has enthalpy
$-\Lambda A$, so its coefficient in the mean
interface pressure row is nonzero. Thus the
endpoint mean three-by-three block is invertible
throughout $\mathcal K$. Keeping the lower tail amplitude avoids division by its vanishing flux coefficient.

\subsubsection{Finite analytic determinants and spectral multiplicity}

At the flat endpoint the nonzero harmonics decouple
from each other and from the mean. Choose the dynamic
rows as upper surface pressure and lower minus upper
interface pressure. For large $|n|$ the two-by-two
pressure blocks have leading diagonal
\begin{equation}\label{eq:exact-principal}
 |n|\operatorname{diag}
 \left(
 \frac{R_s U_+^2}{\sqrt{1-\alpha U_+^2}},
 \quad R_b U_b^2+
              \frac{R_i U_+^2}{\sqrt{1-\alpha U_+^2}}
 \right).
\end{equation}
Indeed the kinematic-to-enthalpy factor is
$-(\Lambda+\ii nU_j)^2$, and the upper and lower
vertical rates have respective leading magnitudes
$|n|\sqrt{1-\alpha U_+^2}$ and $|n|$.
The pressure response evaluated on the same
boundary is the corresponding factor divided by
its signed rate. The free surface and the
interface couple through the finite upper layer
by exponentially small off-diagonal terms.
Gravity has order zero, as do the remaining
corrections on this compact $\Lambda$ set.
Both diagonal coefficients in
\eqref{eq:exact-principal} are positive.
Therefore a single high Fourier complement,
with the remaining modes and the scalar tail
retained, has a uniformly bounded inverse from
$H^m$ to $H^{m+1}$ at the endpoint. By
\eqref{eq:exact-modulus} it remains invertible
on the deformed waves.

The finite-dimensional Schur determinant is
holomorphic on a neighborhood of the disks and
differs from its endpoint value by
$O_{\mathcal K}(|s|+k+\sqrt\varepsilon)$ there.
Its endpoint zero set consists of the eigenvalues
of the finite retained nonzero harmonics, by the
mean pivot above. For each fixed nonzero harmonic
these roots are isolated. One way to check that
its determinant does not vanish identically in
$\Re\Lambda>0$ is to take $\Lambda$ real positive
and large at the flat endpoint. The lower
pressure response has nonzero leading order
$\Lambda^2/|n|$, the upper free-surface response
has order $\Lambda$ with nonzero leading
coefficient from its acoustic vertical rate,
and the cross terms through the upper depth
are exponentially small. The determinant
therefore is nonzero for sufficiently large
positive $\Lambda$ at that harmonic. In
particular the flat spectrum is locally finite
in $\Re\Lambda>0$.

On the chosen boundaries the flat Schur
determinant is bounded away from zero. Scalar
Rouch\'e counting shows that the number of
zeros inside each disk, with multiplicity, is
preserved. All eliminated maps are holomorphic
and invertible, so these zeros give exact
finite-energy eigenvalues with the claimed
algebraic multiplicities. If a disk contains
only a flat eigenvalue $\Lambda_j$ of
multiplicity $m_j$, its flat determinant factors
as $(\Lambda-\Lambda_j)^{m_j}$ times a
nonvanishing holomorphic function on a smaller
disk. By counting on the smaller disk all
perturbed roots lie there, and the determinant
difference bound at each such root gives
$|\Lambda-\Lambda_j|^{m_j}\le
 C(|s|+k+\sqrt{\varepsilon})$. This proves
Proposition~\ref{thm:exact-nonflat}.

\subsubsection{Isolation of the individual high-frequency flat modes}

One can choose disks around individual high-frequency modes
with multiplicity one on an open subset of the preceding
backgrounds. This observation also gives a linear perturbation
estimate for each prescribed mode. Assume in addition
$\Re c_\star\ne0$ at $\varepsilon=0$. This holds on a small
compressibility, positive-velocity subfamily by the
incompressible formula in Section~\ref{sec:kh}.

Use $\omega=\ii\Lambda$ and a closed upper-half-plane sector
$\Im\omega\ge\theta|\omega|$, with fixed $\theta>0$ small
enough to contain the ray of $c_\star$ in its interior.
For the flat problem at $\varepsilon=k=0$ and nonzero
horizontal harmonic $n$, the upper discriminant is
\[
 n^2+\alpha^2/4-\alpha(\omega-nU_+)^2 .
\]
The real part of its positive-real-part square root is bounded
below by $b_0(|n|+|\omega|)$ for large $|n|+|\omega|$ in
this sector, for some $b_0>0$. To see this, divide by
$(|n|+|\omega|)^2$ and use compactness. If the normalized
frequency is nonzero, a real discriminant requires
$\Re(\omega-nU_+)=0$ in the limiting variables, and the
discriminant is then strictly positive. If the frequency
tends to zero in those variables, the limit is
$1-\alpha U_+^2>0$. Thus no normalized discriminant reaches
the nonpositive real axis. Also $|(\omega-nU_j)^2|$
is comparable to $(|n|+|\omega|)^2$ for each layer,
since $U_j\ne0$ and the sector separates $\omega$
from nonzero real temporal frequencies.

The exact Robin transfer in Section~\ref{sec:kh}
then gives upper interface enthalpy per unit
interface displacement of order $O(|n|+|\omega|)$.
There is no separate homogeneous upper solution with
zero interface displacement at these large frequencies:
the Robin transfer yields a negative-rate principal
logarithmic derivative at the lower boundary of the
upper layer, with exponentially small correction from
the free surface. The lower interface enthalpy is
$(\omega-nU_b)^2/|n|$. Hence for $|n|\ll|\omega|$
the lower term dominates the upper term and gravity,
ruling out a zero. If $|\omega|\ll|n|$ the
normalized scalar pressure equation is separated from
zero by its flat steady principal coefficient,
the second diagonal coefficient in
\eqref{eq:exact-principal}. More precisely, a
sufficiently small fixed bound on either ratio
excludes a root for all sufficiently large
$|n|+|\omega|$. The endpoint mean block was
already shown invertible.

It remains to consider comparable $|n|$ and $|\omega|$.
For $n>0$ the phase speeds $\omega/n$ lie in a compact
subset of the upper half-plane, and the scalar
interface equation after division by $-n$ converges
uniformly to $F_{\rm sh}(\omega/n)$. At
$\varepsilon=0$ this limiting function has exactly
one simple upper-half-plane zero $c_\star$ by
Proposition~\ref{thm:kh}. The localization and simple-root
argument therefore gives exactly one root for all
large positive harmonics in this sector. For
$n<0$ conjugation gives their reflected frequencies
$-\overline{\omega_{|n|}}$.
On a fixed phase-speed disk around $c_\star$ the
normalized equation admits a first-order expansion
in $1/n$, with a uniform $O(n^{-2})$ remainder.
Indeed the vertical roots after division by $n$ are
analytic in $1/n$ there, the Robin transfer remainder
is exponentially small, and the gravitational term
is exactly of order $1/n$. By simplicity this gives
\[
 \omega_n=n c_\star+c^{(1)}+O(n^{-1}),\qquad n\longrightarrow+\infty,
\]
for a fixed $c^{(1)}\in\mathbb C$. Consecutive
frequencies on this branch are uniformly separated
for large $n$, and the reflected branch is separated
because $\Re c_\star\ne0$. Thus disks of a single
sufficiently small fixed radius about the large
positive-branch flat roots contain simple eigenvalues
of the full flat periodic problem. For any fixed
finite selection of these disks,
Proposition~\ref{thm:exact-nonflat} continues the individual
simple roots to nonflat waves and gives the shift
$O(|s|+k+\sqrt\varepsilon)$, with constants allowed
to depend on the selection.

\begin{corollary}
\label{cor:exact-coexistence}
On the focusing subfamily with nonzero flat jump, fix $\beta$
in the compact coexistence interval of
Corollary~\ref{thm:coexistence} and a constant $a$
larger than the amplitude-to-wave-number lower bound in that
theorem. On the family $s=ak$, $\varepsilon=\beta k$
and $k\downarrow0$, there are a growing Benjamin--Feir carrier
and two simple acoustic bound states in the same Bloch fiber
as true unstable eigenvalues of arbitrarily large growth.
More precisely, for any $G>0$ and any integer $J\ge1$,
all sufficiently small $k>0$ on this family have at least
$J$ distinct eigenvalues with $\Re\Lambda>G$ in that fiber.
In particular the supremum of positive real parts of the point
spectrum tends to $+\infty$ along this nonflat family.
\end{corollary}

For Corollary~\ref{cor:exact-coexistence}, apply the
flat high-frequency formula of Proposition~\ref{thm:kh}
with $k=\varepsilon=0$. It provides an unbounded
sequence of positive growth rates. Choose $J$
distinct flat eigenvalues with real parts above
$G$ and disjoint small closed disks around them
in $\Re\Lambda>G$. The required isolation follows
from the flat local finiteness just shown.
For sufficiently small $k$ on the specified
nonflat family the disks retain their unstable
eigenvalues. Independently, the carrier and the
two bound states are supplied by
Corollary~\ref{thm:coexistence} at that same
$k,s,\varepsilon$ and are at frequencies
tending to zero. This proves the claimed
coexistence and the limiting divergence of
the point-spectral growth bound.

The constants in this continuation depend on the selected contours.

\subsection{A uniform band of exact unstable modes}
\label{sec:uniform-high-band}

Let $\Lambda^0_{n,k}(\varepsilon)$ denote the positive-harmonic flat Kelvin--Helmholtz eigenvalue of Proposition~\ref{thm:kh}, with $\Lambda^0_{n,k}=-\ii\omega_n$.

\begin{proposition}
\label{thm:uniform-high-band}
Fix a strictly subsonic background on the nonzero-flat-shear
branch, with positive upper compressibility and nonzero
flat velocities. Assume that the limiting Kelvin--Helmholtz
root at $\varepsilon=0$ is separated from its reflected
ray. There exist $n_0,\rho,\delta,C,c,\varepsilon_0>0$
with the following property, uniformly for $|k|\le1/2$ and
$0\le\varepsilon\le\varepsilon_0$ with $(k,\varepsilon)\ne(0,0)$.
For each integer $n$ satisfying
\begin{equation}\label{eq:uniform-high-bandrange}
 n\ge n_0,\qquad |s|n\le\delta ,
\end{equation}
the disk of radius $\rho$ about the positive-harmonic
flat Kelvin--Helmholtz eigenvalue
$\Lambda^0_{n,k}(\varepsilon)$ contains exactly one simple
finite-energy eigenvalue $\Lambda_{n,k}(\varepsilon,s)$.
The disks are pairwise disjoint, and
\[
 |\Lambda_{n,k}(\varepsilon,s)-\Lambda^0_{n,k}(\varepsilon)|
 \le C(|s|n)^2,\qquad
 \Re\Lambda_{n,k}(\varepsilon,s)\ge cn .
\]
In particular each sufficiently small nonflat wave has at
least $c/|s|$ distinct
eigenvalues with real parts at least $c/|s|$ on each
fixed Bloch fiber.
\end{proposition}

\subsubsection{A Dirichlet reduction with separate parameter scales}

For Proposition~\ref{thm:uniform-high-band}, take a small
closed sector about the positive-harmonic unstable ray at
$\varepsilon=0$, contained in the open right half-plane
and separated from its reflection. For $\Lambda$ in this
sector put $R=|\Lambda|$ and $Q=\sqrt{\varepsilon}R$.
Use $H_R^\ell$ for tangential trace spaces. In the
lower interior take $P=\max(1,Q)$ as parameter;
the upper interior retains parameter $R$.

Prescribe the three potential traces. After density
conjugation the flat lower bulk symbol is
\[
 \xi_y^2+\xi^2+\varepsilon(\Lambda+\ii U_b\xi)^2
                 +\varepsilon^2/4,\qquad \xi=m+k .
\]
Its modulus is bounded below by $c(\xi_y^2+\xi^2+Q^2)$.
Indeed normalize by $(|\xi_y|+|\xi|+Q)^2$.
If normalized $Q>0$ and the squared term is real, it
is positive because $\Re\Lambda/R$ is bounded below.
At normalized $Q=0$ use $1-\varepsilon U_b^2>0$.
The upper estimate uses fixed $\alpha$ and parameter $R$.

Fix a small positive cutoff $q_0$. If $Q+|k|\ge q_0$,
the lower bound is also comparable to
$\xi_y^2+\xi^2+P^2$ on the Bloch harmonics.
Odd reflection and the sine series give the zero-trace
Dirichlet inverses at strong order and at weak order,
and exponential lifts supply the given traces.
In the flattened lower operator, the mixed time
coefficient has size $\varepsilon R\lesssim P$
and the time-squared coefficient has size $Q^2$.
Hence all coefficient differences from the flat
model are $O(|s|)$ in the $P$-weighted bulk norms.
A Neumann series gives the perturbed inverses.

For $Q+|k|<q_0$, use a fixed exponential decay weight
$\gamma>0$ below the decay rate of the nonflat
coefficient differences. After density conjugation
write the lower solution as
$\phi_{\rm loc}+A e^{\kappa_0 y}$, where
\[
 \kappa_0=\sqrt{k^2+\varepsilon(\Lambda+\ii kU_b)^2
                        +\varepsilon^2/4}
\]
has positive real part. For $q_0$ small, $|\kappa_0|$
is less than $\gamma/2$. The mean decaying
particular solution of
$(\partial_y^2-\kappa_0^2)\phi_{\rm loc}=f$
uses integration from depth with kernel
$\sinh(\kappa_0(y-z))/\kappa_0$ for $z\le y$.
The exponential weight bounds this inverse
uniformly, including the limiting kernel $y-z$.
One integration by parts gives the weak-order
bound for a derivative of localized $L^2$ data.
The amplitude $A$ then sets the prescribed mean
Dirichlet trace. All nonzero harmonics have
uniform weighted Dirichlet inverses by their vertical
rates bounded away from zero. Thus the flat lower
Dirichlet map is invertible uniformly on the space
of a decaying part plus an explicit tail, with norm
given by the weighted Sobolev norm of the first and
$|A|$ for the second. The variable coefficient
correction maps the tail into localized data,
as its coefficients decay and $\varepsilon R^2$
is bounded. Its norm is $O(|s|)$ there at both
bulk orders, so the inverse persists by a Neumann
series. The weak bound uses the divergence form of
the spatial second-order part. This construction
requires no inverse power of $\kappa_0$. At physical
parameters $\Re\kappa_0>0$ for $(k,\varepsilon)\ne(0,0)$;
the tail is then the permissible energy solution.

These Dirichlet solves are holomorphic in $\Lambda$
and in complex $s$ near zero. Let $G_-(s)$ be the
lower Dirichlet-to-normal-flux map. In both regimes
the strong solve gives the difference bound $C|s|$
from $H_P^{3/2}$ to $H_P^{1/2}$. The weak bound
from $H_P^{1/2}$ to $H_P^{-1/2}$ follows by testing
the flux with a lifted trace in Green's identity,
subtracting the two solves and using the coefficient
difference. In the decaying-part plus tail regime
take the test lift supported in a fixed neighborhood
of the interface; the local $H^1$ bound includes the
tail with uniform constant. The steady tangency
eliminates the enthalpy term in the conormal
boundary flux. Interpolation gives
$\|G_-(s)-G_-(0)\|_{H_P^1\to L^2}\le C|s|$.
Since $P\le R$,
\[
 \|(G_-(s)-G_-(0))f\|_{H_R^{1/2}}
 \le C|s|\bigl(\|f\|_{H_P^{3/2}}
                 +R^{1/2}\|f\|_{H_P^1}\bigr)
 \le C|s|\|f\|_{H_R^{3/2}} .
\]
The upper map has the same estimate directly at scale $R$.

The exact boundary pencil $M_s(\Lambda)$ now has five
unknown traces: the three potential traces and the two
graph displacements. Its rows are the three kinematic
and two pressure conditions. The enthalpy at a graph is
$-(\Lambda+u_jD_k)\varphi_j$ for its potential trace
$\varphi_j$, by tangency of the steady velocity. The
graph terms have order at most one. Hence, with product
trace spaces,
\begin{equation}\label{eq:uniform-trace-perturb}
 \|M_s(\Lambda)-M_0(\Lambda)\|_{(H_R^{3/2})^5
                  \to(H_R^{1/2})^5}\le C|s|.
\end{equation}
The reduction preserves zeros and algebraic multiplicity
by holomorphic Dirichlet elimination. On the lower side
it selects the energy solution by the positive real
part of the conjugated vertical rate.

\subsubsection{The flat contours and uniform counting}

For each $\xi=m+k$ normalize the flat trace matrix by $K=|\xi|+R$, and write $b_j=\Lambda+\ii U_j\xi$. The upper rates are comparable to $K$ and the lower principal magnitude is $|\xi|+Q$. At $(|\xi|/R,\varepsilon)=(0,0)$, the lower row $-b_-\zeta_I=0$ fixes the displacement, the upper kinematic row fixes the upper interface trace, and pressure fixes the lower trace since $b_-\ne0$. The top pair retains its two nonzero pivots. Continuity gives a uniform inverse near that corner. For $|\xi|\gg R$ the rates are comparable to $K$ and the steady principal coefficients give invertibility.

When $|\xi|\asymp R$, both rates are comparable to $K$,
uniformly as $\varepsilon\to0$. Eliminate the top pair and the interface kinematic
rows using the flat Robin transfer of Section~\ref{sec:kh}.
Up to an overall nonzero normalization the scalar is
\[
 E_\xi(\Lambda)
 =\frac{R_i b_+^2}{\kappa_+-\alpha/2}
   +\frac{R_b b_-^2}{\kappa_-+\varepsilon/2}
   +(R_b-R_i)+O(K e^{-cKD}),
 \qquad
 \kappa_j=\sqrt{\xi^2+\gamma_j b_j^2+\gamma_j^2/4}.
\]
The upper-strip transfer gives the exponential error. Dividing by $|\xi|$ gives the frozen phase-speed equation at leading order. Its simple root at $\varepsilon=0$ persists on a fixed phase disk. Compactness excludes other roots away from it in the sector and keeps the reflection separated. Within the positive-harmonic phase disk, the first three terms divided by $\xi$ are holomorphic in $\Lambda/\xi,1/\xi$ uniformly for small $\varepsilon$. The implicit function theorem, Rouch\'e's theorem for the transfer error and integration of the scalar derivative from the root give
\[
 \Lambda^0_{n,k}(\varepsilon)
 =(n+k)z_\star(\varepsilon)+z_1(\varepsilon)+O(n^{-1}),
 \qquad
 |E_\xi(\Lambda)|\ge c|\Lambda-\Lambda_\xi^0|
\]
in the phase disk, with uniform constants.
The flat gaps are bounded below. Combining the three
ratios of $|\xi|/R$ and summing the Fourier bounds gives,
on $|\Lambda-\Lambda_{n,k}^0(\varepsilon)|=h\le\rho$,
\begin{equation}\label{eq:uniform-trace-inverse}
 \|M_0(\Lambda)^{-1}\|_{(H_R^{1/2})^5\to(H_R^{3/2})^5}
 \le Cn/h .
\end{equation}

For $|m+k|\ge C_0n$ the flat high block is uniformly invertible on the disk. Eliminate it by \eqref{eq:uniform-trace-perturb} to obtain a finite analytic Schur determinant. On the circle of radius $\rho$, \eqref{eq:uniform-trace-perturb} and \eqref{eq:uniform-trace-inverse} preserve nonvanishing along the homotopy for small $|s|n$, so the count is one. The root extends to a complex amplitude disk of radius $\delta_1/n$ and is even by half-period translation. Cauchy's estimate, with displacement bounded by $\rho$, gives $O((|s|n)^2)$ on a smaller disk. Since $\Re z_\star(0)>0$, the stated bounds follow by counting integers in $[\delta/(2|s|),\delta/|s|]$.

For Theorem~\ref{cor:uniform-high-low} use
Theorem~\ref{thm:joint} for the low-frequency part. There
$|s|\asymp h$ on bounded scaled sets, so the band just proved
gives the $c/h$ count and growth. In the coexistence regime
$\varepsilon=\beta k$, $s=ak$, combine Corollary~\ref{thm:coexistence}
with $|s|=ak$ in the same band.

\subsection{An unbounded sequence on a fixed wave}
\label{sec:fixed-wave-exact}

Fix both compressibilities positive. Use $c_s(x)$ for the simple local upper-half-plane root of the frozen interfacial equation \eqref{eq:kh-symbol}. Its horizontal phase speed is
$a_s(x)=c_s(x)/\sqrt{1+I_x(x)^2}$. Set $a_0=c_s|_{s=0}$ and
\[
 a_{\rm eff}(s)=\left(\frac{1}{2\pi}\int_0^{2\pi}\frac{\dd x}{a_s(x)}\right)^{-1}.
\]
We straighten this phase on a complex tangential contour to prove Theorem~\ref{thm:fixed-wave-exact}.

\subsubsection{Tangential analyticity and deformation}

The small branches used here can be constructed in a common
strip of tangential analyticity. Indeed, in the construction
of Section~\ref{sec:branch} insert the multiplier
$e^{\sigma |D_x|}$, with small fixed $\sigma>0$, in the
horizontal Sobolev norms and retain the lower depth weight.
All flat inverses commute with this multiplier. Their
bounds are unchanged, and the product estimates follow from
$e^{\sigma |m+n|}\le e^{\sigma |m|}e^{\sigma |n|}$ and
the Sobolev convolution bound. Inversion of the flattening
Jacobian near its flat value and the Bernoulli exponential
are analytic operations in these norms. The same implicit
function argument therefore yields analytic coefficients
on a smaller common strip, differing by $O(|s|)$ from the
flat coefficients there. This use of exponential Fourier
norms is also natural for analytic Stokes waves
\cite{bmvDN}. Use normal coordinates in fixed collars of
both graphs and smooth cutoffs in the depth variable.

The simple interfacial root extends holomorphically to
a smaller tangential strip. Write $a=a_s$ and
$a_{\rm eff}=a_{\rm eff}(s)$, and set
\[
 X(z)=\int_0^z \frac{a_{\rm eff}}{a(w)}\,\dd w .
\]
The function satisfies $X(z+2\pi)=X(z)+2\pi$ and is
$O(|s|)$ close to the identity on the strip. Its inverse
$\Theta$ exists on a smaller strip, by solving
$z=x-(X(z)-z)$ there, and
$\Theta'=a(\Theta)/a_{\rm eff}$. Deform through
$\Theta_\tau(x)=x+\tau(\Theta(x)-x)$,
$0\le\tau\le1$. All maps are analytic and uniformly
close to the identity.

In periodic Bloch coordinates the pullback is
\[
 T_\Theta u(x,y)=e^{\ii k(\Theta(x)-x)}u(\Theta(x),y).
\]
Transform the differential and boundary rows by this
formula, replacing $D_k$ by $(\Theta')^{-1}D_k$. The
transformed coefficients are well defined on the real
reference strips. The principal tangential argument
becomes $\xi/\Theta'$. Since $a=c_s/g_s$, the positive
interfacial branch on the final contour is exactly
$\Lambda=-\ii a_{\rm eff}\xi$.

\subsubsection{A trace symbol estimate}

For large $R=|\Lambda|$ in a small sector about the
positive-harmonic unstable ray, the trace pencils on
all the contours have the form
\begin{equation}\label{eq:fixed-dn-split}
 M_\tau(\Lambda)=\operatorname{Op}(p_\tau)+Q_\tau,
 \qquad
 \|Q_\tau-Q_{\rm flat}\|_{L^2\to L^2}\le C|s|.
\end{equation}
Here $p_\tau$ is the homogeneous degree-one flat
half-space trace matrix with the coefficients frozen
at the boundary point, including its transformed
tangential argument. The quantization evaluates
$\xi=n+k$ on the $n$th input Fourier mode. The five
traces are those of Section~\ref{sec:uniform-high-band}.
The matrices $Q_\tau$ are holomorphic in $\Lambda$ and
uniformly bounded on $L^2$ in a slightly larger sector.

Fix the positive compressibilities. Choose a closed sector strictly
inside $\Re\Lambda>0$ containing the unstable ray in its interior.
The estimates also hold on a slightly larger such sector. Use
$H^2_R$ with weight $(R^2+|\xi|^2)^{1/2}$ in both spatial
variables, and the induced tangential trace norms. Let $P_{s,\tau}$
be the density-conjugated bulk operator on the fixed strips and
$G_{s,\tau}$ its zero-Dirichlet inverse. The flat Fourier inverse
satisfies $\|G_0\|_{L^2\to H^2_R}\le C$. The deformed coefficients
and their fixed-order spatial derivatives differ from the flat
ones by $O(|s|)$, uniformly in $\tau$. The order of each temporal
factor is counted as its power of $R$. Therefore
\[
 \|P_{s,\tau}-P_0\|_{H^2_R\to L^2}\le C|s|,qquad
 \|G_{s,\tau}\|_{L^2\to H^2_R}\le C,\qquad
 \|G_{s,\tau}-G_0\|_{L^2\to H^2_R}\le C|s|
\]
by the Neumann series and the inverse identity.

Use the inward normal coordinate $y$ and $K=(R^2+\xi^2)^{1/2}$, $\xi=n+k$. At $y=0$ the degree-two normal polynomial is $a\partial_y^2+b\partial_y+c$ after inserting $\ii\xi,\Lambda$. Its decaying root is $-\kappa$. The flat squared normal rate $\xi^2+\gamma(\Lambda+\ii U\xi)^2$ avoids the nonpositive real axis: for $R>0$ in the sector, vanishing imaginary part forces real shifted frequency. At $R/K=0$ subsonicity gives strict positivity after division by $K^2$. Compactness on $K=1$ and small deformation give
\[
 \Re\kappa\ge c_1 K,\qquad |b-2a\kappa|\ge c_1 K .
\]
The root divided by $K$ and its fixed-order $x$ derivatives
differ from their flat values by $O(|s|)$. This follows from
the simple-root equation on the compact normalized set.

Cut off $e^{-\kappa y}$ in a fixed collar. The order-$K^2$ terms cancel. The first normal Taylor terms of degree two, the first tangential profile derivatives in degree two, and the frozen degree-one terms contribute $KF(Ky)e^{-\kappa y}$. The polynomial coefficients and their fixed-order $x$ derivatives are bounded, with flat differences $O(|s|)$. Cancel this term by $K^{-1}V(Ky)e^{-\kappa y}$ with $V(0)=0$, solving
\[
 a V''+(b-2a\kappa)K^{-1} V'=-F .
\]
Solve for the coefficients of $V'$ in descending degree by division by $(b-2a\kappa)/K$. This gives uniform bounds and $O(|s|)$ flat differences. The correction's trace derivative is order zero. Holomorphy in $\Lambda$ follows by writing the correction as a polynomial in $y$ and dividing by the unscaled $b-2a\kappa$.

Factor the input exponential out of the two-profile residual $f_{s,\tau,n}(x,y)$. The remaining terms are second normal Taylor remainders, two tangential derivatives on the first profile, degree-zero terms and order-$K$ errors on the $K^{-1}$ correction. With up to two $x$ derivatives they are bounded by $C(1+Ky)^N e^{-c_2Ky}$: Taylor remainders contribute $K^2y^2$, and an $x$ derivative of the exponential contributes a bounded coefficient times $Ky$. Cutoff terms obey the same estimate. Differences from flat gain $|s|$ by the coefficient, root and polynomial bounds. Use disjoint collars in the upper strip.

For each shift $j$ of the output Fourier index, two
integrations by parts in $x$ and normal integration give
\[
 \|\widehat f_{s,\tau,n}(j,\cdot)\|_{L^2_y}
 \le C(1+j^2)^{-1}K^{-1/2}
 \le C(1+j^2)^{-1}R^{-1/2}.
\]
The difference bound has the same right-hand side
times $|s|$. At fixed shift $j$, the Fourier operator is
a shift composed with a diagonal map from scalar input
coefficients to $L^2_y$ coefficients. Its norm is the
supremum of this bound over $n$, and summing over $j$
gives the $L^2\to L^2$ bulk residual estimate. Correct
that residual by $-G_{s,\tau}$. The normal trace estimate
from $H^2_R$ into $H^{1/2}_R$, followed by
$\|g\|_{L^2}\le R^{-1/2}\|g\|_{H^{1/2}_R}$, gives an
$O(R^{-1})$ contribution to the flux in $L^2$. For the
difference, subtract the residuals and use the inverse
difference estimate. This gives $O(|s|R^{-1})$.

The frozen degree-one flux, exact tangential pressure and degree-one kinematic terms give $p_\tau$. Coordinate factors and zeroth-order boundary terms have flat differences $O(|s|)$. The Fourier-shift bound without the normal factor controls the order-zero Poisson correction on $L^2$. This gives \eqref{eq:fixed-dn-split} uniformly in $n,k,\tau$. Cauchy's estimate on the larger sector gives $\|\partial_\Lambda Q_{\rm flat}\|\le C/R$, controlling the rescaling by $1+O(|s|)$.

\subsubsection{Constant principal branch and contour counting}

Use the final contour, and write
$\widehat\Lambda=\Lambda a_0/a_{\rm eff}$.
The flat principal matrix at $\widehat\Lambda$
has its simple positive-harmonic zero at
$\widehat\Lambda=-\ii a_0\xi$. It has no other
zero in the selected sector. On this characteristic
let $r_0$ be a flat right null vector and let
$r_s(x)=r_0+O(|s|)$ be the corresponding null
vector of the deformed symbol. These vectors
are independent of $\xi>0$ by homogeneity, and
can be normalized by their interface displacement.
Choose a row $\ell_0$ with $\ell_0 r_0=1$ and set
$B_s=1+(r_s-r_0)\ell_0$. This is a multiplication
matrix close to the identity. The symbol
\begin{equation}\label{eq:fixed-symbol-quotient}
 S_s(x,\xi,\Lambda)=
 p_1(x,\xi,\Lambda)B_s(x)
       p_{\rm flat}(\xi,\widehat\Lambda)^{-1}
\end{equation}
extends across the characteristic because the
residue of the right inverse has range
$\mathbb C r_0$ and $p_1 B_s r_0$ vanishes there.
Here $p_1$ is the symbol at $\tau=1$.
The extended symbol satisfies $S_s=1+O(|s|)$,
with its fixed-order tangential derivatives,
uniformly after normalization by $|\xi|+|\Lambda|$.
Near the characteristic this follows by analytic
division by the simple phase-speed factor; away
from it both principal inverses are bounded in
their homogeneous orders. The endpoint ratios
$\xi/\varpi=0$ and $\varpi/|\xi|=0$ are
noncharacteristic by Section~\ref{sec:high-directions}.
Thus $\operatorname{Op}(S_s)$ is invertible and
$O(|s|)$ close to the identity on $L^2$.

Using \eqref{eq:fixed-dn-split} and
\eqref{eq:fixed-symbol-quotient}, we obtain
\begin{equation}\label{eq:fixed-main-comparison}
 M_1(\Lambda) B_s
  =\operatorname{Op}(S_s) M_{\rm flat}(\widehat\Lambda)
       +E_s(\Lambda),\qquad
 \|E_s(\Lambda)\|_{L^2\to L^2}\le C|s|.
\end{equation}
The right principal composition is exact because the second factor is a Fourier multiplier. On the left the $j$th Fourier coefficient of $B_s$ multiplies $p_1(x,\xi+j,\Lambda)-p_1(x,\xi,\Lambda)=O(|j|)$ with fixed tangential derivatives, by the symbol bound on $\partial_\xi p_1$. Summing $|j|\|\widehat B_s(j)\|$ gives $O(|s|)$. The rest follows from \eqref{eq:fixed-dn-split}, the bound on $S_s-1$ and the Cauchy estimate for the flat order-zero part.

On $|\widehat\Lambda-\Lambda^0_{n,k}|=h\le\rho$, the flat $L^2$ inverse is bounded by $C/h$: the near-singular harmonic has scalar size $\gtrsim h$ and the others have a fixed gap or elliptic bound, as in \eqref{eq:uniform-trace-inverse}. With $h=C_1|s|\le\rho$ and $C_1$ large, \eqref{eq:fixed-main-comparison} gives invertibility through the amplitude homotopy, with the contour fixed in $\widehat\Lambda$ and the deformation taken at each amplitude.

The static symbol and small coefficient perturbation invert $|\xi|>C_2n$ throughout each disk, as in Section~\ref{sec:uniform-high-band}. Finite holomorphic Schur reduction preserves the flat count one throughout the homotopy and gives the simple eigenvalue \eqref{eq:fixed-wave-location}.

\subsubsection{Return to the real wave}

Fix $\Lambda,\tau$. Small complex tangential translations $\zeta$ of the coefficients give holomorphic Fredholm pencils of index zero by ellipticity on the high modes and finite Schur reduction. For real $\zeta$ the pencils are conjugate. The rank of the finite Schur matrix is therefore constant for small complex $\zeta$: larger minors vanish by the identity theorem and a maximal minor stays nonzero. Lifting gives a local holomorphic frame $F(\zeta)$ for the kernel.

Choose finitely many Fourier coefficient functionals $L$ giving an isomorphism on the kernel at zero, and impose $LF(\zeta)=\mathrm{Id}$. For a kernel vector $v$, $F(\zeta)L(v(\cdot+\zeta))$ extends its real translates holomorphically, since the second factor uses finitely many harmonics. The identity theorem gives the $n$th coefficient $e^{\ii n\zeta}\widehat v(n)$. Taking imaginary translations of either sign gives exponential Fourier decay. The holomorphic translated Dirichlet inverse extends the bulk profiles to a smaller strip.

The Bloch pullback by $\Theta_\tau^{-1}\circ\Theta_{\tau'}$ on nearby analytic contours preserves the equations and boundary conditions. Kernel existence is open by this pullback and closed by Fredholm index zero and openness of invertibility. For multiplicity use the root-chain system
\[
 M u_0=0,\qquad M u_1+(\partial_\Lambda M)u_0=0 .
\]
The block pencil is Fredholm of index zero and pullbacks commute with $\partial_\Lambda$. Local pullback and upper semicontinuity make both kernel dimensions locally constant. At $\tau=1$, $M$ has a one-dimensional kernel and no nontrivial chain. The same holds at $\tau=0$.

The transferred eigenfunctions use the
energy Dirichlet solutions in the two
layers. Finally
$\Im a_{\rm eff}(s)>0$ by continuity
from $c_0$, so \eqref{eq:fixed-wave-location}
gives growth increasing linearly with
$n$ on one fixed wave. A strongly continuous
semigroup is bounded at each fixed positive time,
whereas its norm on these normalized eigenmodes
would be at least $e^{T\Re\Lambda_{n,k}}$. Half-period
translation takes $a_s(x)$ to $a_{-s}(x)$
and leaves the integral defining $a_{\rm eff}$
unchanged, which gives its quadratic shift.
This proves Theorem~\ref{thm:fixed-wave-exact}.

\begin{corollary}
On the focusing subfamily at fixed sufficiently small
positive lower compressibility, each sufficiently small
nonflat wave has a Bloch fiber with a growing low-frequency
Benjamin--Feir eigenvalue and the unbounded high-frequency
sequence of Theorem~\ref{thm:fixed-wave-exact}.
\end{corollary}
\begin{proof}
Take $k=\vartheta |s|$, where $\vartheta>0$ is small and
fixed. The carrier discriminant \eqref{eq:carrier} is
negative there for small $|s|,\varepsilon$ because
$p_0^2\vartheta^2<A_*/2$. Theorem~\ref{thm:fixed-wave-exact}
supplies the true high-frequency sequence on that fiber.
\end{proof}

\subsection{Exhaustion of the high-frequency unstable spectrum in a sector}

\begin{theorem}\label{thm:sector-exhaustion}
Under the hypotheses of Theorem~\ref{thm:fixed-wave-exact},
choose $\eta>0$ so that the two reflected flat unstable rays at
$\varepsilon=0$ lie strictly inside $\Re\Lambda\ge\eta|\Lambda|$.
Fix the lower compressibility positive and sufficiently small. For sufficiently small fixed
$s$ and any $|k|\le1/2$, the finite-energy point spectrum in
this sector at large $|\Lambda|$ is exhausted by
\[
 \{\Lambda_{n,k}(s): n\ge n_0\}
 \quad\text{and}\quad
 \{\overline{\Lambda_{n,-k}(s)}: n\ge n_0\},
\]
restricted to the region of sufficiently large $|\Lambda|$.
Both sequences are simple. In particular the set of accumulation
directions of the point spectrum in the sector is
\[
 \left\{
 \frac{-\ii a_{\rm eff}(s)}{|a_{\rm eff}(s)|},
 \ \frac{\overline{-\ii a_{\rm eff}(s)}}{|a_{\rm eff}(s)|}
 \right\}.
\]
\end{theorem}

\begin{proof}
Take disjoint narrow closed subsectors around the two flat
rays, with the rays in their interiors. The proof of
Theorem~\ref{thm:high-directions} confines all local frozen
directions in the prescribed sector to the interiors of these
subsectors for small $\varepsilon,s$. Its parameter estimate
excludes eigenvalues for large $|\Lambda|$ in the closed
remaining angles. Work first in the positive-harmonic subsector
and keep $\widehat\Lambda=\Lambda a_0/a_{\rm eff}$.

Write $\mathcal Z_k^0$ for the large positive-harmonic flat
eigenvalues in a slightly larger subsector. The argument
giving \eqref{eq:uniform-trace-inverse} also gives the
unweighted estimate away from $\mathcal Z_k^0$:
\[
 \|M_{\rm flat}(\widehat\Lambda)^{-1}\|_{L^2\to L^2}
 \le \frac{C}{\min\{1,\operatorname{dist}(\widehat\Lambda,
                                                \mathcal Z_k^0)\}} .
\]
Indeed the normalized Fourier matrices have bounded inverses
at the two endpoint ratios $|\xi|/|\widehat\Lambda|=0,\infty$
and on the intermediate compact set outside the simple
phase-speed disk. These modes contribute at most
$C/(|\widehat\Lambda|+|\xi|)$ to the unweighted inverse.
In the phase-speed disk, the noncritical pivots have that
same inverse bound and the remaining scalar inverse is
bounded by $C/|\widehat\Lambda-\Lambda^0_{\xi}|$ by the
scalar factorization. These are modewise bounds for a
Fourier multiplier, so their supremum gives the estimate.

Choose $C_1$ sufficiently large. Outside the disjoint
disks of radius $C_1|s|$ about $\mathcal Z_k^0$,
\eqref{eq:fixed-main-comparison} and the inverse bound give
invertibility at $\tau=1$ by a Neumann series. The high Fourier
complement used in the contour transfer is invertible for
$|\xi|>C|\Lambda|$ throughout the subsector, by the static
principal symbol and the small coefficient perturbation.
Thus the same analytic kernel transfer applies here, in
both directions, and excludes physical eigenvalues outside
the disks. Inside the disks the count and simplicity were
proved in Theorem~\ref{thm:fixed-wave-exact}. For $s=0$
use the flat multipliers directly. Conjugation maps the
$-k$ fiber to the $k$ fiber and gives the second sequence.
The location formula \eqref{eq:fixed-wave-location} yields
the two accumulation directions.
\end{proof}

\subsection{High-frequency point spectrum in the critical regimes}

\begin{corollary}\label{cor:critical-and-exact}
Assume the separated Kelvin--Helmholtz ray and nonzero flat
velocities of Theorem~\ref{thm:fixed-wave-exact} at the critical
background. The following assertions hold.

\begin{enumerate}[label=\textup{(\roman*)},leftmargin=*]
\item Fix a sufficiently small $\varepsilon>0$ and set
$D=D_{\rm f}(\varepsilon)$ from
Proposition~\ref{prop:positive-eps-critical}. Every sufficiently
small nonflat wave then has, for every
$0<k<b_{\rm c}$, a quartic-scale carrier instability and the
unbounded sequence of simple unstable eigenvalues of
Theorem~\ref{thm:fixed-wave-exact} in the same Bloch fiber.
Its maximal carrier growth is of order $s^4$.
\item In the joint window of Theorem~\ref{thm:quartic-joint},
every fiber has at least $c h^{-1/2}$ distinct simple unstable
eigenvalues with real parts at least $c h^{-1/2}$, for some
$c>0$ independent of small $h$. This also holds in the regime
with a growing carrier and two acoustic bound states.
\end{enumerate}
\end{corollary}

\begin{proof}
For (i), first fix $\varepsilon>0$ and then take the common
amplitude radius of Proposition~\ref{prop:positive-eps-critical}
and Theorem~\ref{thm:fixed-wave-exact} at the selected depth.
The former gives the carrier instability and the latter applies
to every Bloch exponent on each such fixed wave.

For (ii), use Proposition~\ref{thm:uniform-high-band} over the
compact neighborhood of the critical background. Its constants
can be chosen uniformly on a sufficiently small neighborhood,
since the flat root stays simple and separated from its reflection,
the background is strictly subsonic, and the inverse bounds in
its proof persist there. The relation $|s|=\sqrt{\zeta h}$ gives
the count and lower bound by using the integers
$\delta/(2|s|)\le n\le\delta/|s|$. These high-frequency
eigenvalues lie outside the low-frequency disk for small $h$.
\end{proof}

\FloatBarrier
\par\bigskip
\phantomsection
\addcontentsline{toc}{section}{References}
\renewcommand{\bibsection}{}

\end{document}